\documentclass[ba,preprint]{imsart}
\usepackage[T1]{fontenc}
\usepackage[utf8]{inputenc}
\usepackage{microtype}
\usepackage{amsmath,amssymb,amsthm,mathtools,mathrsfs}

\usepackage{graphicx,xcolor}
\usepackage{tikz}
\usepackage[normalem]{ulem}

\usetikzlibrary{arrows.meta,positioning,decorations.pathreplacing,calc}
\usepackage{placeins}
\usepackage{needspace}
\usepackage[authoryear]{natbib}
\usepackage[colorlinks=true,linkcolor=blue!45!black,citecolor=red!45!black,urlcolor=blue!45!black]{hyperref}
\hypersetup{pdftitle={Adaptive Bayesian Learning of Linear Operators},pdfauthor={},pdfsubject={Bandwise hierarchical prior and adaptive contraction}}
\numberwithin{equation}{section}
\newtheorem{theorem}{Theorem}[section]
\newtheorem{proposition}[theorem]{Proposition}
\newtheorem{lemma}[theorem]{Lemma}

\theoremstyle{definition}
\newtheorem{definition}[theorem]{Definition}
\theoremstyle{remark}
\newtheorem{remark}[theorem]{Remark}
\newcommand{\A}{\mathcal A}
\newcommand{\OO}{\mathcal O}
\newcommand{\NN}{\mathcal N}
\newcommand{\E}{\mathbb E}
\newcommand{\PP}{\mathbb P}
\newcommand{\R}{\mathbb R}
\newcommand{\op}{\mathrm{op}}
\newcommand{\tr}{\operatorname{tr}}
\newcommand{\Cov}{\operatorname{Cov}}
\newcommand{\Var}{\operatorname{Var}}
\newcommand{\B}{\mathbf B}
\newcommand{\U}{\mathbf U}
\newcommand{\Y}{\mathbf Y}
\newcommand{\D}{\mathbf D}

\newcommand{\calD}{D}
\newcommand{\gfix}{\gamma_{\mathrm{fix}}}
\newcommand{\gs}{\gamma_*}

\allowdisplaybreaks[2]

\usepackage[normalem]{ulem}

\newcommand{\jhdel}[1]{\bgroup
\color{black}\markoverwith{\textcolor{blue}{\rule[0.5ex]{2pt}{0.4pt}}}\ULon{#1}}
\newcommand{\dsadel}[1]{\bgroup
\color{black}\markoverwith{\textcolor{purple}{\rule[0.5ex]{2pt}{0.4pt}}}\ULon{#1}}

\definecolor{mygreen}{rgb}{0.13,0.55,0.13}

\newcommand{\nc}{\normalcolor}

\newcommand{\lww}[1]{{\color{mygreen}lww: #1}}

\definecolor{revisionpurple}{RGB}{94,44,131}

\usepackage[sf,bf,compact]{titlesec}
\usepackage[mathscr]{euscript}

\begin{document}
\begin{frontmatter}
\title{Adaptive Bayesian Learning of Linear Operators}
\runtitle{Adaptive Bayesian operator learning}
\begin{aug}
\author[A]{\fnms{Jiaheng}~\snm{Chen}\ead[label=e1]{jiaheng@uchicago.edu}} \quad
\author[A]{\fnms{Wenwen}~\snm{Li}\ead[label=e2]{wenwenli@uchicago.edu}} \quad
\author[A]{\fnms{Daniel}~\snm{Sanz-Alonso}\ead[label=e3]{sanzalonso@uchicago.edu}}

\address[A]{University of Chicago\printead[presep={,\ }]{e1,e2,e3}}

\runauthor{J. Chen, W. Li and D. Sanz-Alonso}
\end{aug}
\begin{abstract}
This paper studies the learning of bounded linear operators between Sobolev spaces from a Bayesian perspective.
We first establish posterior contraction rates under a natural Gaussian prior on operators, quantifying the effect of prior--truth regularity mismatch.
We then construct a multiscale hierarchical prior whose posterior adapts to unknown regularity parameters and contracts at the minimax rate.
These rates are two-sided analogues of those in nonparametric regression, and our results therefore contribute to bringing together operator learning and Bayesian nonparametrics.

\end{abstract}
\end{frontmatter}

\section{Introduction}\label{sec:introduction}
Operator learning uses data to approximate maps between function spaces.
In some applications, learned operators provide more accurate predictions than existing physical models \citep{LamEtAl2023,BiEtAl2023,BodnarEtAl2025}.
In others, they serve as inexpensive surrogates for models that require costly numerical simulations \citep{LiEtAl2021FNO,HeEtAl2023,ShuklaEtAl2024}, facilitating uncertainty quantification \citep{GargGuptaChakraborty2022} and sensitivity analysis \citep{BehrooziShenKifer2025}.
This paper studies operator learning in a Bayesian framework.
For bounded linear operators, we first establish posterior contraction rates under a natural Gaussian operator prior.
We then construct a multiscale hierarchical prior and show that its posterior adapts to unknown regularity parameters while contracting at the minimax rate.
These results provide a bridge between operator learning and Bayesian nonparametric statistics.

We consider an unknown bounded linear operator \(\A_0:H^s\to H^{-s'}\) between Sobolev spaces on the \(d\)-dimensional torus \(\mathbb T^d\), where \(s,s'\) may be unknown.
These spaces describe gains or losses of regularity.
For example, the elliptic equation \(-\nabla\cdot(a(x)\nabla v)+v=u\), with a fixed smooth positive coefficient \(a\), defines a bounded solution map \(u\mapsto v\) from \(L^2\) to \(H^2\).
First-order differentiation maps \(H^1\) to \(L^2\), while an integral operator \(u\mapsto\int_{\mathbb T^d}k(\cdot,y)u(y)\,dy\) with a smooth kernel maps \(L^2\) to \(H^m\) for every \(m\ge0\).

We seek to learn \(\A_0\) from noisy input--output function pairs \(\{(u_i,f_i)\}_{i=1}^{N}\) satisfying
\begin{equation*}
 f_i=\A_0u_i+w_i,\qquad i=1,\ldots,N,
\end{equation*}
where the inputs \(u_i\) and noise terms \(w_i\) are independent centered Gaussian random fields with covariance operators \((\mathcal I-\Delta)^{-r_1}\) and \((\mathcal I-\Delta)^{-r_2}\), respectively.
We measure error in \(H^t\to H^{-t'}\) operator norm for \(t>s\) and \(t'>s'\).
This loss controls prediction error uniformly over the \(H^t\) unit ball.

For this problem, we first construct a fixed Gaussian operator prior with input and output regularity parameters \((\alpha,\alpha')\), whose draws are almost surely bounded linear operators from \(H^\alpha\) to \(H^{-\alpha'}\).
Our first main result, Theorem~\ref{thm:fixed}, establishes posterior contraction under this prior at rate \(N^{-\gfix(\alpha,\alpha';s,s')}\), up to logarithmic factors, where
\[
 \gfix(\alpha,\alpha';s,s')
 =\min\left\{\frac12,
 \frac{t-\max\{s,\alpha\}}{2(r_1-\alpha)+d},
 \frac{t'-\max\{s',\alpha'\}}
      {(2(-r_2-\alpha')+d)_+}\right\}.
\]
Here and throughout \(x_+:=\max\{x,0\}\) and we use the convention \(a/0=+\infty\) for \(a>0\).
When \((\alpha,\alpha')=(s,s')\), this rate matches the minimax rate \(N^{-\gamma_*(s,s')}\) established in \citet{ChenSanzAlonso2026}, where
\[
 \gamma_*(s,s')
 =\min\left\{\frac12,
 \frac{t-s}{2(r_1-s)+d},
 \frac{t'-s'}{(2(-r_2-s')+d)_+}\right\}.
\]
The three terms in the minimum respectively reflect parametric uncertainty, limited excitation of fine input directions, and recovery of fine output components against noise, with the smallest term determining the rate.
In contrast to Bayesian function estimation, where matching the truth regularity is needed to achieve optimal contraction, in the operator learning setting matching both prior parameters exactly is sufficient to recover this minimax rate, but not necessary: a mismatch in a direction that does not determine the minimum need not slow contraction.
Proposition~\ref{prop:window} characterizes the prior regularity parameters \((\alpha,\alpha')\) that yield optimal contraction rates.

When $(s,s')$ are unknown, a hierarchical prior enables data-driven selection of the prior regularity parameters.
A natural starting point is to place a hyperprior on the parameters $(\alpha,\alpha')$ of our Gaussian operator prior.
However, while analogous ideas lead to optimal adaptive rates in Bayesian function estimation, Proposition~\ref{prop:shared-pair-failure} shows that this approach fails to attain the optimal rate in operator learning, even when the input regularity is known and the matched output parameter lies inside the hyperprior support.
This motivates a multiscale hierarchical prior that allows the regularity parameters to vary across output frequency scales.
To control posterior variation at fine scales, we introduce resolution-dependent output hyperprior densities that favor smaller prior variances.
Our second main result, Theorem~\ref{thm:adaptive}, shows that this prior yields posterior contraction at the minimax rate \(N^{-\gamma_*(s,s')}\), up to logarithmic factors, uniformly over full Sobolev operator balls with regularity pairs in any prescribed  compact rectangle.

\paragraph{Outline}
The remainder of this section reviews related work and sets notation.
Section~\ref{sec:main-results} presents the fixed-prior and adaptive contraction results.
Section~\ref{sec:prior-construction} constructs the fixed Gaussian operator prior and its multiscale hierarchical extension.
Section~\ref{sec:geometry} establishes posterior error bounds that we use in Sections~\ref{sec:assembly} and~\ref{sec:localization} to prove the fixed-prior and adaptive contraction results, respectively.
We close in Section \ref{sec:discussion}.
Technical proofs and auxiliary results are deferred to the appendices.

\subsection{Related work}\label{sec:related-work}

\paragraph{Operator learning}
We focus on the works most closely related to the present paper, and refer the reader to the surveys \citet{KovachkiLanthalerStuart2024,BoulleTownsend2024Guide,SubediTewari2026} for a broader view of operator learning.

\citet{ChenSanzAlonso2026} study the same operator learning model in a frequentist framework and establish the minimax rate \(N^{-\gamma_*(s,s')}\) for estimating an unknown linear operator from \(H^s\) to \(H^{-s'}\).
Their multiscale estimator in wavelet coordinates attains this rate but depends on the regularity indices \((s,s')\).
Our contribution is complementary: we study the problem in a Bayesian framework, derive posterior contraction rates under a natural Gaussian operator prior, and show that a multiscale hierarchical extension of this prior yields adaptive contraction at the minimax rate when the regularity indices \((s,s')\) are unknown.

For self-adjoint linear operators with a known eigenbasis, \citet{deHoopKovachkiNelsenStuart2023} prove posterior contraction in a prediction norm.
In this setting, learning the operator reduces to learning its eigenvalues.
\citet{BatlleDarcyHosseiniOwhadi2024} use vector-valued kernel regression to map input measurement vectors to output measurement vectors, and reconstruct the predicted output function by optimal recovery.
They interpret their estimator as a Gaussian process posterior mean and derive deterministic Sobolev error bounds for the interpolatory method with pointwise measurements.
More recently, \citet{ReinhardtZech2026} establish posterior existence for nonlinear operators under random design and derive \(L^2\) prediction rates for the posterior mean under a Gaussian prior.
With matched prior regularity, the posterior mean attains the minimax prediction rate over coefficient hyperrectangles.
In contrast to these works, we study Bayesian learning of bounded linear operators between Sobolev spaces.
We establish posterior contraction rates in Sobolev operator norm and show that the posterior under a multiscale hierarchical prior adapts to unknown regularity parameters and contracts at the minimax rate.

\paragraph{Bayesian nonparametrics}
Our analysis builds on the theory of posterior contraction \citep{GhosalGhoshVanDerVaart2000,vanDerVaartVanZanten2008}.
For broader accounts of Bayesian nonparametrics, we refer the reader to \citet{GhoshRamamoorthi2003, HjortEtAl2010, GhosalVanDerVaart2017, Castillo2024BNP}.

A classical example in Bayesian nonparametrics is function estimation in Gaussian white noise.
For a true function of Sobolev regularity \(s\) on \(\mathbb T^d\), a centered Gaussian prior with covariance \((\mathcal I-\Delta)^{-(\alpha+d/2)}\) yields posterior contraction in \(L^2\) at rate \(N^{-\min\{s,\alpha\}/(2\alpha+d)}\).
Setting \(\alpha=s\) yields the minimax rate \(N^{-s/(2s+d)}\) \citep{KnapikVanDerVaartVanZanten2011,GhosalVanDerVaart2017,Castillo2024BNP}.
Theorem \ref{thm:fixed} gives a ``two-sided'' analogue of this convergence rate.
The contraction exponent is the minimum of a parametric exponent and two regularity-dependent exponents that correspond to the input and output sides of the operator, respectively.
A more detailed comparison can be found in Remark~\ref{rem:function-comparison} and Table~\ref{tab:rate-comparison}.

Several Bayesian procedures can adapt to unknown function smoothness.
For instance, \citet{vanDerVaartVanZanten2009} obtain adaptation by randomly rescaling a Gaussian process, while \citet{KnapikSzaboVanDerVaartVanZanten2016} obtain adaptive rates by selecting the prior regularity parameter via empirical Bayes or by placing a hyperprior on it.
In linear operator learning, we show that a hyperprior on a single pair of regularity parameters can fail to yield uniform adaptation even when its support contains the matched pair.
This motivates our construction of a multiscale hierarchical prior.

\begin{table}[!htbp]
\centering \begingroup \small \setlength{\tabcolsep}{4pt} \newcommand{\ratecell}[1]{\(\vcenter{\hbox{\raisebox{0pt}[\dimexpr\height+3pt\relax] [\dimexpr\depth+3pt\relax]{#1}}}\)}
\resizebox{\linewidth}{!}{\begin{tabular}{|c|c|c|}
\hline
 & \ratecell{\shortstack{
     Nonparametric\\
     function estimation}}
 & \ratecell{Linear operator learning} \\
\hline
\ratecell{Minimax rate}
 & \ratecell{\(\begin{gathered}
     N^{-\frac{s}{2s+d}} \\[-2pt]
     \text{\footnotesize \citet{KnapikVanDerVaartVanZanten2011}} \\[-2pt]
     \text{\footnotesize \citet{Castillo2024BNP}}
    \end{gathered}\)}
 & \ratecell{\(\begin{gathered}
     N^{-\min\big\{\frac12,\,
       \frac{t-s}{2(r_1-s)+d},\,
       \frac{t'-s'}{(2(-r_2-s')+d)_+}\big\}} \\[-2pt]
     \text{\footnotesize\citet{ChenSanzAlonso2026}}
    \end{gathered}\)} \\
\hline
\ratecell{\shortstack{
  Fixed-prior\\
  contraction rate}}
 & \ratecell{\(\begin{gathered}
     N^{-\frac{\min\{s,\alpha\}}{2\alpha+d}} \\[-2pt]
     \text{\footnotesize \citet{KnapikVanDerVaartVanZanten2011}} \\[-2pt]
     \text{\footnotesize \citet{Castillo2024BNP}}
    \end{gathered}\)}
 & \ratecell{\(\begin{gathered}
     N^{-\min\big\{\frac12,\,
       \frac{t-\max\{s,\alpha\}}{2(r_1-\alpha)+d},\,
       \frac{t'-\max\{s',\alpha'\}}{(2(-r_2-\alpha')+d)_+}
       \big\}} \\[-2pt]
     \text{\footnotesize Theorem~\ref{thm:fixed}, this paper}
    \end{gathered}\)} \\
\hline
\ratecell{\shortstack{
  Adaptive\\
  contraction rate\\[1pt]
  {\footnotesize(unknown regularity)}}}
 & \ratecell{\(\begin{gathered}
     N^{-\frac{s}{2s+d}} \\[-2pt]
     \text{\footnotesize \citet{KnapikSzaboVanDerVaartVanZanten2016}} \\[-2pt]
     \text{\footnotesize \citet{Castillo2024BNP}}
    \end{gathered}\)}
 & \ratecell{\(\begin{gathered}
     N^{-\min\big\{\frac12,\,
       \frac{t-s}{2(r_1-s)+d},\,
       \frac{t'-s'}{(2(-r_2-s')+d)_+}\big\}} \\[-2pt]
     \text{\footnotesize Theorem~\ref{thm:adaptive}, this paper}
    \end{gathered}\)} \\
\hline
\end{tabular}}
\endgroup \caption{Comparison between function estimation and linear operator learning. Posterior contraction rates are displayed up to logarithmic factors.}
\label{tab:rate-comparison}
\end{table}

\subsection{Notation}\label{sec:notation}
Throughout, \(H^a\) denotes the \(L^2\)-based Sobolev space on \(\mathbb T^d=(\R/\mathbb Z)^d\), with \(L^2\) as pivot space and \(H^{-a}\) its dual under the extended \(L^2\) pairing.
Calligraphic capitals denote abstract linear operators and maps, while bold capitals denote matrices and coordinate arrays, including arrays with infinitely many indices.
We write \(\mathcal I\) for the identity operator and \(\mathbf I_m\) for the  \(m\times m\) identity matrix, omitting its dimension when clear, and denote the Laplacian operator by \(\Delta\).

The notation \(\|\cdot\|_{\op}\) denotes the operator norm, \(\|\cdot\|_{\mathrm{F}}\) the Frobenius norm, and \(\|\cdot\|_{\mathrm{HS}}\) the Hilbert--Schmidt norm.
\(\mathbf A^\mathsf T\) denotes the transpose of $\mathbf A$, and \(\mathbf V\preceq\mathbf W\) means that \(\mathbf W-\mathbf V\) is positive semidefinite.
For positive quantities, \(a\lesssim b\) means that \(a\le Cb\) for a constant independent of the sample size and scale indices; \(a\asymp b\) denotes the two-sided comparison.
Subscripts record additional parameter dependence.
We write \(a \lesssim_{\log}b\) when \(a \le C(\log N)^K b\) for constants \(C>0\) and \(K>0\) independent of \(N\), and \(a \asymp_{\log}b\) when the comparison holds in both directions.
In uniform statements, the constants and logarithmic powers can be chosen uniformly over the stated ranges of block indices, parameters and truths.

\section{Main results}\label{sec:main-results}
We start with the statistical model and Bayesian formulation in Section~\ref{sec:model} and then present results on fixed-prior contraction in Section~\ref{sec:fixed} and adaptation to unknown truth regularities in Section~\ref{sec:adaptive}, with error measured in the Sobolev operator norm.
The fixed Gaussian prior and the multiscale hierarchical prior are constructed in Section~\ref{sec:prior-construction}.

\subsection{Statistical model and Bayesian formulation}\label{sec:model}
For fixed Sobolev indices \(s,s'\) and radius \(R>0\), let the truth \(\A_0\) belong to the operator class
\begin{equation}\label{eq:source-loss}
\OO(s,s',R):=
 \bigl\{\A\in\mathcal L(H^s,H^{-s'}):
 \|\A\|_{H^s\to H^{-s'}}\le R\bigr\}.
\end{equation}

The training data consist of inputs and their noisy outputs $\{(u_i,f_i)\}_{i=1}^{N}$ satisfying
\begin{equation}\label{eq:model}
 f_i=\A_0u_i+w_i,\qquad i=1,\ldots,N,
\end{equation}
where the inputs and noise terms are independent and
\begin{equation}\label{eq:covariances}
 u_i\stackrel{\mathrm{i.i.d.}}{\sim}\NN(0,\mathcal C_u),\quad
 \mathcal C_u=(\mathcal I-\Delta)^{-r_1},\qquad
 w_i\stackrel{\mathrm{i.i.d.}}{\sim}\NN(0,\mathcal C_w),\quad
 \mathcal C_w=(\mathcal I-\Delta)^{-r_2}.
\end{equation}
The covariance indices \(r_1\) and \(r_2\) determine the smoothness of the inputs and noise, respectively, with larger indices corresponding to smoother functions.
We assume \(r_1-d/2>s\), so the training inputs belong to \(H^s\) almost surely and \(\A_0u_i\) is well defined.
We impose no regularity condition on \(r_2\), and when the random fields are not function-valued, \eqref{eq:model} is understood in the distributional sense.
Probability and expectation under the joint sampling law of the inputs and outputs generated by \(\A_0\) are denoted by \(\PP_{\A_0}\) and \(\E_{\A_0}\), respectively.

Conditional on the input functions, a candidate operator \(\A\) induces the observation law
\begin{equation}\label{eq:observation-law}
 \PP(df_{1:N}\mid u_{1:N},\A)
 =\bigotimes_{i=1}^N\NN(\A u_i,\mathcal C_w)(df_i),
\end{equation}
where \(u_{1:N}:=(u_1,\ldots,u_N)\) and \(f_{1:N}:=(f_1,\ldots,f_N)\).

We place a prior probability law $\Pi$ on the unknown operator $\A$ and write $\calD_N:=\{(u_i,f_i):1\le i\le N\}$ for the observed data.
The posterior $\Pi(\cdot\mid\calD_N)$ satisfies Bayes' formula with the observation law \eqref{eq:observation-law}:
\begin{equation}\label{eq:bayes-formula}
 \Pi(d\A\mid\calD_N)\,
 \PP_\Pi(df_{1:N}\mid u_{1:N})
 =
 \PP(df_{1:N}\mid u_{1:N},\A)\,\Pi(d\A),
\end{equation}
where $\PP_\Pi(\cdot\mid u_{1:N})$ denotes the prior predictive law, representing the distribution of the observations $f_{1:N}$ when $\A$ is drawn from $\Pi$ and the inputs $u_{1:N}$ are held fixed.

To ensure accuracy of the learned operator over an entire input ball, we consider an operator-norm loss \(\|\A-\A_0\|_{H^t\to H^{-t'}}\) for appropriate \((t,t')\).
This loss controls prediction uniformly over the \(H^t\) unit ball.
Throughout, \(t>s\) and \(t'>s'\): the loss tests smoother inputs and discounts fine output frequencies relative to the norm defining the truth class.

\subsection{Posterior contraction with fixed prior regularity}\label{sec:fixed}

This section establishes posterior contraction under the Gaussian operator prior \(\Pi_{\alpha,\alpha'}\), indexed by input and output regularity parameters \((\alpha,\alpha')\), constructed in Section~\ref{sec:fixed-prior}.
The construction ensures that draws from \(\Pi_{\alpha,\alpha'}\) are almost surely bounded linear operators from \(H^\alpha\) to \(H^{-\alpha'}\) (Proposition~\ref{prop:prior-scales}).
As for the true operator, we impose the conditions \(r_1-d/2>\alpha\), \(t>\alpha\) and \(t'>\alpha'\) to ensure that prior draws can act on the training inputs almost surely and be compared with the truth in the target norm.
We write \(\Pi_{\alpha,\alpha'}(\cdot\mid\calD_N)\) for the resulting posterior distribution.
The following theorem gives the contraction rate for any fixed admissible prior pair \((\alpha,\alpha')\).

\begin{theorem}[Fixed-prior contraction]\label{thm:fixed}
Consider the observation model \eqref{eq:model}--\eqref{eq:covariances} and the Gaussian prior \(\Pi_{\alpha,\alpha'}\), with fixed truth regularities \((s,s')\) and prior regularities \((\alpha,\alpha')\) satisfying $r_1-d/2,\,t>\max\{s,\alpha\}$ and $t'>\max\{s',\alpha'\}$.
Then, for every fixed \(R>0\), there exists a constant \(K\), independent of \(N\) and of the truth \(\A_0\), such that for every deterministic sequence \(M_N\to\infty\),
\begin{equation*}\label{eq:fixed-result}
 \sup_{\A_0\in \OO(s,s',R)}\E_{\A_0}
 \Pi_{\alpha,\alpha'}\!\bigl(
 \|\A-\A_0\|_{H^t\to H^{-t'}}>
 M_NN^{-\gfix}(\log N)^K
 \mid\calD_N\bigr)\to0
\end{equation*}
as \(N\to\infty\), where
\begin{equation}\label{eq:gamma-fixed}
 \gfix=\gfix(\alpha,\alpha';s,s')=
 \min\left\{\frac12,
 \frac{t-\max\{s,\alpha\}}{2(r_1-\alpha)+d},
 \frac{t'-\max\{s',\alpha'\}}
      {(2(-r_2-\alpha')+d)_+}\right\}.
\end{equation}
\end{theorem}

The proof of Theorem~\ref{thm:fixed} is given in Section~\ref{sec:fixed-contraction}.
The two maxima in the numerators of \eqref{eq:gamma-fixed} reflect the interplay between prior and truth regularities.
Specifically, the contraction rate is determined by the slower of the decay rates for posterior variation and the error arising from regularization.
The prior parameters also affect the balance between regularization and information from the observations, as described in Section~\ref{sec:prior-data-balance}, explaining their appearance in the denominators.

\begin{remark}[Comparison with function estimation]
\label{rem:function-comparison}
The dependence on prior and truth regularity also appears in Bayesian function estimation.
Consider estimating a function from Gaussian white noise observations as discussed in Section~\ref{sec:related-work}, with the posterior contraction and minimax rates given in Table~\ref{tab:rate-comparison}.
Matching \(\alpha=s\) recovers the minimax rate.
In our operator-learning setting, prior--truth mismatch affects both the input and output terms in \eqref{eq:gamma-fixed}.
Since error is measured in the target Sobolev operator norm, the input numerator involves the regularity margins \(t-s\) and \(t-\alpha\), which play the roles of \(s\) and \(\alpha\) in the numerator of the function rate.
\qed
\end{remark}

\paragraph{A rate-preserving prior window}
\leavevmode When \((\alpha,\alpha')=(s,s')\), the contraction exponent in \eqref{eq:gamma-fixed} reduces to
\begin{equation}\label{eq:gamma-star}
 \gs(s,s')=\min\left\{\frac12,
 \frac{t-s}{2(r_1-s)+d},
 \frac{t'-s'}{(2(-r_2-s')+d)_+}\right\}.
\end{equation}
The posterior therefore contracts at the minimax rate \(N^{-\gs(s,s')}\) established in \citet[Theorem~2.1]{ChenSanzAlonso2026}, up to logarithmic factors.

The matched pair need not be the only prior choice that gives the exponent \(\gs(s,s')\).
Since \eqref{eq:gamma-fixed} is the minimum of three terms, a mismatch preserves this exponent provided none of the terms falls below \(\gs(s,s')\).
The following proposition characterizes all admissible prior pairs with this property.

\begin{proposition}[Minimax rate-preserving window]\label{prop:window}
Under the assumptions of Theorem~\ref{thm:fixed}, the equality \(\gfix(\alpha,\alpha';s,s')=\gs(s,s')\) holds if and only if
\begin{equation}\label{eq:window}
\begin{aligned}
 r_1+\frac d2-\frac{t-s}{2\gs(s,s')}
 &\le \alpha \le
 r_1+\frac d2+\frac{t-r_1-d/2}{1-2\gs(s,s')},\\
 -r_2+\frac d2-\frac{t'-s'}{2\gs(s,s')}
 &\le \alpha' \le
 -r_2+\frac d2+\frac{t'+r_2-d/2}{1-2\gs(s,s')},
\end{aligned}
\end{equation}
where both upper bounds are interpreted as \(+\infty\) when \(\gs(s,s')=1/2\).
For every admissible pair  $(\alpha,\alpha')$  satisfying \eqref{eq:window}, the posterior contracts at the minimax rate \(N^{-\gs(s,s')}\) up to logarithmic factors.
In particular, the window contains the matched pair \((\alpha,\alpha')=(s,s')\).
\end{proposition}

\begin{proof}
A direct comparison of \eqref{eq:gamma-fixed} and \eqref{eq:gamma-star} gives \(\gfix\le\gs(s,s')\) for every admissible pair.
It therefore suffices to determine when \(\gfix\ge\gs(s,s')\).
Since \(\gs(s,s')\le1/2\), this is equivalent to
\[
 \begin{aligned}
  t-\max\{s,\alpha\}
  &\ge \gs(s,s')(2(r_1-\alpha)+d),\\
  t'-\max\{s',\alpha'\}
  &\ge \gs(s,s')(2(-r_2-\alpha')+d)_+.
 \end{aligned}
 \]
When \(\gs(s,s')=1/2\), separating the two terms in each maximum and using \eqref{eq:gamma-star} together with the admissibility conditions of Theorem~\ref{thm:fixed} gives \eqref{eq:window}, with both upper bounds equal to \(+\infty\).
For \(\gs(s,s')<1/2\), solving these inequalities for \(\alpha\) and \(\alpha'\) gives the two intervals in \eqref{eq:window}.
\end{proof}

The boundaries of the window in \eqref{eq:window}, however, depend on the unknown pair \((s,s')\).
We next show that the posterior under a multiscale hierarchical prior attains the minimax rate, up to logarithmic factors, without requiring knowledge of $(s,s')$.

\subsection{Adaptive posterior contraction}\label{sec:adaptive}

This section studies adaptation to unknown truth regularities $(s,s')$ using the hierarchical prior \(\Pi_{\mathrm{hier}}\) constructed in Section~\ref{sec:bandwise-prior}.
In this construction, the regularity parameters are themselves assigned prior distributions, allowing them to be learned from the observations.
We formulate adaptation over a prescribed range of truth regularities, using the same hierarchical prior throughout.
To keep both the truth and prior draws compatible with the training inputs and target loss, we choose this range and the hyperparameter support to satisfy the admissibility conditions of Theorem~\ref{thm:fixed}.
Specifically, let
\begin{equation}\label{eq:rectangle}
 \mathsf S=[s_-,s_+]\times[s'_-,s'_+]
\end{equation}
be a truth-regularity rectangle, and choose a fixed hyperparameter support containing \(\mathsf S\) in its interior.
The choice of support and the construction of the hierarchical prior will be made explicit in Section~\ref{sec:bandwise-prior}.
We write \(\Pi_{\mathrm{hier}}(\cdot\mid\calD_N)\) for the resulting posterior distribution.
The following theorem establishes posterior contraction uniformly over this regularity range.

\begin{theorem}[Adaptive contraction rates]\label{thm:adaptive}
Consider the observation model \eqref{eq:model}--\eqref{eq:covariances} and the hierarchical prior \(\Pi_{\mathrm{hier}}\) of Section~\ref{sec:bandwise-prior}, with truth-regularity rectangle \eqref{eq:rectangle} and support conditions \eqref{eq:supports}.
For every fixed \(R>0\), there exists a constant \(K\), independent of \(N\) and of the truth \(\A_0\), such that for every deterministic sequence \(M_N\to\infty\),
\begin{equation*}\label{eq:adaptive-result}
 \sup_{\substack{(s,s')\in\mathsf S\\
                 \A_0\in\OO(s,s',R)}}
 \E_{\A_0}\Pi_{\mathrm{hier}}\!\bigl(
 \|\A-\A_0\|_{H^t\to H^{-t'}}>
 M_NN^{-\gs(s,s')}(\log N)^K
 \mid\calD_N\bigr)\to0
\end{equation*}
as \(N\to\infty\), where $\gs(s,s')$ is defined in \eqref{eq:gamma-star}.
\end{theorem}
Theorem~\ref{thm:adaptive} is proved in Section~\ref{sec:adaptive-contraction}.
For the entire rectangle $\mathsf S$, we use the same hierarchical prior without knowledge of the true regularity pair $(s,s')$.
The resulting posterior contracts around the true operator \(\A_0\) at the minimax rate \(N^{-\gs(s,s')}\) up to logarithmic factors.

\begin{remark}[Comparison with function estimation]
Adaptive contraction over Sobolev balls has also been established in Bayesian function estimation \citep{GaoZhou2016,Castillo2024BNP}.
In a related hierarchical construction discussed in Section~\ref{sec:related-work}, \citet{KnapikSzaboVanDerVaartVanZanten2016} obtain adaptive contraction uniformly over Sobolev balls of each fixed regularity.
In our operator learning setting, the compact truth-regularity rectangle and strict support margins also allow uniform control over \((s,s')\in\mathsf S\), with common constants and a common logarithmic power across the regularity pairs and their corresponding operator balls.
\qed
\end{remark}

\section{Prior construction}\label{sec:prior-construction}
We now construct the priors used in the contraction results of Section~\ref{sec:main-results}.
We first define the fixed Gaussian operator prior in Section~\ref{sec:fixed-prior}, then motivate and construct a multiscale hierarchical prior in Section~\ref{sec:bandwise-prior}.

To specify the prior at different input and output resolutions, we group the spectrum of \(\mathcal I-\Delta\) into bands.
Choose a real orthonormal eigenbasis $(\phi_\lambda)_\lambda$ of $\mathcal I-\Delta$ in $L^2(\mathbb T^d)$, with corresponding eigenvalues $\omega_\lambda^2$.
We reserve the initial band \(\Lambda_0\) for the lowest eigenvalue and index the remaining bands in increasing order of frequency.
Specifically, we set
\begin{equation}\label{eq:spectral-bands}
\Lambda_0=\{\lambda:\omega_\lambda^2=1\},\qquad
 \Lambda_{j-1}
 =\bigl\{\lambda:2^{2j}\le\omega_\lambda^2<2^{2j+2}\bigr\},
 \quad j\ge2.
\end{equation}

For each band, let $H_j:=\operatorname{span}\{\phi_\lambda:\lambda\in\Lambda_j\}$ and $m_j:=\dim H_j$, and let $\mathcal P_j:L^2\to H_j$ be the $L^2$-orthogonal projection.
The same spectral projection acts as $\mathcal P_j:H^a\to H_j$ for every $a\in\R$.
The frequencies and dimensions satisfy \(\omega_\lambda\asymp2^j\) for \(\lambda\in\Lambda_j\) and \(m_j\asymp2^{dj}\).

We regard each block $\mathcal P_{j'}\A\mathcal P_j$ as a map $H_j\to H_{j'}$ by restricting its domain to $H_j$.
Since $\mathcal C_w=(\mathcal I-\Delta)^{-r_2}$ preserves each band, we write $\mathcal C_{w,j'}=\mathcal C_w|_{H_{j'}}:H_{j'}\to H_{j'}$ for the noise covariance on output band $H_{j'}$.

\subsection{Gaussian operator prior with fixed regularity}
\label{sec:fixed-prior}
We construct a Gaussian operator prior whose block scales are determined by input and output regularity parameters $(\alpha,\alpha')$.
To motivate the construction, notice that the assumption $\A_0\in\OO(s,s',R)$ in \eqref{eq:source-loss} implies
\begin{equation}\label{eq:source-block}
\|\mathcal P_{j'}\A_0\mathcal P_j\|_{\op}
\lesssim R\, 2^{sj+s'j'},
\end{equation}
where the operator norm is taken between $H_j$ and $H_{j'}$,  equipped with their $L^2$ norms.
We use the same scaling, with $(\alpha,\alpha')$ in place of $(s,s')$, to define the Gaussian prior.

Let \(\mathcal G_{j,j'}:H_j\to H_{j'}\) be independent isotropic Gaussian random operators.
In the eigenbasis \((\phi_\lambda)_\lambda\), this means
\[
 \mathcal G_{j,j'}v =\sum_{\lambda'\in\Lambda_{j'}}\sum_{\lambda\in\Lambda_j}
 g_{\lambda',\lambda}\langle v,\phi_\lambda\rangle\phi_{\lambda'},
 \qquad g_{\lambda',\lambda}\stackrel{\mathrm{i.i.d.}}{\sim}\NN(0,1).
\]
Recall that \(m_j = \dim H_j \asymp2^{dj}\) and set \(d_{j,j'}:=\sqrt{m_j}+\sqrt{m_{j'}}\).
Fix \(\tau>0\) and \(p>2\), and let \(\rho_{j,j'}:=(1+j+j')^{-p}\).
We define the prior blockwise through the Gaussian random operators \(\A_{j,j'}:H_j\to H_{j'}\), given by
\begin{equation}\label{eq:fixed-prior}
 \A_{j,j'}
 :=\tau\rho_{j,j'}2^{\alpha j+\alpha'j'}
 \frac{2^{r_2j'}\mathcal C_{w,j'}^{1/2}}{d_{j,j'}}\mathcal G_{j,j'}.
\end{equation}
We assemble these blocks into the random operator
\begin{equation}\label{eq:operator-series}
 \A:=\sum_{j,j'\ge0}\mathcal P_{j'}\A_{j,j'}\mathcal P_j,
\end{equation}
and denote its law by \(\Pi_{\alpha,\alpha'}\).

In \eqref{eq:fixed-prior}, \(\tau\) sets the overall magnitude while the summable decay factor \(\rho_{j,j'}=(1+j+j')^{-p}\) ensures that the blocks define a bounded operator from \(H^\alpha\) to \(H^{-\alpha'}\).
The scaling \(2^{\alpha j+\alpha'j'}\) gives a block-scale estimate analogous to the bound \eqref{eq:source-block}, with the prior regularities \((\alpha,\alpha')\) in place of the truth regularities \((s,s')\).
The factor \(2^{r_2j'}\mathcal C_{w,j'}^{1/2}\) preserves the prescribed block scale and makes the prior blocks isotropic in the whitened regression with standard Gaussian observation noise, as discussed in Section~\ref{sec:spectral-regression}.
We further divide \(\mathcal G_{j,j'}\) by \(d_{j,j'}\) to remove the growth caused by the block dimensions.

\begin{proposition}[Well-definedness and block scales]\label{prop:prior-scales}
For fixed \(\alpha,\alpha'\), \(\tau>0\) and \(p>2\), \eqref{eq:fixed-prior}-\eqref{eq:operator-series} define a centered Gaussian random operator that is almost surely bounded from \(H^\alpha\) to \(H^{-\alpha'}\), with
\begin{equation}\label{eq:prior-block-scale}
 \E_{\Pi_{\alpha,\alpha'}}\|\mathcal P_{j'}\A\mathcal P_j\|_{\op}
 \asymp\tau\rho_{j,j'}2^{\alpha j+\alpha'j'}.
\end{equation}
The series \eqref{eq:operator-series} converges almost surely in the \(H^\alpha\to H^{-\alpha'}\) operator norm.
When \((\alpha,\alpha')=(s,s')\), the scaling \(2^{\alpha j+\alpha'j'}\) agrees with the bound \eqref{eq:source-block}.
\end{proposition}

\begin{proof}
In the eigenbasis \((\phi_\lambda)_\lambda\), \(\mathcal G_{j,j'}\) is represented by an \(m_{j'}\times m_j\) standard Gaussian matrix.
Applying Chevet's inequality \citep[Lemma~3.1(2)]{Chevet1978} gives \(\E\|\mathcal G_{j,j'}\|_{\op} \asymp\sqrt{m_j}+\sqrt{m_{j'}}=d_{j,j'}\).
On \(H_{j'}\), the eigenvalues of \(2^{r_2j'}\mathcal C_{w,j'}^{1/2}\) are \(2^{r_2j'}\omega_{\lambda'}^{-r_2}\asymp1\) by \eqref{eq:spectral-bands}.
Thus the block construction \eqref{eq:fixed-prior} gives
\[
 \E\|\A_{j,j'}\|_{\op}
 \asymp\tau\rho_{j,j'}2^{\alpha j+\alpha'j'}
 \frac{\E\|\mathcal G_{j,j'}\|_{\op}}{d_{j,j'}}
 \asymp\tau\rho_{j,j'}2^{\alpha j+\alpha'j'},
\]
which proves \eqref{eq:prior-block-scale}.
Multiplying by the Sobolev weights \(2^{-\alpha j-\alpha'j'}\) and summing gives
\[
 \E\sum_{j,j'\ge0}
 \|\mathcal P_{j'}\A_{j,j'}\mathcal P_j
   \|_{H^\alpha\to H^{-\alpha'}}
 \lesssim\tau\sum_{j,j'\ge0}\rho_{j,j'}
 =\tau\sum_{k\ge0}(1+k)^{1-p}<\infty.
\]
The series \eqref{eq:operator-series} therefore converges absolutely almost surely in the \(H^\alpha\to H^{-\alpha'}\) operator norm.
Its partial sums are centered Gaussian, and so is their limit.
\end{proof}

\subsection{Multiscale hierarchical operator prior}
\label{sec:shared-pair}\label{sec:bandwise-prior}

To adapt to unknown truth regularities, we first consider placing a hyperprior on a single pair $(\alpha,\alpha')$ for the whole operator, with conditional prior $\Pi_{\alpha,\alpha'}$ as in \eqref{eq:fixed-prior}.
We now show that learning the output parameter $\alpha'$ can fail to attain the optimal contraction rate even when the input regularity is known and $\alpha=s$.

\paragraph{Failure of a hyperprior on a single regularity pair}
Within the model \eqref{eq:model}--\eqref{eq:covariances}, consider the setting
\[
 d=1,\qquad r_1=1,\qquad r_2=0,\qquad
 (s,s')=(0,0.35),\qquad (t,t')=(1.2,0.45).
\]
Set \(\alpha=s=0\) and place a hyperprior on the output parameter \(\alpha'\).
We allow any fixed continuous density \(g\) that is strictly positive on \([0.2,0.4]\), an interval containing the matched value \(s'=0.35\) in its interior.
Conditional on \(\alpha'\), the whole operator has prior \(\Pi_{0,\alpha'}\).
In the following counterexample only, \(\Pi_N(\cdot\mid\calD_N)\) denotes the posterior under this hierarchical prior.

In this setting, the matched exponent in \eqref{eq:gamma-star} is \(\gs(0,0.35)=1/3\).
The following proposition shows that this hierarchy fails to attain the corresponding rate uniformly over \(\OO(0,0.35,R)\).

\begin{proposition}[Failure of uniform adaptation]
\label{prop:shared-pair-failure}
For every fixed continuous strictly positive density \(g\) on \([0.2,0.4]\) and every \(R>0\), there exist deterministic \(\A_{0,N}\in\OO(0,0.35,R)\) and \(c_R>0\) such that, as \(N\to\infty\),
\begin{equation}\label{eq:shared-pair-failure}
 \E_{\A_{0,N}}\Pi_N\!\left(
 \|\A-\A_{0,N}\|_{H^{1.2}\to H^{-0.45}}>c_R\,N^{-1/4}
 \,\middle|\,\calD_N\right)\to1.
\end{equation}
\end{proposition}
Uniform contraction over \(\OO(0,0.35,R)\) must hold along every deterministic sequence of truths in that ball.
The lower bound at scale \(N^{-1/4}\) therefore rules out the matched rate \(N^{-1/3}\), even up to logarithmic factors.
The construction and proof of Proposition~\ref{prop:shared-pair-failure} are given in Appendix~\ref{app:counterexamples}.

\begin{remark}[Comparison with function estimation]
In Gaussian function learning, empirical and hierarchical Bayes procedures can learn suitable prior regularity parameters from the data and achieve adaptive contraction \citep{KnapikSzaboVanDerVaartVanZanten2016,Castillo2024BNP}.
A suitable choice for one output band, however, need not be suitable for all output bands.
The observations in different bands can favor different regularity values, while a shared parameter forces all bands to use the same regularity.
A choice favored by many bands may therefore slow contraction in another.
This obstruction persists for every fixed continuous strictly positive density \(g\) on the prescribed support, so changing its shape does not remove the failure.
\qed
\end{remark}

\paragraph{Construction of the multiscale hierarchical prior}

The failure of uniform adaptation with a single regularity pair motivates allowing different regularity parameters across output bands.
For each output band $j'$, we independently draw
\begin{equation}\label{eq:hierarchy}
    \alpha_{j'}\sim h,\qquad
    \alpha'_{j'}\sim g_{j'},
\end{equation}
where the two parameters are independent and the densities $h$ and $g_{j'}$ will be specified below.
These parameters are shared across all input blocks within the same output band.

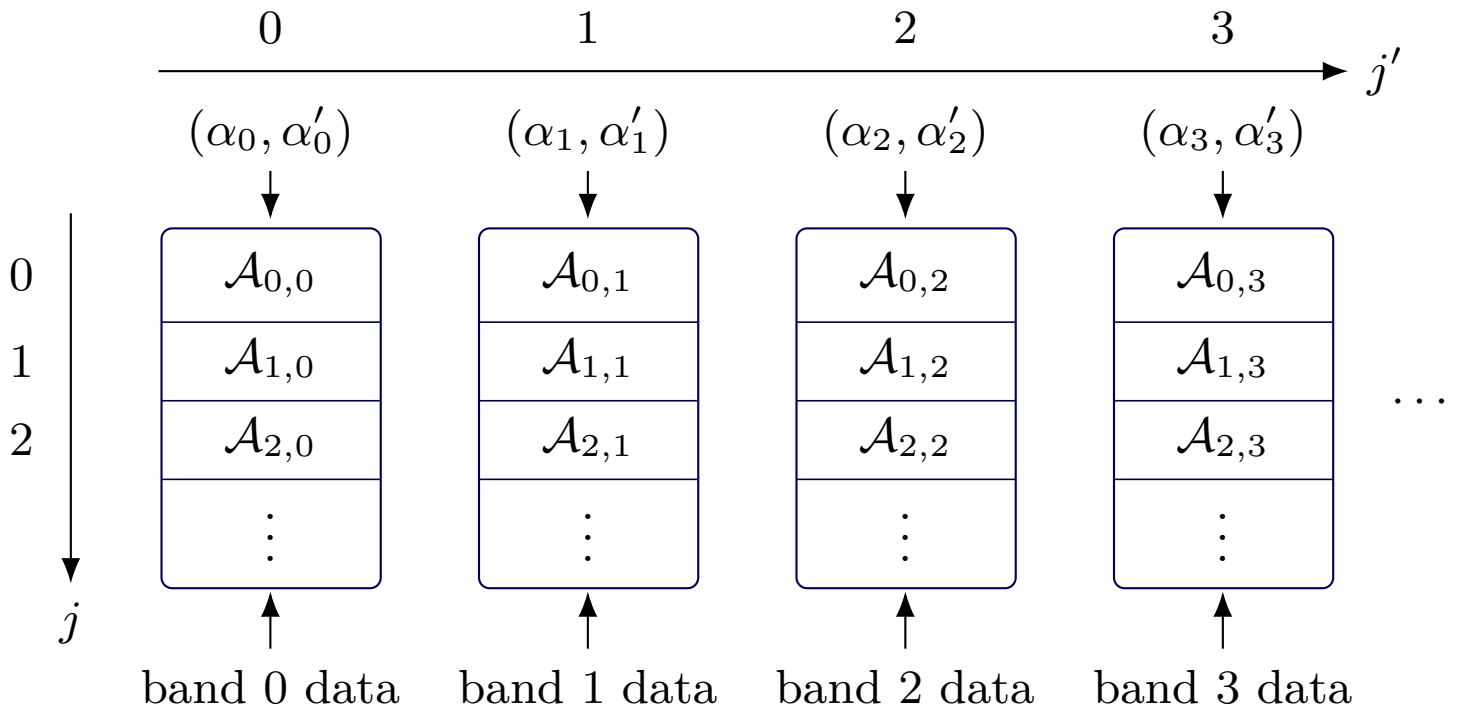
\begin{figure}[htbp]
\centering
\begin{tikzpicture}[x=1cm,y=1cm,>=Latex,font=\small]
\foreach \x/\jp in {0/0,2.1/1,4.2/2,6.3/3}{
 \node at (\x+.72,0.62){$(\alpha_{\jp},\alpha'_{\jp})$};
 \draw[draw=blue!35!black,rounded corners=2pt] (\x,-.02) rectangle +(1.45,-2.38);
 \foreach \y in {-.64,-1.16,-1.68}{
  \draw[draw=blue!25!black,line width=.3pt] (\x,\y)--(\x+1.45,\y);
 }
 \foreach \y/\j in {-.33/0,-.90/1,-1.42/2}{
  \node at (\x+.72,\y){$\A_{\j,\jp}$};
 }
 \node at (\x+.72,-1.96){$\vdots$};
 \draw[->] (\x+.72,.36)--(\x+.72,.04);
 \node[align=center] at (\x+.72,-3.05){band $\jp$ data};
 \draw[->] (\x+.72,-2.80)--(\x+.72,-2.42);
}
\draw[->] (-.6,.08)--(-.6,-2.37) node[below]{$j$};
\foreach \y/\j in {-.33/0,-.90/1,-1.42/2}{
 \node[anchor=east] at (-.72,\y){$\j$};
}
\draw[->] (-.02,1.02)--(7.85,1.02) node[right]{$j'$};
\foreach \x/\jp in {0/0,2.1/1,4.2/2,6.3/3}{
 \node[anchor=south] at (\x+.72,1.08){$\jp$};
}
\node at (8.35,-1.17){$\cdots$};
\end{tikzpicture}
\caption{Each cell represents an operator block from input band \(H_j\) to output band \(H_{j'}\). Blocks in the same output band share one regularity pair. Conditional on the observed inputs, the posterior for each pair depends only on the data in that output band.}
\label{fig:band-structure}
\end{figure}

Conditional on the regularity parameters, we define independent Gaussian random operators $\A_{j,j'}:H_j\to H_{j'}$ by
\begin{equation}\label{eq:adaptive-prior}
 \A_{j,j'}
 =\tau\rho_{j,j'}2^{\alpha_{j'}j+\alpha'_{j'}j'}
 \frac{2^{r_2j'}\mathcal C_{w,j'}^{1/2}}
 {d_{j,j'}}\mathcal G_{j,j'}.
\end{equation}
We assemble these blocks into the random operator
\begin{equation}\label{eq:hier-operator-series}
 \A=\sum_{j,j'\ge0}
 \mathcal P_{j'}\A_{j,j'}\mathcal P_j,
\end{equation}
and denote its law by $\Pi_{\mathrm{hier}}$.
Figure~\ref{fig:band-structure} illustrates how the blocks share regularity parameters within each output band.

\paragraph{Choice of hyperprior densities}

The input and output regularity parameters play different roles in the construction.
The input distribution and the target norm provide sufficient control over fine input resolutions, uniformly over the admissible prior regularities.
We can therefore use the same density $h$ in every output band.
In contrast, fine output bands may contain too little information to control posterior variation.
Since larger output regularity parameters correspond to larger prior variances, we choose $g_{j'}$ to increasingly favor smaller values at finer output resolutions.

For the truth-regularity rectangle \eqref{eq:rectangle}, we choose the hyperparameter support $[\alpha_-,\alpha_+]\times[\alpha'_-,\alpha'_+]$ with endpoints satisfying
\begin{equation}\label{eq:supports}
 \alpha_-<s_-\le s_+<\alpha_+
 <\min\{t,r_1-d/2\},\qquad
 \alpha'_-<s'_-\le s'_+<\alpha'_+<t'.
\end{equation}
These conditions ensure that prior draws can act on the training inputs and are bounded in the target norm.
They also allow every truth-regularity pair in $\mathsf S$ to be matched in the interior of the support.

\begin{figure}[htbp]
\centering \includegraphics[width=0.6\linewidth]{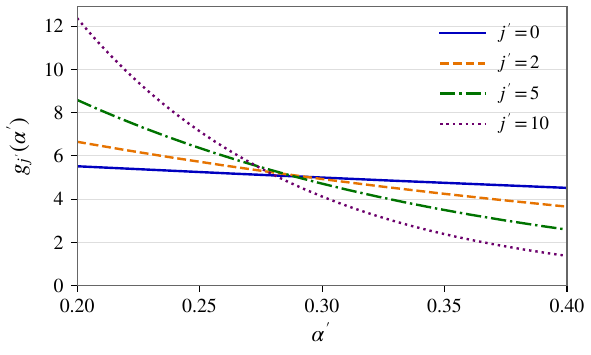} \caption{Output hyperprior density \eqref{eq:output-density} with support  \(\alpha'\in [\alpha'_-,\alpha'_+]=[0.2,0.4]\).}
\label{fig:output-hyperprior}
\end{figure}

For the input regularity parameter, we choose a density $h$ on $[\alpha_-,\alpha_+]$ satisfying
\begin{equation}\label{eq:input-density}
 0<h_{\min}\le h(\alpha)\le h_{\max}<\infty,
 \qquad \forall\,\alpha\in[\alpha_-,\alpha_+].
\end{equation}
For the output parameter in band $j'$, we use the truncated exponential density
\begin{equation}\label{eq:output-density}
 g_{j'}(\alpha')=
 \frac{(j'+1)e^{-(j'+1)(\alpha'-\alpha'_-)}}
 {1-e^{-(j'+1)(\alpha'_+-\alpha'_-)}}
 \mathbf1_{[\alpha'_-,\alpha'_+]}(\alpha').
\end{equation}
This density is positive throughout its support and increasingly concentrates near $\alpha'_-$ as $j'$ grows, as illustrated in Figure~\ref{fig:output-hyperprior}.

To see how these choices affect the prior, we apply the block-scale estimate \eqref{eq:prior-block-scale} to \eqref{eq:adaptive-prior} and multiply by the target weights \(2^{-tj-t'j'}\), giving
\begin{equation}\label{eq:target-prior-scale}
 2^{-tj-t'j'}\E\!\left[
 \|\mathcal P_{j'}\A\mathcal P_j\|_{\op}
 \mid\alpha_{j'},\alpha'_{j'}\right]
 \asymp\tau\rho_{j,j'}
 2^{-(t-\alpha_{j'})j-(t'-\alpha'_{j'})j'}.
\end{equation}

The input margins \(t-\alpha_+>0\) and \(r_1-\alpha_+>d/2\) ensure, respectively, geometric decay in the target norm and summability of the prior input tail in the observation covariance, both uniformly over the support.
Thus a common input density \(h\) satisfying \eqref{eq:input-density} suffices.

In the output direction, the condition $t'-\alpha'_+>0$ ensures decay but does not by itself control posterior variation at the optimal contraction rate.
Since \(\alpha'_-<s'_-\), parameters near the lower endpoint satisfy \(\alpha'_{j'}<s'\) throughout \(\mathsf S\).
After applying the target weights, the prior block scales decay faster at fine output resolutions than the corresponding bound for the true operator in \eqref{eq:source-block}.
The density \eqref{eq:output-density} increasingly favors these values, with
\begin{equation}\label{eq:output-hyperprior-tail}
 \PP_{g_{j'}}(\alpha'_{j'}\ge\alpha'_-+\delta)
 \le e^{-(j'+1)\delta},
 \qquad \delta>0.
\end{equation}
This bound is used in Section~\ref{sec:selection-mechanisms} to control posterior variation in weakly informed output bands.

\begin{proposition}[Well-definedness and block scales]
\label{prop:hier-prior-scales}
Under the support conditions \eqref{eq:supports}, the hierarchical prior \(\Pi_{\mathrm{hier}}\) defines a random operator that is almost surely bounded from \(H^{\alpha_+}\) to \(H^{-\alpha'_+}\), with
\begin{equation}\label{eq:hier-prior-block-scale}
 \E\!\left[
 \|\mathcal P_{j'}\A\mathcal P_j\|_{\op}
 \mid\alpha_{j'},\alpha'_{j'}\right]
 \asymp\tau\rho_{j,j'}
 2^{\alpha_{j'}j+\alpha'_{j'}j'},
\end{equation}
uniformly over the hyperparameter support.
The series \eqref{eq:hier-operator-series} converges almost surely in the \(H^{\alpha_+}\to H^{-\alpha'_+}\) operator norm.
When \((\alpha_{j'},\alpha'_{j'})=(\alpha,\alpha')\) for every \(j'\ge0\), the conditional law agrees with the fixed Gaussian prior \(\Pi_{\alpha,\alpha'}\) in \eqref{eq:fixed-prior}.
\end{proposition}
\begin{proof}
According to the block construction \eqref{eq:adaptive-prior}, conditional on \((\alpha_{j'},\alpha'_{j'})\), the block-scale estimate \eqref{eq:prior-block-scale} gives \eqref{eq:hier-prior-block-scale} uniformly over the hyperparameter support.
Multiplying by the Sobolev weights \(2^{-\alpha_+j-\alpha'_+j'}\) and using \(\alpha_{j'}\le\alpha_+\) and \(\alpha'_{j'}\le\alpha'_+\), we obtain
\[
 \E\sum_{j,j'\ge0}
 \|\mathcal P_{j'}\A_{j,j'}\mathcal P_j
   \|_{H^{\alpha_+}\to H^{-\alpha'_+}}
 \lesssim\tau\sum_{j,j'\ge0}\rho_{j,j'}<\infty.
\]
The series \eqref{eq:hier-operator-series} therefore converges absolutely almost surely in the \(H^{\alpha_+}\to H^{-\alpha'_+}\) operator norm.
When every band has the same regularity pair \((\alpha,\alpha')\), \eqref{eq:adaptive-prior} reduces to \eqref{eq:fixed-prior}, giving the conditional law \(\Pi_{\alpha,\alpha'}\).
\end{proof}

\section{Bandwise regression and error bounds}\label{sec:geometry}
This section establishes error bounds used in both contraction proofs.
Section~\ref{sec:spectral-regression} expresses the observation model in matrix form.
Section~\ref{sec:posterior-decomposition} derives the Gaussian posterior and decomposes its error.
Section~\ref{sec:bandwise-bounds} develops posterior covariance bounds at different input and output resolutions and controls the output tails.
These estimates are then used in Sections~\ref{sec:conditional-bounds} and~\ref{sec:noiseless-response} to establish uniform bandwise error bounds for posterior uncertainty and estimation bias, respectively.

To analyze the posterior, we collect the bandwise regularity parameters into a \emph{profile}
\begin{equation}\label{eq:parameter-profile}
 \theta=(\theta_{j'})_{j'\ge0},\qquad
 \theta_{j'}=(\alpha_{j'},\alpha'_{j'}).
\end{equation}
We denote by $\Pi_\theta$ the Gaussian prior conditional on $\theta$.
The fixed prior $\Pi_{\alpha,\alpha'}$ corresponds to the constant profile $\theta_{j'}=(\alpha,\alpha')$ for all $j'$.

\subsection{Bandwise Gaussian regression}
\label{sec:spectral-regression}
We use the spectral decomposition of Section~\ref{sec:prior-construction} to write the operator-learning problem in matrix form.
We then whiten the output coordinates, which gives a regression with standard Gaussian noise in each output band.

\paragraph{The matrix regression}
Let
\[
 \mathbf A_{j,j'}=
 \bigl(\langle\A\phi_\lambda,\phi_{\lambda'}\rangle\bigr)
 _{\lambda'\in\Lambda_{j'},\,\lambda\in\Lambda_j}
 \in\R^{m_{j'}\times m_j}
\]
be the coefficient matrix of \(\mathcal P_{j'}\A\mathcal P_j\).
We collect the input coordinates in the design matrix \(\U_j\in\R^{N\times m_j}\), whose \(i\)th row contains the coordinates of \(\mathcal P_j u_i\).
Its rows are independent centered Gaussian vectors with covariance
\begin{equation}\label{eq:input-block-covariance}
 \mathbf C_{u,j}
 =\operatorname{diag}
   (\omega_\lambda^{-2r_1}:\lambda\in\Lambda_j)
 \asymp 2^{-2r_1j}\mathbf I_{m_j}.
\end{equation}
The output and noise matrices \(\mathbf F_{j'},\mathbf W_{j'}\in\R^{N\times m_{j'}}\) are defined analogously, with \(i\)th rows containing the coordinates of \(\mathcal P_{j'}f_i\) and \(\mathcal P_{j'}w_i\), respectively.
In this representation, the observation model becomes
\[
 \mathbf F_{j'}
 =\sum_{j\ge0}\U_j(\mathbf A^0_{j,j'})^{\mathsf T}
   +\mathbf W_{j'},
\]
where the superscript \(0\) denotes coefficients of the true operator \(\A_0\).
The rows of \(\mathbf W_{j'}\) are independent centered Gaussian vectors with covariance
\[
 \mathbf C_{w,j'}=\operatorname{diag}
 (\omega_{\lambda'}^{-2r_2}:\lambda'\in\Lambda_{j'}).
\]
For a prescribed parameter profile \(\theta\), the multiscale prior \eqref{eq:adaptive-prior} makes the operator blocks independent across output bands, as are the observation noises.
The conditional posterior therefore factorizes across output bands, allowing us to analyze each regression separately.

\paragraph{The whitened regression}
Recall that the conditional prior \eqref{eq:adaptive-prior} gives each column of \(\mathbf A_{j,j'}\) a covariance proportional to \(\mathbf C_{w,j'}\).
To standardize the observation noise and make the prior isotropic within each block, we introduce the whitened matrices
\[
 \Y_{j'}=\mathbf F_{j'}\mathbf C_{w,j'}^{-1/2},
 \qquad
 \boldsymbol\Xi_{j'}=\mathbf W_{j'}\mathbf C_{w,j'}^{-1/2},
 \qquad
 \B_{j,j'}=
 (\mathbf C_{w,j'}^{-1/2}\mathbf A_{j,j'})^{\mathsf T}.
\]
Here \(\B_{j,j'}\in\R^{m_j\times m_{j'}}\), and \(\B_{\cdot,j'}\) collects all input blocks with output index \(j'\).
The following lemma, proved in Appendix~\ref{app:foundation}, gives the matrix formulation after whitening.

\begin{lemma}[Whitened matrix formulation]
\label{lem:whitened-regression}\label{lem:weighted-norms}
\leavevmode \vspace{-0.4cm}
\begin{enumerate}
\item \emph{Observation model.}
For each output band \(j'\), the whitened observations satisfy
\begin{equation}\label{eq:standardized}
 \Y_{j'}=\U\B^0_{\cdot,j'}+\boldsymbol{\Xi}_{j'},
\end{equation}
where \(\U=(\U_0,\U_1,\ldots)\) collects all input blocks, and \(\boldsymbol\Xi_{j'}\) has independent standard Gaussian entries.

\item \emph{Prior distribution.}
Under \(\Pi_\theta\), the columns of \(\B_{\cdot,j'}\) are independent centered Gaussian coefficient arrays with common covariance \(\mathbf K_{\theta,j'}\), where
\begin{equation}\label{eq:q-adaptive}
 \mathbf K_{\theta,j'}
 =\bigoplus_{j\ge0}q_{j,j'}(\theta_{j'})\mathbf I_{m_j},
 \qquad
 q_{j,j'}(\theta_{j'})
 =\tau^2\rho_{j,j'}^2d_{j,j'}^{-2}
 2^{2\alpha_{j'}j+2(r_2+\alpha'_{j'})j'}.
\end{equation}

\item \emph{Regularity bound.}
For \(\A_0\in\OO(s,s',R)\), the whitened blocks satisfy
\begin{equation}\label{eq:standard-scales}
 \|\B^0_{j,j'}\|_{\op}\lesssim R2^{sj+(r_2+s')j'}.
\end{equation}

\item \emph{Target loss.}
The Sobolev operator loss satisfies
\begin{equation}\label{eq:standardized-loss}
 \|\A-\A_0\|_{H^t\to H^{-t'}}
 \asymp\|\D^{-t}(\B-\B^0)\D^{-(t'+r_2)}\|_{\op},
\end{equation}
where \(\D^a=\bigoplus_{j\ge0}2^{aj}\mathbf I_{m_j}\).
\end{enumerate}
\end{lemma}

Conditional on \(\U\), the likelihood in output band \(j'\) under the observation model \eqref{eq:standardized} is proportional to
\begin{equation}\label{eq:likelihood-original}
 \exp\left(-\frac12
 \|\Y_{j'}-\U\B_{\cdot,j'}\|_{\mathrm{F}}^2\right).
\end{equation}

\subsection{Posterior distribution and error decomposition}
\label{sec:posterior-decomposition}

To analyze posterior error within each output band, we compute the posterior for the observation model \eqref{eq:standardized} under the Gaussian prior in Lemma~\ref{lem:whitened-regression}.
Conditional on \(\U\), the columns of \(\Y_{j'}\) are independent centered Gaussian vectors with common predictive covariance
\begin{equation}\label{eq:KR}
 \mathbf R_{\theta,j'}
 =\U\mathbf K_{\theta,j'}\U^{\mathsf T}+\mathbf I_N,
\end{equation}
where \(\mathbf K_{\theta,j'}\) is the prior covariance defined in \eqref{eq:q-adaptive}.
Applying Bayes' formula \eqref{eq:bayes-formula} gives the posterior formulas and error decomposition in Proposition~\ref{prop:conditional-posterior}, proved in Appendix~\ref{app:posterior-kernel}.

\begin{proposition}[Gaussian posterior and error decomposition]
\label{prop:conditional-posterior}
In the setting of Lemma~\ref{lem:whitened-regression}, for a prescribed profile \(\theta\), the posterior \(\Pi_\theta(\cdot\mid\calD_N)\) factorizes across output bands.
In each band \(j'\), \(\B_{\cdot,j'}\) has independent Gaussian columns, with mean matrix \(\widehat\B_{\theta,\cdot,j'} =\mathcal M_{\theta,j'}(\Y_{j'})\), where
\begin{equation}\label{eq:post-mean}
 \mathcal M_{\theta,j'}(\mathbf Y)
 :=\mathbf K_{\theta,j'}\U^{\mathsf T}
   \mathbf R_{\theta,j'}^{-1}\mathbf Y,
 \qquad \mathbf Y\in\R^{N\times m_{j'}},
\end{equation}
and common covariance
\begin{equation}\label{eq:post-cov}
 \boldsymbol\Sigma_{\theta,j'}
 =\mathbf K_{\theta,j'}
 -\mathbf K_{\theta,j'}\U^{\mathsf T}
  \mathbf R_{\theta,j'}^{-1}\U\mathbf K_{\theta,j'}.
\end{equation}
A posterior draw in band \(j'\) satisfies
\begin{equation}\label{eq:ZNS}
 \B_{\cdot,j'}-\B^0_{\cdot,j'}
 =(\mathbf Z_\theta)_{\cdot,j'}
  +(\mathbf N_\theta)_{\cdot,j'}
  -(\mathbf S_\theta)_{\cdot,j'},
\end{equation}
where
\[
 (\mathbf Z_\theta)_{\cdot,j'}=\B_{\cdot,j'}-\widehat\B_{\theta,\cdot,j'},\qquad
 (\mathbf N_\theta)_{\cdot,j'}=\mathcal M_{\theta,j'}(\boldsymbol\Xi_{j'}),\qquad
 (\mathbf S_\theta)_{\cdot,j'}=\B^0_{\cdot,j'}-\mathcal M_{\theta,j'}(\U\B^0_{\cdot,j'}).
\]
\end{proposition}
We collect these block columns into the coefficient matrices \(\mathbf Z_\theta,\mathbf N_\theta,\mathbf S_\theta\).
The posterior fluctuation \(\mathbf Z_\theta\) measures the deviation of a posterior draw from its posterior mean.
The remaining terms describe the posterior mean error: the propagated noise \(\mathbf N_\theta\) is the perturbation caused by observation noise, while the shrinkage bias \(\mathbf S_\theta\) accounts for the estimation error caused by shrinkage toward the prior mean.

To relate these error terms to the target loss, combine \eqref{eq:standardized-loss} and \eqref{eq:ZNS} to obtain
\begin{equation}\label{eq:operator-error-split}
\begin{aligned}
 \|\A-\A_0\|_{H^t\to H^{-t'}}
 &\asymp
 \|\D^{-t}(\mathbf Z_\theta+\mathbf N_\theta-\mathbf S_\theta)
       \D^{-(t'+r_2)}\|_{\op}\\
 &\le
 \sum_{\mathbf T_\theta\in
       \{\mathbf Z_\theta,\mathbf N_\theta,\mathbf S_\theta\}}
 \|\D^{-t}\mathbf T_\theta\D^{-(t'+r_2)}\|_{\op}.
\end{aligned}
\end{equation}
For each of these three terms and any integer \(J\ge0\), splitting the output bands at \(J\) gives
\begin{equation}\label{eq:output-error-split}
\resizebox{0.91\linewidth}{!}{$\displaystyle
 \thinmuskip=2mu \medmuskip=2mu \thickmuskip=3mu
 \|\D^{-t}\mathbf T_\theta\D^{-(t'+r_2)}\|_{\op}
 \le
 \sum_{j'=0}^{J}2^{-(t'+r_2)j'}
 \|\D^{-t}(\mathbf T_\theta)_{\cdot,j'}\|_{\op}
 +
 \|\D^{-t}(\mathbf T_\theta)_{\cdot,>J}
   \D^{-(t'+r_2)}\|_{\op},
$}
\end{equation}
where \((\mathbf T_\theta)_{\cdot,>J}\) denotes the restriction to output bands with \(j'>J\).
Thus, to bound the posterior expected error, we control the contributions from the retained output bands and the remaining output tail.
Lemma~\ref{lem:output-tails} chooses a cutoff \(J=J_{\mathrm{out}}\) beyond which the posterior expected contributions of all three terms are negligible.
Propositions~\ref{prop:uniform-gaussian} and~\ref{prop:uniform-bias} provide the bounds on the retained bands.

\begin{remark}[Posterior error decomposition and bounds]
\label{rem:error-controls}
The decomposition \eqref{eq:ZNS} into posterior fluctuation, sampling variability of the posterior mean, and regularization bias is familiar from Gaussian Bayesian nonparametrics \citep{KnapikVanDerVaartVanZanten2011, KnapikSzaboVanDerVaartVanZanten2016}.
As in that setting, the first two terms can be controlled through the posterior covariance.
Conditional on the data, $(\mathbf Z_\theta)_{\cdot,j'}$ has independent centered Gaussian columns with covariance $\boldsymbol\Sigma_{\theta,j'}$.
Conditional on the inputs, the propagated noise is also centered Gaussian, with column covariance satisfying
\begin{equation}\label{eq:noise-domination}
 \Cov(\mathbf{N}_{\theta,\cdot,\lambda'}\mid\U)
 =\mathbf{K}_{\theta,j'}\U^{\mathsf T}
  \mathbf{R}_{\theta,j'}^{-2}\U\mathbf{K}_{\theta,j'}
 \preceq\boldsymbol{\Sigma}_{\theta,j'}
 \preceq\mathbf{K}_{\theta,j'},
 \qquad \lambda'\in\Lambda_{j'},
\end{equation}
as proved in Appendix~\ref{app:posterior-kernel}.
We use this comparison in Sections~\ref{sec:bandwise-bounds} and~\ref{sec:conditional-bounds} to bound both terms.

The main difference arises in controlling shrinkage bias.
In classical Gaussian sequence models, the prior and likelihood diagonalize in a common basis, allowing the bias to be analyzed coordinatewise.
In our operator-learning setting, the empirical Gram matrix under random design is generally not block diagonal, so shrinkage bias involves interactions between input blocks.
We analyze these interactions in Section~\ref{sec:noiseless-response}.
\qed
\end{remark}

\subsection{Posterior covariance bounds and output tails}
\label{sec:bandwise-bounds}\label{sec:effective-information}
\label{sec:uniform-bandwise}

In this section, we seek uniform bandwise error bounds for all three posterior error terms in \eqref{eq:ZNS}.
In view of Remark~\ref{rem:error-controls}, we start by estimating the posterior covariance \(\boldsymbol\Sigma_{\theta,j'}\) in \eqref{eq:post-cov}.
To control the contribution of the random design \(\U\), we compare the empirical Gram matrix of the inputs with its population counterpart.
Since this matrix has rank at most \(N\), a two-sided comparison cannot hold over arbitrarily many input coordinates.
For the Gaussian inputs considered here, we can establish this comparison with high probability when the retained dimension is a sufficiently small fraction of \(N\).
We collect the input--output resolution pairs in the following sample-resolved region, where this comparison holds with high probability.

\begin{definition}[Sample-resolved region]
\label{def:sample-resolved}
\raggedright For sufficiently large \(N\), let \(I=\{0,\ldots,J_{\mathrm{res}}\}\) be the set of resolved input scales, where \(J_{\mathrm{res}}=\bigl\lfloor\tfrac{\log_2(N/16)}{d}\bigr\rfloor\).
Define the sample-resolved region by
\begin{equation}\label{eq:sample-resolution-region}
 R_N:=\{(j,j'):j\in I\}.
\end{equation}
\end{definition}

Separating the contributions from resolved and unresolved inputs, we write the regression as
\[
 \Y_{j'}=\U_I\B_{I,j'}+\U_{I^c}\B_{I^c,j'}+\boldsymbol\Xi_{j'}.
\]
This decomposition shows that the posterior covariance on \(I\) also depends on the unresolved inputs.
Conditional on $\U$, each column of $\U_{I^c}\B_{I^c,j'}+\boldsymbol\Xi_{j'}$ has prior predictive covariance
\[
 \mathbf R_{I^c,\theta,j'}
 =\U_{I^c}\mathbf K_{I^c,\theta,j'}\U_{I^c}^{\mathsf T} + \mathbf I_N.
\]
Applying Gaussian conditioning gives the posterior covariance on the resolved input range \(I\):
\[
 (\boldsymbol\Sigma_{\theta,j'})_I
 =\left[
 \mathbf K_{I,\theta,j'}^{-1}
 +\U_I^{\mathsf T}\mathbf R_{I^c,\theta,j'}^{-1}\U_I
 \right]^{-1},
\]
where \(\mathbf K_{I,\theta,j'}\) and \(\mathbf K_{I^c,\theta,j'}\) are the restrictions of \(\mathbf K_{\theta,j'}\) to \(I\) and \(I^c\).
In the following lemma, we construct a common input event on which the empirical Gram matrix is comparable with its population counterpart and the unresolved contribution can be quantified through \(\mathbf R_{I^c,\theta,j'}\), yielding the posterior covariance bound.
The detailed proof is provided in Appendix~\ref{app:common}.

\begin{lemma}[Posterior covariance bounds]
\label{lem:posterior-covariance}\label{lem:unresolved-inputs}
\label{lem:design-comparison}
Set \(\mathbf C_{u,I} =\bigoplus_{j\in I}\mathbf C_{u,j}\) and define
\begin{equation}\label{eq:Delta}
 \Delta_{N,j'}(\theta)
 =\sum_{j>J_{\mathrm{res}}}
 q_{j,j'}(\theta_{j'})\tr\mathbf C_{u,j}.
\end{equation}
Let \(\Omega_N^{\mathsf U}\) be the input event on which the following bounds hold simultaneously for every output band \(j'\ge0\) and every regularity profile \(\theta\) in the prescribed parameter range:
\[
\begin{aligned}
 \text{(Resolved inputs):}\quad
 &\U_I^{\mathsf T}\U_I\asymp N\mathbf C_{u,I},
 \\[3pt]
 \text{(Unresolved inputs):}\quad
 &\mathbf R_{I^c,\theta,j'}-\mathbf I_N
  \asymp\Delta_{N,j'}(\theta)\mathbf I_N,
  \quad
  \|\U_j\|_{\op}^2\lesssim m_j2^{-2r_1j}
  \quad(j>J_{\mathrm{res}}).
\end{aligned}
\]
Then \(\PP_\U(\Omega_N^{\mathsf U})\ge1-Ce^{-cN}\) for all sufficiently large \(N\), where \(\PP_\U\) denotes the Gaussian input law.
On \(\Omega_N^{\mathsf U}\), the posterior covariance satisfies
\begin{equation}\label{eq:V-comparison}
 (\boldsymbol\Sigma_{\theta,j'})_{jj}
 \preceq Ch_{N,j,j'}\mathbf I_{m_j},
 \qquad j,j'\ge0,
\end{equation}
where
\begin{equation}\label{eq:shrinkage-comparison-factor}
 h_{N,j,j'}(\theta)
 =\begin{cases}
 \displaystyle\left(q_{j,j'}(\theta_{j'})^{-1}+
 \frac{N2^{-2r_1j}}
      {1+\Delta_{N,j'}(\theta)}\right)^{-1},
       &j\le J_{\mathrm{res}},\\[6pt]
 q_{j,j'}(\theta_{j'}),&j>J_{\mathrm{res}}.
 \end{cases}
\end{equation}
\end{lemma}

The contribution of unresolved inputs reduces the data information scale on resolved inputs by the factor \(1+\Delta_{N,j'}\).
The covariance bound therefore compares prior precision \(q_{j,j'}^{-1}\) with effective data information \(N2^{-2r_1j}/(1+\Delta_{N,j'})\).
On unresolved inputs, \(h_{N,j,j'}=q_{j,j'}\) retains the prior covariance bound.

We now control the output-tail term in \eqref{eq:output-error-split}.
\nc Combining the posterior covariance bounds in Lemma~\ref{lem:posterior-covariance} with \eqref{eq:standard-scales} and the prior variances \eqref{eq:q-adaptive} provides sufficient decay at fine output resolutions.
The following lemma identifies an output cutoff beyond which all three error terms are negligible in the target norm.
Its proof can be found in Appendix~\ref{app:common}.

\begin{lemma}[Negligible output tails]\label{lem:output-tails}
\emergencystretch=3em For a fixed \(C_{\mathrm{out}}>0\) chosen as in Appendix~\ref{app:common}, set
\begin{equation}\label{eq:output-cutoff}
 J_{\mathrm{out}}=\lceil C_{\mathrm{out}}\log_2N\rceil.
\end{equation}
With \(\PP_{\U,\boldsymbol\Xi}\)-probability \(1-o(1)\), the following bound holds simultaneously for all regularity profiles \(\theta\) in the prescribed range, all \(\A_0\in\OO(s,s',R)\), and each error term \(\mathbf T_\theta\in\{\mathbf Z_\theta,\mathbf N_\theta,\mathbf S_\theta\}\) in \eqref{eq:ZNS}:
\begin{equation}\label{eq:common-output-tails}
 \E_{\Pi_\theta}\!\left[
 \|\D^{-t}(\mathbf T_\theta)_{\cdot,>J_{\mathrm{out}}}
       \D^{-(t'+r_2)}\|_{\op}\,\middle|\,\calD_N\right]
 =o(N^{-1/2}).
\end{equation}
Here \(\PP_{\U,\boldsymbol\Xi}\) denotes the joint law of the inputs \(\U\) and standardized noises \(\boldsymbol\Xi\).
\end{lemma}

\subsection{Posterior fluctuation and propagated noise bounds}
\label{sec:conditional-bounds}

We now restrict the error analysis to \(0\le j'\le J_{\mathrm{out}}\).
The following proposition bounds posterior fluctuation and propagated noise in each retained output band, with the Sobolev weights in \eqref{eq:standardized-loss}, simultaneously over regularity profiles in the prescribed parameter range.
The bandwise bounds in Propositions~\ref{prop:uniform-gaussian} and~\ref{prop:uniform-bias} are used in the proofs of Theorems~\ref{thm:fixed} and~\ref{thm:adaptive}.
In the proof of Theorem~\ref{thm:fixed}, we apply these bounds to the constant profile \(\theta_{j'}=(\alpha,\alpha')\) for all \(j'\).
In the proof of Theorem~\ref{thm:adaptive}, we use their uniformity over all profiles in the support of the hyperprior.

\begin{proposition}[Uniform bandwise bounds for posterior fluctuation and propagated noise]
\label{prop:uniform-gaussian}\label{lem:gaussian-main}
\emergencystretch=3em With \(\PP_{\U,\boldsymbol\Xi}\)-probability \(1-o(1)\), the following bounds hold simultaneously for all \(0\le j'\le J_{\mathrm{out}}\) and all regularity profiles \(\theta\) in the prescribed range:
\begin{equation}\label{eq:uniform-gaussian-band}
\begin{aligned}
 2^{-(t'+r_2)j'}\E_{\Pi_\theta}\!\left[
 \|\D^{-t}(\mathbf Z_\theta)_{\cdot,j'}\|_{\op}
 \,\middle|\,\calD_N\right]
 &\lesssim_{\log} 2^{-(t'+r_2)j'}
 \sup_{j\ge0}\left\{
 2^{-tj}d_{j,j'}\sqrt{h_{N,j,j'}(\theta)}\right\},\\
 2^{-(t'+r_2)j'}
 \|\D^{-t}(\mathbf N_\theta)_{\cdot,j'}\|_{\op}
 &\lesssim_{\log} 2^{-(t'+r_2)j'}
 \sup_{j\ge0}\left\{
 2^{-tj}d_{j,j'}\sqrt{h_{N,j,j'}(\theta)}\right\}.
\end{aligned}
\end{equation}
Here \(h_{N,j,j'}(\theta)\) is the posterior covariance scale defined in \eqref{eq:shrinkage-comparison-factor}.
\end{proposition}

\begin{proof}
Fix a retained output band \(0\le j'\le J_{\mathrm{out}}\).
We first bound posterior fluctuation and propagated noise on each input block, then sum the resulting bounds over the input resolutions with the Sobolev weights to obtain the bandwise error bounds in the target norm.

On the input event \(\Omega_N^{\mathsf U}\) of Lemma~\ref{lem:posterior-covariance}, combining the posterior covariance bound \eqref{eq:V-comparison} with the covariance comparison \eqref{eq:noise-domination} gives the blockwise bound \(C d_{j,j'}\sqrt{h_{N,j,j'}}\) for the expected operator norms of both \((\mathbf Z_\theta)_{j,j'}\) and \((\mathbf N_\theta)_{j,j'}\) \citep[Proposition~10.1]{HalkoMartinssonTropp2011}.
More precisely, we have
\begin{equation}\label{eq:gaussian-block-expectations}
  \E_{\Pi_\theta}\!\left[
 \|(\mathbf Z_\theta)_{j,j'}\|_{\op}
 \,\middle|\,\calD_N\right]
 \lesssim d_{j,j'}\sqrt{h_{N,j,j'}},\quad
 \E_{\boldsymbol\Xi}\!\left[
 \|(\mathbf N_\theta)_{j,j'}\|_{\op}
 \,\middle|\,\U\right]
 \lesssim d_{j,j'}\sqrt{h_{N,j,j'}}.
\end{equation}
Here \(d_{j,j'}=\sqrt{m_j}+\sqrt{m_{j'}}\) accounts for the input and output dimensions of the block.

For posterior fluctuation, the first inequality in \eqref{eq:gaussian-block-expectations} directly bounds the expected operator norm of each block given the data, uniformly over the prescribed profiles.

For propagated noise, the second inequality in \eqref{eq:gaussian-block-expectations} controls the expected operator norm of each block conditional on the inputs at a prescribed profile.
To obtain an unconditional bound for propagated noise, we construct an event \(\Omega_N^{\mathsf N}\subseteq\Omega_N^{\mathsf U}\) for the inputs and noises in Lemma~\ref{lem:uniform-noise-sampling}, on which
\[
 \|(\mathbf N_\theta)_{j,j'}\|_{\op}
 \lesssim_{\log}d_{j,j'}\sqrt{h_{N,j,j'}},
 \qquad j\ge0,\quad 0\le j'\le J_{\mathrm{out}},
\]
holds uniformly over the prescribed profiles.
In Lemma~\ref{lem:uniform-noise-sampling}, we then average the conditional failure probability over inputs in \(\Omega_N^{\mathsf U}\) by the tower property and use Lemma~\ref{lem:posterior-covariance} to control the probability of \((\Omega_N^{\mathsf U})^c\), obtaining \(\PP_{\U,\boldsymbol\Xi} (\Omega_N^{\mathsf N})\to1\).

We now multiply the blockwise bounds by the input weights \(2^{-tj}\) from \eqref{eq:standardized-loss} and sum over \(j\).
By Definition~\ref{def:sample-resolved}, there are only \(O(\log N)\) resolved input bands, so the sum over \(j\le J_{\mathrm{res}}\) is bounded by \(O(\log N)\) times its largest summand.
For \(j>J_{\mathrm{res}}\), we have \(h_{N,j,j'}=q_{j,j'}\).
By \eqref{eq:q-adaptive}, the summand \(2^{-tj}d_{j,j'}\sqrt{h_{N,j,j'}}\) is then proportional to \(\rho_{j,j'}2^{-(t-\alpha_{j'})j}\) for any fixed \(j'\).
The admissibility conditions of Theorem~\ref{thm:fixed} and the support conditions \eqref{eq:supports} ensure that \(t-\alpha_{j'}\) is uniformly bounded away from zero.
Since \(\rho_{j,j'}=(1+j+j')^{-p}\) is nonincreasing in \(j\), the sum over unresolved inputs is bounded by a constant times its largest term.
Thus, the full input sum is bounded by its largest term up to a logarithmic factor.
Multiplying by the output weight \(2^{-(t'+r_2)j'}\) in \eqref{eq:standardized-loss} gives the two bandwise bounds in \eqref{eq:uniform-gaussian-band} uniformly over all prescribed parameter profiles.
\end{proof}

\subsection{Shrinkage bias bound}
\label{sec:noiseless-response}

We then bound the shrinkage bias on each retained output band, simultaneously over regularity profiles in the prescribed parameter range.

\begin{proposition}[Uniform bandwise bound for shrinkage bias]
\label{prop:uniform-bias}\label{lem:complete-bias}
\emergencystretch=3em With \(\PP_\U\)-probability \(1-o(1)\), the following bound holds simultaneously for all \(0\le j'\le J_{\mathrm{out}}\), all regularity profiles \(\theta\) in the prescribed range, and all \(\A_0\in\OO(s,s',R)\):
\begin{equation}\label{eq:uniform-bias-band}
\begin{aligned}
 2^{-(t'+r_2)j'}
 \|\D^{-t}(\mathbf S_\theta)_{\cdot,j'}\|_{\op}
 &\lesssim_{\log} 2^{-(t'+r_2)j'}
 \max_{j\le J_{\mathrm{res}}}
 \left\{
 2^{-tj}\frac{h_{N,j,j'}(\theta)}{q_{j,j'}}
 \|\B^0_{j,j'}\|_{\op}\right\}\\
 &\qquad+
 R\left(N^{-1/2}+N^{-(t-s)/d}\right)
 2^{-(t'-s')j'}.
\end{aligned}
\end{equation}
Here \(h_{N,j,j'}(\theta)\) is the posterior covariance scale defined in \eqref{eq:shrinkage-comparison-factor}, and \(q_{j,j'}=q_{j,j'}(\theta_{j'})\) is the prior variance in \eqref{eq:q-adaptive}.
\end{proposition}
\begin{proof}
Fix a retained output band \(0\le j'\le J_{\mathrm{out}}\).
Since the empirical Gram matrix need not be block diagonal, the shrinkage bias on receiving block \(j\) also depends on the other input blocks.
To separate their contributions, we use \eqref{eq:post-mean} and \eqref{eq:post-cov} to write
\begin{equation}\label{eq:exact-bias-block}
 (\mathbf S_\theta)_{j,j'}
 =\underbrace{
 q_{j,j'}^{-1}(\boldsymbol\Sigma_{\theta,j'})_{jj}\B^0_{j,j'}
 }_{\text{direct shrinkage }(\ell=j)}
 -\underbrace{
 q_{j,j'}\U_j^{\mathsf T}\mathbf R_{\theta,j'}^{-1}
 \sum_{\ell\ne j}\U_\ell\B^0_{\ell,j'}
 }_{\text{cross-input contribution }(\ell\ne j)}.
\end{equation}
Here \(j\) indexes the receiving block and \(\ell\) the source block.
We denote the cross-input contribution by \(\mathbf C_{\theta,j,j'}\).

On the input event \(\Omega_N^{\mathsf U}\) of Lemma~\ref{lem:posterior-covariance}, the posterior covariance bound \eqref{eq:V-comparison} gives the direct shrinkage estimate for each resolved receiving block
\begin{equation}\label{eq:resolved-direct-shrinkage}
 2^{-tj}
 \left\|q_{j,j'}^{-1}(\boldsymbol\Sigma_{\theta,j'})_{jj}
 \B^0_{j,j'}\right\|_{\op}
 \lesssim
 2^{-tj}\frac{h_{N,j,j'}}{q_{j,j'}}
 \|\B^0_{j,j'}\|_{\op},
 \qquad j\le J_{\mathrm{res}}.
\end{equation}
Since there are only \(O(\log N)\) resolved input bands, the sum of these bounds is controlled by the maximum in \eqref{eq:uniform-bias-band} up to a logarithmic factor.

For the cross-input contribution in \eqref{eq:exact-bias-block}, we first consider resolved source blocks \(\ell\le J_{\mathrm{res}}\) with \(\ell\ne j\).
On the input event \(\Omega_N^{\mathsf S}\subseteq\Omega_N^{\mathsf U}\) defined in Lemma~\ref{lem:cross-input-event-probability}, we bound the operator norm of \(q_{j,j'}\U_j^{\mathsf T}\mathbf R_{\theta,j'}^{-1}\U_\ell\) uniformly over the prescribed parameter profiles.
Combining this bound with the regularity bound \eqref{eq:standard-scales} shows that the weighted contributions decay geometrically in \(\lvert j-\ell\rvert\), so we can sum them over the resolved sources.
We treat the unresolved sources \(\ell>J_{\mathrm{res}}\) together through \(\U_{I^c}\B^0_{I^c,j'}\) and use Woodbury's identity to bound their contribution to each resolved receiving block \(j\le J_{\mathrm{res}}\).
Adding these contributions, as shown in Lemma~\ref{lem:supp-resolved-bias}, gives
\begin{equation}\label{eq:resolved-cross-input-bound}
 \sum_{j\le J_{\mathrm{res}}}2^{-tj}
 \|\mathbf C_{\theta,j,j'}\|_{\op}
 \lesssim_{\log}
 R\left(N^{-1/2}+N^{-(t-s)/d}\right)2^{(r_2+s')j'}.
\end{equation}

For unresolved receiving blocks \(j>J_{\mathrm{res}}\), we use the definition of \(\mathbf S_\theta\) following \eqref{eq:ZNS} to estimate the shrinkage bias over \(I^c\) as a whole.
The regularity bound \eqref{eq:standard-scales} and the prior variances in \eqref{eq:q-adaptive} provide the decay needed to bound the true coefficients and the noiseless posterior mean in the target norm.
Applying the triangle inequality to their difference gives the same bound as in \eqref{eq:resolved-cross-input-bound} for \(\|\D^{-t}(\mathbf S_\theta)_{I^c,j'}\|_{\op}\), as proved in Lemma~\ref{lem:supp-receiving-tail}.

Combining these estimates with the direct shrinkage bound \eqref{eq:resolved-direct-shrinkage} and multiplying by the output weight \(2^{-(t'+r_2)j'}\) in \eqref{eq:standardized-loss} proves \eqref{eq:uniform-bias-band} uniformly over the prescribed parameter profiles.
Finally, \(\PP_\U(\Omega_N^{\mathsf S})\to1\) by Lemma~\ref{lem:cross-input-event-probability}, completing the proof.
\end{proof}

\section{Fixed-prior contraction}\label{sec:assembly}

We prove fixed-prior contraction using the bandwise error bounds from Section~\ref{sec:geometry} at a constant profile.
These bounds depend on the relative size of prior precision and data information at each input--output resolution pair.
We therefore first identify the regions where each term dominates in Section~\ref{sec:prior-data-balance}, then apply the resulting scale estimates in Section~\ref{sec:fixed-contraction} to control the full posterior error.

\subsection{Prior--data balance}
\label{sec:prior-data-balance}

Fix \((s,s')\) and \((\alpha,\alpha')\) under the assumptions of Theorem~\ref{thm:fixed}, and take the constant profile \(\theta_{j'}=(\alpha,\alpha')\).
In Propositions~\ref{prop:uniform-gaussian} and~\ref{prop:uniform-bias}, we obtain bounds for posterior fluctuation, propagated noise and shrinkage bias on each retained output band.
However, these bounds involve \(h_{N,j,j'}\), which reflects the balance between prior precision and effective data information at each input--output resolution pair.
To identify the leading contribution, we write \(P_{j,j'}=q_{j,j'}^{-1}\) for the prior precision and \(L_{j,j'}=N2^{-2r_1j}\) for the data information.
Then \eqref{eq:shrinkage-comparison-factor} takes the form
\[
 h_{N,j,j'}=
 \begin{cases}
 \displaystyle
 \left(P_{j,j'}+\frac{L_{j,j'}}{1+\Delta_{N,j'}}\right)^{-1},
 &j\le J_{\mathrm{res}},\\[6pt]
 P_{j,j'}^{-1},&j>J_{\mathrm{res}}.
 \end{cases}
\]
For \(j\le J_{\mathrm{res}}\), we separate the correction involving \(\Delta_{N,j'}\) from \eqref{eq:Delta} to make the prior--data comparison explicit:
\begin{equation}\label{eq:leading-correction-split}
 h_{N,j,j'}
 \le \min\{P_{j,j'}^{-1},L_{j,j'}^{-1}\}
 +\Delta_{N,j'}/L_{j,j'}.
\end{equation}
The minimum is determined by the balance between prior precision and data information.
We therefore introduce the following region, which collects the input--output resolution pairs where data information dominates prior precision.

\begin{definition}[Prior--data balance region]
\label{def:prior-data-region}
For the fixed pair \((\alpha,\alpha')\), define
\begin{equation}\label{eq:population-information-region}
 C_N(\alpha,\alpha')
 =\{(j,j'):P_{j,j'}\le L_{j,j'}\}.
\end{equation}
\end{definition}

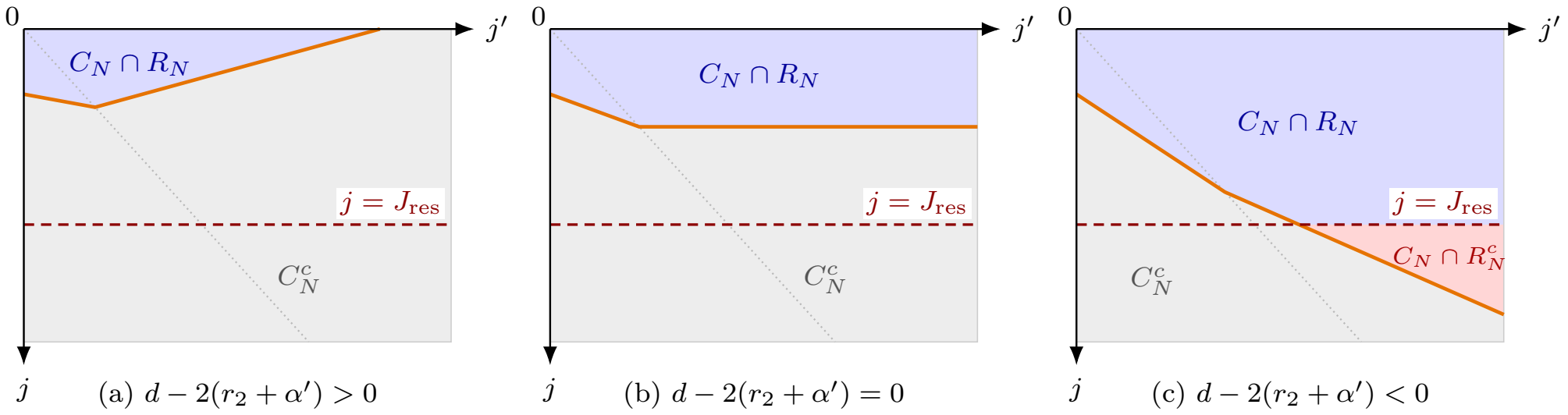
\begin{figure}[htbp]
\centering
\resizebox{\linewidth}{!}{\begin{tikzpicture}[
   x=1.82cm,y=-2.00cm,font=\footnotesize,>=Latex
 ]

 \begin{scope}[xshift=0.0cm]
  \fill[gray!14] (0,0) rectangle (2.4,1.6);
  \fill[blue!14]
   (0.00000000,0.00000000) --
   (2.00000000,0.00000000) --
   (0.40000000,0.40000000) --
   (0.00000000,0.33333333) -- cycle;
  \draw[gray!40,line width=.35pt]
   (0,0) rectangle (2.4,1.6);
  \draw[gray!55,densely dotted,line width=.5pt]
   (0,0) -- (1.6,1.6);
  \draw[orange!90!black,line width=1.05pt]
   (0.00000000,0.33333333) --
   (0.40000000,0.40000000) --
   (2.00000000,0.00000000);
  \draw[red!55!black,densely dashed,line width=.75pt]
   (0,1) -- (2.4,1);
  \node[
   red!55!black,anchor=south east,
   fill=white,inner sep=1pt
  ] at (2.37,.975) {$j=J_{\mathrm{res}}$};
  \draw[->,line width=.55pt]
   (0,0) -- (2.53,0) node[right] {$j'$};
  \draw[->,line width=.55pt]
   (0,0) -- (0,1.72) node[below] {$j$};
  \node[anchor=south east,inner sep=1pt]
   at (0,0) {$0$};
  \node[blue!60!black]
   at (.60,.18) {$C_N\cap R_N$};
  \node[gray!65!black]
   at (1.55,1.28) {$C_N^c$};
  \node[font=\footnotesize,align=center]
   at (1.2,1.87) {(a) $d-2(r_2+\alpha')>0$};
 \end{scope}

 \begin{scope}[xshift=5.38cm]
  \fill[gray!14] (0,0) rectangle (2.4,1.6);
  \fill[blue!14]
   (0.00000000,0.00000000) --
   (2.40000000,0.00000000) --
   (2.40000000,0.50000000) --
   (0.50000000,0.50000000) --
   (0.00000000,0.33333333) -- cycle;
  \draw[gray!40,line width=.35pt]
   (0,0) rectangle (2.4,1.6);
  \draw[gray!55,densely dotted,line width=.5pt]
   (0,0) -- (1.6,1.6);
  \draw[orange!90!black,line width=1.05pt]
   (0.00000000,0.33333333) --
   (0.50000000,0.50000000) --
   (2.40000000,0.50000000);
  \draw[red!55!black,densely dashed,line width=.75pt]
   (0,1) -- (2.4,1);
  \node[
   red!55!black,anchor=south east,
   fill=white,inner sep=1pt
  ] at (2.37,.975) {$j=J_{\mathrm{res}}$};
  \draw[->,line width=.55pt]
   (0,0) -- (2.53,0) node[right] {$j'$};
  \draw[->,line width=.55pt]
   (0,0) -- (0,1.72) node[below] {$j$};
  \node[anchor=south east,inner sep=1pt]
   at (0,0) {$0$};
  \node[blue!60!black]
   at (1.18,.24) {$C_N\cap R_N$};
  \node[gray!65!black]
   at (1.55,1.28) {$C_N^c$};
  \node[font=\footnotesize,align=center]
   at (1.2,1.87) {(b) $d-2(r_2+\alpha')=0$};
 \end{scope}

 \begin{scope}[xshift=10.76cm]
  \fill[gray!14] (0,0) rectangle (2.4,1.6);
  \fill[blue!14]
   (0.00000000,0.00000000) --
   (2.40000000,0.00000000) --
   (2.40000000,1.46000000) --
   (0.83333333,0.83333333) --
   (0.00000000,0.33333333) -- cycle;
  \fill[red!16]
   (1.25000000,1.00000000) --
   (2.40000000,1.00000000) --
   (2.40000000,1.46000000) -- cycle;
  \draw[gray!40,line width=.35pt]
   (0,0) rectangle (2.4,1.6);
  \draw[gray!55,densely dotted,line width=.5pt]
   (0,0) -- (1.6,1.6);
  \draw[orange!90!black,line width=1.05pt]
   (0.00000000,0.33333333) --
   (0.83333333,0.83333333) --
   (2.40000000,1.46000000);
  \draw[red!55!black,densely dashed,line width=.75pt]
   (0,1) -- (2.4,1);
  \node[
   red!55!black,anchor=south east,
   fill=white,inner sep=1pt
  ] at (2.37,.975) {$j=J_{\mathrm{res}}$};
  \draw[->,line width=.55pt]
   (0,0) -- (2.53,0) node[right] {$j'$};
  \draw[->,line width=.55pt]
   (0,0) -- (0,1.72) node[below] {$j$};
  \node[anchor=south east,inner sep=1pt]
   at (0,0) {$0$};
  \node[blue!60!black]
   at (1.25,.48) {$C_N\cap R_N$};
  \node[gray!65!black]
   at (.43,1.29) {$C_N^c$};
  \node[red!65!black,font=\scriptsize]
   at (2.10,1.17) {$C_N\cap R_N^c$};
  \node[font=\footnotesize,align=center]
   at (1.2,1.87) {(c) $d-2(r_2+\alpha')<0$};
 \end{scope}

 \end{tikzpicture}}
\caption{Prior--data balance and sample resolution. The blue, red and gray regions represent \(C_N\cap R_N\), \(C_N\cap R_N^c\) and \(C_N^c\), respectively. The orange curve gives the boundary of \(C_N\) at leading polynomial order. The input cutoff \(j=J_{\mathrm{res}}\) is shown as a dashed line, and the diagonal \(j=j'\) as a dotted line.}
\label{fig:precision-resolution}
\end{figure}

Recall the sample-resolved region \(R_N\) from Definition~\ref{def:sample-resolved}.
On \(C_N\cap R_N\), where data information dominates prior precision, we use the covariance estimate in Lemma~\ref{lem:posterior-covariance} and \eqref{eq:leading-correction-split} to bound \(h_{N,j,j'}\) by \((1+\Delta_{N,j'})/L_{j,j'}\).
On \(C_N^c\cap R_N\), prior precision dominates, so we use the prior covariance bound in \eqref{eq:noise-domination}.
Outside \(R_N\), the resolved-input comparison no longer applies, even where the balance favors the data.
The prior covariance bound, together with \eqref{eq:standard-scales}, provides sufficient decay on this input tail to preserve the contraction rate.
Figure~\ref{fig:precision-resolution} illustrates the regions used in this analysis.

\subsection{Proof of Theorem~\ref{thm:fixed}}
\label{sec:fixed-contraction}

\begin{proof}
Take the constant profile \(\theta_{j'}=(\alpha,\alpha')\).
Using \eqref{eq:operator-error-split} and \eqref{eq:output-error-split} with \(J=J_{\mathrm{out}}\), we combine the retained-band bounds in Propositions~\ref{prop:uniform-gaussian} and~\ref{prop:uniform-bias} with the output-tail bound in Lemma~\ref{lem:output-tails}.
We first evaluate the quantities on the right-hand sides of the two proposition bounds.
Applying the scale estimates in Lemma~\ref{lem:fixed-profile-scales} and the regularity bound \eqref{eq:standard-scales}, uniformly over \(0\le j'\le J_{\mathrm{out}}\), we obtain
\begin{equation}\label{eq:fixed-gaussian-input-scale}
 \scalebox{0.92}{$\displaystyle
 2^{-(t'+r_2)j'}
 \sup_{j\ge0}\left\{
 2^{-tj}d_{j,j'}\sqrt{h_{N,j,j'}}\right\}
 \lesssim_{\log}
 N^{-\gfix},
 $}
\end{equation}
and
\begin{equation}\label{eq:fixed-bias-input-scale}
 \scalebox{0.88}{$\displaystyle
 2^{-(t'+r_2)j'}
 \max_{j\le J_{\mathrm{res}}}
 \left\{
 2^{-tj}\frac{h_{N,j,j'}}{q_{j,j'}}
 \|\B^0_{j,j'}\|_{\op}
 \right\}
 \lesssim_{\log}RN^{-\gfix}.
 $}
\end{equation}

Let \(\Omega_N\) be a common sampling event on which, uniformly over \(\A_0\in\OO(s,s',R)\), the bounds in Propositions~\ref{prop:uniform-gaussian} and~\ref{prop:uniform-bias} and Lemma~\ref{lem:output-tails} hold.
Their probability bounds give \(\PP_{\U,\boldsymbol\Xi}(\Omega_N)\to1\).
On this event, applying Proposition~\ref{prop:uniform-gaussian} with \eqref{eq:fixed-gaussian-input-scale} bounds both posterior fluctuation and propagated noise on every retained output band by \(N^{-\gfix}\), up to logarithmic factors.

For shrinkage bias, \eqref{eq:fixed-bias-input-scale} controls the first term in Proposition~\ref{prop:uniform-bias}.
The remaining term satisfies
\[
 R\left(N^{-1/2}+N^{-(t-s)/d}\right)2^{-(t'-s')j'}
 \lesssim RN^{-\gfix},
\]
since \(t'>s'\) and \(\gfix\le\min\{1/2,(t-s)/d\}\) by \eqref{eq:gamma-fixed}.
Proposition~\ref{prop:uniform-bias} therefore bounds the bandwise shrinkage bias by \(RN^{-\gfix}\), up to logarithmic factors.
Summing over the \(O(\log N)\) retained bands adds only a logarithmic factor, while the output tails contribute \(o(N^{-1/2})\).
Taking posterior expectations in \eqref{eq:operator-error-split} and \eqref{eq:output-error-split} therefore gives
\begin{equation}\label{eq:fixed-posterior-mean-bound}
 \E_{\Pi_{\alpha,\alpha'}}\!\left[
 \|\A-\A_0\|_{H^t\to H^{-t'}}
 \,\middle|\,\calD_N\right]
 \le CN^{-\gfix}(\log N)^K
\end{equation}
for a sufficiently large fixed \(K\), with \(C\) and \(K\) independent of \(N\) and \(\A_0\in\OO(s,s',R)\).

For every deterministic sequence \(M_N\to\infty\), conditional Markov's inequality now gives
\begin{equation}\label{eq:fixed-final-bound}
 \Pi_{\alpha,\alpha'}\!\left(
 \|\A-\A_0\|_{H^t\to H^{-t'}}>
 M_NN^{-\gfix}(\log N)^K
 \,\middle|\,\calD_N\right)
 \le C/M_N
\end{equation}
on \(\Omega_N\), for all sufficiently large \(N\).
Outside this event, the posterior probability is at most one.
Taking sampling expectations and the supremum over \(\A_0\in\OO(s,s',R)\), we therefore bound the left-hand side by \(C/M_N+\PP_{\U,\boldsymbol\Xi}(\Omega_N^c)\), which tends to zero.
\end{proof}

\section{Adaptive contraction}
\label{sec:localization}

In the fixed-prior setting, the contraction rate is established for a prescribed parameter profile, so we can sum the bandwise error bounds directly.
In the adaptive setting, however, the regularity profile is also inferred from the observations.
We also need to identify unsuitable profiles on the retained output bands and show that they are ruled out by the hyperposterior, as detailed in Section~\ref{sec:selection-mechanisms}.
For the remaining profiles, we then sum the error bounds over these bands in Section~\ref{sec:adaptive-contraction} to prove Theorem~\ref{thm:adaptive}.
Throughout this section, we work under the assumptions of Theorem~\ref{thm:adaptive} and consider regularity profiles \(\theta\) in the hyperprior support specified by \eqref{eq:supports}.

\subsection{Bandwise parameter selection}
\label{sec:selection-mechanisms}\label{sec:weak-selection}

For \((s,s')\) in the rectangle \eqref{eq:rectangle}, set
\begin{equation}\label{eq:bandwise-threshold}
 \varepsilon_N=N^{-\gs(s,s')}\log^{K_0}(e+N),
\end{equation}
where \(\gs(s,s')\) is given by \eqref{eq:gamma-star} and \(K_0>0\) is a fixed exponent chosen below.

To identify suitable parameter profiles, we start from the error decomposition \eqref{eq:operator-error-split} and split the output bands at \(J=J_{\mathrm{out}}\) in \eqref{eq:output-error-split}.
The posterior expected output tails beyond \(J_{\mathrm{out}}\) are \(o(N^{-1/2})\), as established in Lemma~\ref{lem:output-tails}.
For the retained output bands, Propositions~\ref{prop:uniform-gaussian} and~\ref{prop:uniform-bias} provide uniform bandwise bounds for each error term.
Thus, for \(\A_0\in\OO(s,s',R)\), we define
\begin{equation}\label{eq:good-profiles}
 G_N=\left\{\theta:
 \max\{v_{N,j'}(\theta_{j'}),b_{N,j'}(\theta_{j'};\A_0)\}
 \le\varepsilon_N,\quad
 \forall\,0\le j'\le J_{\mathrm{out}}\right\},
\end{equation}
where
\[
\begin{aligned}
 v_{N,j'}(\theta_{j'})
 &=2^{-(t'+r_2)j'}\sup_{j\ge0}
   2^{-tj}d_{j,j'}\sqrt{h_{N,j,j'}(\theta)},\\
 b_{N,j'}(\theta_{j'};\A_0)
 &=2^{-(t'+r_2)j'}\max_{0\le j\le J_{\mathrm{res}}}
   2^{-tj}\frac{h_{N,j,j'}(\theta)}
                  {q_{j,j'}(\theta_{j'})}
   \|\B^0_{j,j'}\|_{\op},
\end{aligned}
\]
which are the scales appearing in the bounds for posterior fluctuation and propagated noise in Proposition~\ref{prop:uniform-gaussian} and for shrinkage bias in Proposition~\ref{prop:uniform-bias}, respectively.
The following proposition shows that the hyperposterior assigns vanishing mass to profiles outside \(G_N\).

\begin{proposition}[Exclusion of unsuitable profiles]
\label{prop:localization}
Let \(Q_N(\cdot\mid\calD_N)\) denote the hyperposterior of the regularity profile \(\theta\).
Suppose \(K_0\) in \eqref{eq:bandwise-threshold} is fixed and sufficiently large.
Then, as \(N\to\infty\),
\begin{equation}\label{eq:parameter-selection}
 \sup_{(s,s')\in\mathsf S}\;\sup_{\A_0\in\OO(s,s',R)}
 \E_{\A_0}Q_N(G_N^c\mid\calD_N)\to0.
\end{equation}
\end{proposition}
The proof of Proposition~\ref{prop:localization} is given in Appendix~\ref{app:selection}.
Conditional on the observed inputs, the likelihood \eqref{eq:likelihood-original} and the independent band priors \eqref{eq:hierarchy} allow us to apply Bayes' formula separately in each output band.
On informative output bands, we use marginal likelihood comparisons to exclude pairs with excessive shrinkage bias or posterior covariance bounds, as shown in Lemmas~\ref{lem:bias-selection}--\ref{lem:informative-variation-selection}.
On weakly informed output bands, we combine likelihood estimates with the output hyperprior \eqref{eq:output-density}, which increasingly favors smaller prior variances at finer resolutions, to exclude the remaining unsuitable pairs, as shown in Lemma~\ref{lem:weak-variation-selection}.

\subsection{Proof of Theorem~\ref{thm:adaptive}}
\label{sec:retained-error}\label{sec:adaptive-contraction}

\begin{proof}
\emergencystretch=2em
Choose \(K_0\) as in Proposition~\ref{prop:localization} and take \(K\) sufficiently large.
For a deterministic sequence \(M_N\to\infty\), we write
\[
 E_N=\left\{\|\A-\A_0\|_{H^t\to H^{-t'}}>
 M_NN^{-\gs(s,s')}(\log N)^K\right\}.
\]
Splitting the hierarchical posterior over \(G_N\) and its complement gives
\begin{equation}\label{eq:posterior-split}
 \Pi_{\mathrm{hier}}(E_N\mid\calD_N)
 \le Q_N(G_N^c\mid\calD_N)
 +\int_{G_N}\Pi_\theta(E_N\mid\calD_N)
             Q_N(d\theta\mid\calD_N).
\end{equation}
Proposition~\ref{prop:localization} controls the sampling expectation of the first term, so it remains to bound the integral over \(G_N\).

Let \(\Omega_N\) be a common sampling event on which, uniformly over \(\A_0\in\OO(s,s',R)\), the bounds in Propositions~\ref{prop:uniform-gaussian} and~\ref{prop:uniform-bias} and Lemma~\ref{lem:output-tails} hold.
For every \(\theta\in G_N\), \eqref{eq:good-profiles} gives \(\max\{v_{N,j'},b_{N,j'}\}\le\varepsilon_N\) on every retained output band.
On this event, applying Proposition~\ref{prop:uniform-gaussian} directly gives the bounds for posterior fluctuation and propagated noise at scale \(\varepsilon_N\), up to logarithmic factors.

For shrinkage bias, \(b_{N,j'}\le\varepsilon_N\) controls the first term in Proposition~\ref{prop:uniform-bias}, while the remainder is \(O(RN^{-\gs(s,s')})\), following from \eqref{eq:gamma-star} and \(t'>s'\).
Thus, the bandwise shrinkage bias is also bounded by \(\varepsilon_N\), up to logarithmic factors.
We then apply \eqref{eq:operator-error-split} and \eqref{eq:output-error-split} with \(J=J_{\mathrm{out}}\) and take posterior expectations to obtain
\begin{equation}\label{eq:adaptive-main-control}
 \sup_{\theta\in G_N}\E_{\Pi_\theta}\!\left[
 \|\A-\A_0\|_{H^t\to H^{-t'}}\,\middle|\,\calD_N\right]
 \lesssim_{\log}(J_{\mathrm{out}}+1)\varepsilon_N+o(N^{-1/2}).
\end{equation}
Since \(J_{\mathrm{out}}=O(\log N)\) and \(\gs(s,s')\le1/2\), the right-hand side is at most \(CN^{-\gs(s,s')}(\log N)^K\), with the constant, logarithmic power and remainder uniform over \(\mathsf S\) and the corresponding operator balls.

By conditional Markov's inequality, \eqref{eq:adaptive-main-control} bounds the integral in \eqref{eq:posterior-split} by \(C/M_N\) on \(\Omega_N\).
Outside this event, the posterior probability is at most one.
Taking sampling expectations therefore yields
\begin{equation}\label{eq:final-posterior-bound}
 \E_{\A_0}\Pi_{\mathrm{hier}}(E_N\mid\calD_N)
 \le \E_{\A_0}Q_N(G_N^c\mid\calD_N)
 +\PP_{\U,\boldsymbol\Xi}(\Omega_N^c)+C/M_N.
\end{equation}
By Proposition~\ref{prop:localization}, the expected hyperposterior mass outside \(G_N\) tends to zero, while \(\PP_{\U,\boldsymbol\Xi}(\Omega_N^c)=o(1)\).
Since both limits are uniform over \((s,s')\in\mathsf S\) and \(\A_0\in\OO(s,s',R)\), taking \(M_N\to\infty\) in \eqref{eq:final-posterior-bound} proves the theorem.
\end{proof}

\section{Conclusions, discussion, and future directions}\label{sec:discussion}

This paper has established posterior contraction rates for learning bounded linear operators between Sobolev spaces under a natural Gaussian prior.
We have also constructed a multiscale hierarchical prior whose posterior adapts to unknown regularity parameters and contracts at the minimax rate, up to logarithmic factors.
These rates are two-sided analogues of those in nonparametric regression, and they reveal distinctive features of Bayesian operator learning.

We have focused on bounded linear operators.
An important avenue for future research is the Bayesian learning of other classes of operators.
Existing work has studied the learning of Green's functions and PDE solution operators \citep{BoulleTownsend2023,SchaeferOwhadi2024,WangTownsend2025}, pseudo-differential operators \citep{ChenSanzAlonso2026PDO}, Lipschitz and Fr\'echet differentiable operators \citep{KovachkiLanthalerMhaskar2024}, holomorphic operators \citep{ReinhardtWangZech2026}, and solution operators for semi-linear PDEs \citep{chandramoorthy2026spectral,schaeffer2026neural}.
It would be interesting to study structured linear and nonlinear operators from a Bayesian perspective and to quantify the uncertainty in predictions when the learned operators serve as surrogates.

\Needspace{6\baselineskip}
\begin{acks}[Acknowledgments]
The authors were partly funded by the NSF CAREER award DMS-2237628.
Generative AI tools were used to assist with manuscript revision and \LaTeX{} preparation, and the authors take full responsibility for the final manuscript.
\end{acks}

\bibliographystyle{ba2}
\bibliography{references}

\clearpage
\appendix


\section{Proofs for Section~\ref{sec:prior-construction}}\label{app:counterexamples}
\label{app:shared-pair}
In this section, we construct a sequence of truth operators \(\A_{0,N}\in\OO(0,0.35,R)\) to prove the failure of uniform adaptation under a single shared regularity pair in Proposition~\ref{prop:shared-pair-failure}.
The construction and posterior analysis rely on the matrix formulation and posterior formulas in Sections~\ref{sec:spectral-regression}--\ref{sec:posterior-decomposition} of the main text, with proofs given in Section~\ref{app:regression-bounds} below.

To construct \(\A_{0,N}\), we place a single nonzero coefficient in the coarsest input band \(j=0\), with all remaining coefficients set to zero.
We choose its output band fine enough that the parameter values favored by the infinitely many zero output bands induce too small a prior variance to recover this coefficient accurately, but not so fine that the resulting error in the target norm falls below the matched rate.
Let \(\phi_0\) denote the eigenfunction in the coarsest input band \(\Lambda_0\).
Set \(j'_N=\lfloor(5/2)\log_2N\rfloor\), and choose \(\lambda'_N\in\Lambda_{j'_N}\).
Define
\begin{equation}\label{eq:shared-truth}
 \A_{0,N}\phi_\lambda
 =
 \begin{cases}
  b_N^0\phi_{\lambda'_N}, & \lambda=0,\\
  0, & \lambda\ne0,
 \end{cases}
 \qquad b_N^0=R_0\,2^{0.35j'_N},
\end{equation}
with fixed \(0<R_0<R\), ensuring \(\A_{0,N}\in\OO(0,0.35,R)\).

\begin{lemma}[Hyperposterior support]
\label{lem:shared-parameter-restriction}
In the setting of Proposition~\ref{prop:shared-pair-failure}, let \(Q_N(\cdot\mid\calD_N)\) denote the hyperposterior of \(\alpha'\).
For the truth \(\A_{0,N}\) in \eqref{eq:shared-truth}, we have, for every \(N\ge1\),
\begin{equation}\label{eq:shared-support-exclusion}
 Q_N\!\left((1/4,0.4]\mid\calD_N\right)=0,
 \qquad \PP_{\A_{0,N}}\text{-almost surely}.
\end{equation}
\end{lemma}

\begin{proof}
The construction \eqref{eq:shared-truth} sets all coefficients in output bands \(j'>j'_N\) to zero, so the observations in these bands contain only noise.
We construct an auxiliary statistic from these observations to exclude \(\alpha'>1/4\) from the hyperposterior.

\emph{Auxiliary statistic.} Fix \(N\ge1\).
For \(j'>j'_N\), the observations under \(\A_{0,N}\) are standard Gaussian noise, so \(\E_{\A_{0,N}}[\|\Y_{j'}\|_{\mathrm{F}}^2\mid\U]=Nm_{j'}\).
Define
\[
 Z_{j'}=
 \frac{\|\Y_{j'}\|_{\mathrm{F}}^2-Nm_{j'}}{j'\sqrt{Nm_{j'}}},
\]
with the factor \(j'^{-1}\) chosen to make the variances summable over the output bands.
A direct calculation gives \(\E_{\A_{0,N}}[Z_{j'}\mid\U]=0\) and \(\Var_{\A_{0,N}}(Z_{j'}\mid\U)=2/j'^2\).
Chebyshev's inequality and the Borel--Cantelli lemma therefore give \(Z_{j'}\to0\) as \(j'\to\infty\) under \(\A_{0,N}\), almost surely.
For observations under the prior \(\Pi_{0,\alpha'}\), the Gaussian observation model \eqref{eq:standardized} and predictive covariance \eqref{eq:KR} give
\[
 \E[Z_{j'}\mid\U,\alpha']
 =\frac{\sqrt{m_{j'}/N}}{j'}
   \tr(\mathbf R_{(0,\alpha'),j'}-\mathbf I_N),
 \qquad
 \Var(Z_{j'}\mid\U,\alpha')
 =\frac{2\tr(\mathbf R_{(0,\alpha'),j'}^2)}{Nj'^2}.
\]

The prior variances \eqref{eq:q-adaptive} satisfy \(q_{j,j'}(0,\alpha')\le Cq_{0,j'}(0,\alpha')\), while the input covariance \eqref{eq:covariances} gives \(0<\|\U_0\|_{\mathrm{F}}^2\le\sum_j\|\U_j\|_{\mathrm{F}}^2<\infty\) almost surely.
Summing the block traces in the predictive covariance \eqref{eq:KR} therefore yields
\[
  c_{\U}q_{0,j'}(0,\alpha')
  \le \tr(\mathbf R_{(0,\alpha'),j'}-\mathbf I_N)
  =\sum_{j\ge0}q_{j,j'}(0,\alpha')\|\U_j\|_{\mathrm{F}}^2
  \le C_{\U}q_{0,j'}(0,\alpha'),
\]
for positive finite constants \(c_{\U}\) and \(C_{\U}\).
Since \(\mathbf R_{(0,\alpha'),j'}-\mathbf I_N\succeq0\), we also have
\[
  \tr(\mathbf R_{(0,\alpha'),j'}^2)
  \le N+2\tr(\mathbf R_{(0,\alpha'),j'}-\mathbf I_N)
  +\bigl[\tr(\mathbf R_{(0,\alpha'),j'}-\mathbf I_N)\bigr]^2.
\]
The prior variance \eqref{eq:q-adaptive} gives
\begin{equation}\label{eq:shared-q0}
  q_{0,j'}(0,\alpha')\asymp(1+j')^{-2p}2^{(2\alpha'-1)j'},
  \qquad \alpha'\in[0.2,0.4].
\end{equation}
Substituting these estimates and the band dimension \(m_{j'}\asymp2^{j'}\) from \eqref{eq:spectral-bands} into the moments above gives
\[
 \E[Z_{j'}\mid\U,\alpha']
 \ge c(\U,N)\frac{2^{(2\alpha'-1/2)j'}}
 {j'(1+j')^{2p}},
 \qquad
 \Var(Z_{j'}\mid\U,\alpha')
 \le C(\U,N)j'^{-2},
\]
where \(C(\U,N)<\infty\) is independent of \(j'\) and \(\alpha'\).
For each \(\alpha'\in(1/4,0.4]\), the predictive mean diverges as \(j'\to\infty\).
The variance bounds are summable throughout the hyperprior support \([0.2,0.4]\).
Applying Chebyshev's inequality and the Borel--Cantelli lemma therefore gives \(Z_{j'}\to\infty\) as \(j'\to\infty\), almost surely under the predictive model with prior \(\Pi_{0,\alpha'}\).
Consequently, for \(\alpha'\in(1/4,0.4]\),
\begin{equation}\label{eq:shared-tail-probabilities}
 \PP_{\A_{0,N}}(\lim_{j'\to\infty}Z_{j'}=0\mid\U)=1,
 \qquad
 \int\PP_{\A}(\lim_{j'\to\infty}Z_{j'}=0\mid\U)\,
 \Pi_{0,\alpha'}(d\A)=0.
\end{equation}

\emph{Hyperposterior support.} We use the limiting behavior of the auxiliary statistic to identify the hyperposterior support.
Applying Bayes' formula \eqref{eq:bayes-formula} to the hierarchy in Section~\ref{sec:shared-pair} gives
\[
 Q_N(d\alpha'\mid\calD_N)\,
 \PP_\Pi(d\Y\mid\U)
 =
 \left[
   \int\PP_{\A}(d\Y\mid\U)\,
        \Pi_{0,\alpha'}(d\A)
 \right]g(\alpha')\,d\alpha',
\]
where \(\PP_\Pi\) is the prior predictive law in \eqref{eq:bayes-formula}.
The tail probability under \(\Pi_{0,\alpha'}\) in \eqref{eq:shared-tail-probabilities} therefore gives
\[
 \mathbf 1_{\{\lim_{j'\to\infty}Z_{j'}=0\}}
 Q_N((1/4,0.4]\mid\calD_N)=0,
 \qquad
 \PP_\Pi(\,\cdot\mid\U)\text{-almost surely}.
\]

To show that the hyperposterior excludes \(\alpha'>1/4\) under \(\PP_{\A_{0,N}}\), we establish \(\PP_{\A_{0,N}}(\,\cdot\mid\U) \ll\PP_\Pi(\,\cdot\mid\U)\).
By the observation model \eqref{eq:standardized} and Gaussian prior in Lemma~\ref{lem:whitened-regression}, the columns \(\Y_{\cdot,\lambda'}\) are independent conditional on \(\U\) and \(\alpha'\).
For \(\lambda'\in\Lambda_{j'}\), their distribution is \(\NN(0,\mathbf R_{(0,\alpha'),j'})\), with predictive covariance given by \eqref{eq:KR}.
Under \(\A_{0,N}\), these columns have covariance \(\mathbf I_N\), and only \(\Y_{\cdot,\lambda'_N}\) has a nonzero mean \(b_N^0\U_{\cdot,0}\).
For \(0.2<\alpha'<1/4\), the estimate \(\tr(\mathbf R_{(0,\alpha'),j'}-\mathbf I_N) \le C_{\U}q_{0,j'}(0,\alpha')\) and the prior variance estimate \eqref{eq:shared-q0} give
\begin{equation}\label{eq:shared-covariance-sum}
 \sum_{j'\ge0}m_{j'}
 \|\mathbf R_{(0,\alpha'),j'}-\mathbf I_N\|_{\mathrm{F}}^2
 \le C(\U,N)
 \sum_{j'\ge0}(1+j')^{-4p}2^{(4\alpha'-1)j'}
 <\infty.
\end{equation}
Applying the Gaussian product criterion of \citet{Kakutani1948} and using the positivity of \(g\) on \((0.2,1/4)\), we obtain
\begin{equation}\label{eq:shared-observation-domination}
 \PP_{\A_{0,N}}(\,\cdot\mid\U)
 \ll \PP_\Pi(\,\cdot\mid\U).
\end{equation}
Using the absolute continuity in \eqref{eq:shared-observation-domination} and the limiting behavior of \(Z_{j'}\) under \(\A_{0,N}\) in \eqref{eq:shared-tail-probabilities}, we obtain, \(\PP_{\A_{0,N}}(\,\cdot\mid\U)\)-almost surely,
\[
 Q_N((1/4,0.4]\mid\calD_N)
 =
 \mathbf 1_{\{\lim_{j'\to\infty}Z_{j'}=0\}}
 Q_N((1/4,0.4]\mid\calD_N)
 =0.
\]
Averaging over the inputs proves \eqref{eq:shared-support-exclusion}.
\end{proof}

\begin{proof}[Proof of Proposition~\ref{prop:shared-pair-failure}]
We use Lemma~\ref{lem:shared-parameter-restriction} to show that the posterior coefficient \(\B_{0,\lambda'_N}\) is small relative to the nonzero truth coefficient \(b_N^0\).
The resulting coefficient error has target-weighted size of order \(N^{-1/4}\), yielding the posterior lower bound in \eqref{eq:shared-pair-failure}.

By Lemma~\ref{lem:shared-parameter-restriction}, the hyperposterior is supported on \([0.2,1/4]\).
On this range, the prior variance estimate \eqref{eq:shared-q0}, with \(j'_N=\lfloor(5/2)\log_2N\rfloor\), gives \(q_{0,j'_N}(0,\alpha')\le CN^{-5/4}\), uniformly in \(\alpha'\).
Since \(\mathbf R_{(0,\alpha'),j'_N}\succeq\mathbf I_N\), the Gaussian posterior formulas in Proposition~\ref{prop:conditional-posterior} give
\begin{equation}\label{eq:shared-random-design-update}
 \E_{\Pi_{0,\alpha'}}\!\left[
 |\B_{0,\lambda'_N}|^2\mid\calD_N\right]
 \le q_{0,j'_N}(0,\alpha')
 +q_{0,j'_N}(0,\alpha')^2
 \|\U_{\cdot,0}\|_2^2
 \|\Y_{\cdot,\lambda'_N}\|_2^2.
\end{equation}
By the observation model \eqref{eq:standardized}, \(\Y_{\cdot,\lambda'_N} =b_N^0\U_{\cdot,0}+\boldsymbol\Xi_{\cdot,\lambda'_N}\).
A direct calculation gives
\[
 \E_{\A_{0,N}}\!\left[
 \|\U_{\cdot,0}\|_2^2
 \|\Y_{\cdot,\lambda'_N}\|_2^2\right]
 \lesssim N^2(1+|b_N^0|^2).
\]
We average \eqref{eq:shared-random-design-update} with respect to \(Q_N(d\alpha'\mid\calD_N)\) on \([0.2,1/4]\).
Since \(|b_N^0|^2\asymp N^{7/4}\) by \eqref{eq:shared-truth}, applying Markov's inequality yields
\begin{equation}\label{eq:shared-coefficient-tail}
 \E_{\A_{0,N}}\!\left[
 \Pi_N\!\left(
 |\B_{0,\lambda'_N}|>\frac{|b_N^0|}{2}
 \,\middle|\,\calD_N\right)\right]
 \le C_{R_0}N^{-1/2}\longrightarrow0,
\end{equation}
where \(C_{R_0}\) is independent of \(N\).

Thus the coefficient error is at least \(|b_N^0|/2\) with posterior probability tending to one in \(\PP_{\A_{0,N}}\)-probability.
The construction \eqref{eq:shared-truth} gives
\begin{equation}\label{eq:shared-active-size}
 2^{-0.45j'_N}|b_N^0|
 =R_0\,2^{-0.10j'_N}\asymp R_0\,N^{-1/4}.
\end{equation}
Together with the target norm bound \eqref{eq:standardized-loss}, this proves \eqref{eq:shared-pair-failure}.
\end{proof}

\section{Proofs for Section~\ref{sec:geometry}}
\label{app:regression-bounds}

Throughout this section, we consider a prescribed regularity profile \(\theta\) as in \eqref{eq:parameter-profile}, where \(\theta_{j'}=(\alpha_{j'},\alpha'_{j'})\) is the parameter pair in output band \(j'\).
For the fixed-prior analysis, we fix the truth regularities \((s,s')\) and use the constant profile \(\theta_{j'}=(\alpha,\alpha')\) under the assumptions of Theorem~\ref{thm:fixed}.
For the adaptive analysis, we work under the assumptions of Theorem~\ref{thm:adaptive}, with each \(\theta_{j'}\) in the hyperprior support specified by \eqref{eq:supports} and \((s,s')\) in the rectangle defined in \eqref{eq:rectangle}.

\subsection{Bandwise Gaussian regression}
\label{app:foundation}

\begin{proof}[Proof of Lemma~\ref{lem:whitened-regression}]
Fix an output band \(j'\).
Multiplying the matrix observation model in Section~\ref{sec:spectral-regression} on the right by \(\mathbf C_{w,j'}^{-1/2}\) gives the whitened regression \eqref{eq:standardized}.
By \eqref{eq:covariances}, the rows of \(\mathbf W_{j'}\) are independent Gaussian vectors with covariance \(\mathbf C_{w,j'}\), so \(\boldsymbol\Xi_{j'}\) has independent standard Gaussian entries.
For the prior distribution, recall the matrix form of \eqref{eq:adaptive-prior}:
\[
 \mathbf A_{j,j'}
 =\frac{\tau\rho_{j,j'}}{d_{j,j'}}
  2^{\alpha_{j'}j+(r_2+\alpha'_{j'})j'}
  \mathbf C_{w,j'}^{1/2}\mathbf G_{j,j'},
\]
where \(\mathbf G_{j,j'}\) has independent standard Gaussian entries.
Multiplying on the left by \(\mathbf C_{w,j'}^{-1/2}\) and transposing shows that, conditional on \(\theta\), the entries of \(\B_{j,j'}\) are independent centered Gaussians with variance \(q_{j,j'}(\theta_{j'}) =\tau^2\rho_{j,j'}^2d_{j,j'}^{-2} 2^{2\alpha_{j'}j+2(r_2+\alpha'_{j'})j'}\).
Independence across input blocks then gives the column covariance in \eqref{eq:q-adaptive}.

For the regularity bound, we apply the Sobolev weights \(2^{-sj}\) and \(2^{-s'j'}\) to the blocks of \(\A_0\) and use \(\mathbf C_{w,j'}^{1/2}\asymp 2^{-r_2j'}\mathbf I_{m_{j'}}\) from \eqref{eq:spectral-bands} to obtain
\begin{equation}\label{eq:full-source-norm}
 \|\A_0\|_{H^s\to H^{-s'}}
 \asymp\|\D^{-s}\B^0\D^{-(s'+r_2)}\|_{\op}.
\end{equation}
Restricting the weighted matrix to block \((j,j')\) and using \(\A_0\in\OO(s,s',R)\) in \eqref{eq:source-loss} proves \eqref{eq:standard-scales}.
The target loss in \eqref{eq:standardized-loss} follows by applying the same norm equivalence to \(\A-\A_0\), with \(t,t'\) in place of \(s,s'\).
\end{proof}

\subsection{Posterior distribution and error decomposition}
\label{app:posterior-kernel}

In this subsection, we derive the posterior formulas and error decomposition in Proposition~\ref{prop:conditional-posterior} for a prescribed regularity profile.
We then prove the covariance comparison \eqref{eq:noise-domination} in Remark~\ref{rem:error-controls}.

\begin{proof}[Proof of Proposition~\ref{prop:conditional-posterior}]
Fix an output band \(j'\) and a regularity profile \(\theta\).
We first show that the prior predictive covariance \(\mathbf R_{\theta,j'}\) in \eqref{eq:KR} is well defined almost surely.
Using the block-diagonal prior covariance \eqref{eq:q-adaptive} and applying Tonelli's theorem to the nonnegative block traces, we obtain
\begin{equation}\label{eq:observation-trace}
\E_\U\tr(\mathbf R_{\theta,j'}-\mathbf I_N)=\E_\U\tr(\U\mathbf K_{\theta,j'}\U^{\mathsf T})=\sum_j q_{j,j'}\E_\U\|\U_j\|_{\mathrm{F}}^2=N\sum_j q_{j,j'}\tr\mathbf C_{u,j}.
\end{equation}
Here \(\mathbf C_{u,j}\) is the covariance of each row of \(\U_j\), and \eqref{eq:input-block-covariance} gives \(\tr\mathbf C_{u,j}\lesssim m_j2^{-2r_1j}\).
Combining this bound with \(m_j\le d_{j,j'}^2\) and the prior variances \eqref{eq:q-adaptive} gives \(q_{j,j'}\tr\mathbf C_{u,j} \lesssim 2^{-2(r_1-\alpha_{j'})j}\) for this fixed output band.
Since \(\alpha_{j'}<r_1\), the series in \eqref{eq:observation-trace} is finite, so \(\mathbf R_{\theta,j'}\) is well defined almost surely.
For the hierarchy, \(q_{j,j'}(\theta_{j'}) \le q_{j,j'}(\alpha_+,\alpha'_+)\).
Applying the same argument at the upper endpoints \((\alpha_+,\alpha'_+)\) shows that \(\mathbf R_{\theta,j'}\) is well defined for every supported profile on a common event of probability one.

Under the Gaussian prior \eqref{eq:q-adaptive}, each column of \(\B_{\cdot,j'}\) has covariance \(\mathbf K_{\theta,j'}\).
Conditional on \(\U\), the regression \eqref{eq:standardized} gives covariance \(\mathbf R_{\theta,j'}\) for its observation column in \(\Y_{j'}\), and cross-covariance \(\mathbf K_{\theta,j'}\U^{\mathsf T}\).
For finite restrictions of each coefficient column, applying the Gaussian conditioning formula in \citet[Theorem~1.2.11]{Muirhead1982} gives the conditional mean and covariance.
These Gaussian distributions are consistent under finite-dimensional restrictions and hence define the posterior version used throughout, with mean \eqref{eq:post-mean} and covariance \eqref{eq:post-cov}.
The independence of the prior coefficients and observation noises across columns and output bands gives the stated posterior factorization.
Finally, substituting the whitened regression \eqref{eq:standardized} into the posterior mean \eqref{eq:post-mean} and using the linearity of \(\mathcal M_{\theta,j'}\) gives the error decomposition \eqref{eq:ZNS}.
\end{proof}

\begin{proof}[Proof of the covariance comparison \eqref{eq:noise-domination}]
Fix \(\theta\) and \(j'\), and set \(\mathbf X=\U\mathbf K_{\theta,j'}^{1/2}\).
The trace bound \eqref{eq:observation-trace} gives \(\tr(\mathbf X\mathbf X^{\mathsf T})<\infty\) almost surely, and the prior predictive covariance \eqref{eq:KR} becomes \(\mathbf R_{\theta,j'}=\mathbf I_N+\mathbf X\mathbf X^{\mathsf T}\).
Using the posterior formulas \eqref{eq:post-mean}--\eqref{eq:post-cov} and applying the inequality \(x/(1+x)^2\le(1+x)^{-1}\le1\), \(x\ge0\), to \(\mathbf X^{\mathsf T}\mathbf X\), we obtain, for each \(\lambda'\in\Lambda_{j'}\),
\begin{equation}\label{eq:supp-covariance-domination}
\begin{aligned}
 \Cov(\mathbf N_{\theta,\cdot,\lambda'}\mid\U)
 &= \mathbf K_{\theta,j'}\U^{\mathsf T}
    \mathbf R_{\theta,j'}^{-2}\U\mathbf K_{\theta,j'}\\
 &= \mathbf K_{\theta,j'}^{1/2}\mathbf X^{\mathsf T}
    (\mathbf I_N+\mathbf X\mathbf X^{\mathsf T})^{-2}
    \mathbf X\mathbf K_{\theta,j'}^{1/2}
    \preceq\boldsymbol\Sigma_{\theta,j'}
    \preceq\mathbf K_{\theta,j'},
\end{aligned}
\end{equation}
which proves \eqref{eq:noise-domination}.
\end{proof}

\subsection{Posterior covariance bounds and output tails}\label{app:common}\label{app:remote}

In this subsection, we bound the failure probability of the input event \(\Omega_N^{\mathsf U}\) in Lemma~\ref{lem:posterior-covariance} and use the estimates on this event to prove the posterior covariance bound.
We also specify the constant \(C_{\mathrm{out}}\) in the output cutoff \eqref{eq:output-cutoff} and prove the output-tail bounds in Lemma~\ref{lem:output-tails}.

\begin{proof}[Proof of Lemma~\ref{lem:posterior-covariance}]
We first control the failure probability of \(\Omega_N^{\mathsf U}\) by analyzing the comparisons for resolved and unresolved inputs separately, and then derive the posterior covariance bound \eqref{eq:V-comparison} on this event.

\emph{Comparison for resolved inputs.} By the spectral decomposition \eqref{eq:spectral-bands} and the resolution threshold in Definition~\ref{def:sample-resolved}, we obtain \(\sum_{j\in I}m_j\le8\,2^{dJ_{\mathrm{res}}}\le N/2\) for all sufficiently large \(N\).
Applying the Gaussian matrix estimate in \citet[Corollary~5.35]{Vershynin2012} to \(\U_I\mathbf C_{u,I}^{-1/2}\) gives \(\U_I^{\mathsf T}\U_I\asymp N\mathbf C_{u,I}\) with failure probability at most \(Ce^{-cN}\).

\emph{Comparison for unresolved inputs.} We first estimate \(\|\U_j\|_{\op}^2\) for \(j>J_{\mathrm{res}}\).
Applying the same Gaussian matrix estimate to \(\U_j\mathbf C_{u,j}^{-1/2}\), and using the input covariance \eqref{eq:input-block-covariance} and \(m_j\gtrsim N\), gives \(\|\U_j\|_{\op}^2\lesssim m_j2^{-2r_1j}\) with failure probability at most \(Ce^{-cm_j}\).
Since \(\sum_{j>J_{\mathrm{res}}}Ce^{-cm_j}\le Ce^{-cN}\), these bounds hold simultaneously for all \(j>J_{\mathrm{res}}\) with failure probability at most \(Ce^{-cN}\).

We next estimate \(\mathbf R_{I^c,\theta,j'}-\mathbf I_N\).
For the upper bound, the preceding estimate and the input covariance \eqref{eq:input-block-covariance} give, on this event, \(\U_j\U_j^{\mathsf T}\preceq C m_j2^{-2r_1j}\mathbf I_N\asymp\tr(\mathbf C_{u,j})\mathbf I_N\).
Multiplying by the prior variances and summing yields
\[
 \mathbf R_{I^c,\theta,j'}-\mathbf I_N
 =\sum_{j>J_{\mathrm{res}}}
   q_{j,j'}(\theta_{j'})\U_j\U_j^{\mathsf T}
 \preceq C\Delta_{N,j'}(\theta)\mathbf I_N.
\]

For the lower bound, we compare \(\Delta_{N,j'}(\theta)\) with a single unresolved block.
Choose a fixed integer \(k\ge1\) such that \(m_{J_{\mathrm{res}}+k}\ge4N\), so that the input block has enough columns relative to the \(N\) observations to be well conditioned with high probability.
Take \(\alpha_+=\alpha\) for the fixed prior and use the upper endpoint in \eqref{eq:supports} for the hierarchy.
The input covariance \eqref{eq:input-block-covariance} and prior variances \eqref{eq:q-adaptive} give geometric decay of the summands in \eqref{eq:Delta}, with exponent \(2(r_1-\alpha_+)-d>0\).
Summing these terms and using that \(k\) is fixed, we obtain
\begin{equation}\label{eq:tail-scale-equivalence}
 \Delta_{N,j'}(\theta)
 \asymp q_{J_{\mathrm{res}}+k,j'}(\theta_{j'})
         \tr\mathbf C_{u,J_{\mathrm{res}}+k}
 \asymp N2^{-2r_1J_{\mathrm{res}}}
         q_{J_{\mathrm{res}},j'}(\theta_{j'}).
\end{equation}

Applying the same Gaussian matrix estimate to \((\U_{J_{\mathrm{res}}+k} \mathbf C_{u,J_{\mathrm{res}}+k}^{-1/2})^{\mathsf T}\), and using the input covariance \eqref{eq:input-block-covariance}, gives \(\U_{J_{\mathrm{res}}+k} \U_{J_{\mathrm{res}}+k}^{\mathsf T} \succeq c\tr\mathbf C_{u,J_{\mathrm{res}}+k}\,\mathbf I_N\) with failure probability at most \(Ce^{-cN}\).
Together with \eqref{eq:tail-scale-equivalence}, this gives
\[
 \mathbf R_{I^c,\theta,j'}-\mathbf I_N
 \succeq
 q_{J_{\mathrm{res}}+k,j'}(\theta_{j'})
 \U_{J_{\mathrm{res}}+k}
 \U_{J_{\mathrm{res}}+k}^{\mathsf T}
 \succeq c\Delta_{N,j'}(\theta)\mathbf I_N.
\]
Both upper and lower bounds hold simultaneously over all output bands and prescribed profiles.
Combining the failure probabilities proves \(\PP_\U(\Omega_N^{\mathsf U})\ge1-Ce^{-cN}\).

\emph{Posterior covariance.} On \(\Omega_N^{\mathsf U}\), we have \(\mathbf R_{I^c,\theta,j'} \asymp(1+\Delta_{N,j'}(\theta))\mathbf I_N\) and \(\U_I^{\mathsf T}\U_I\asymp N\mathbf C_{u,I}\).
Substituting these estimates into the posterior covariance formula on \(I\) in Section~\ref{sec:bandwise-bounds} gives
\begin{equation}\label{eq:prefix-posterior-covariance}
 (\boldsymbol\Sigma_{\theta,j'})_I
 \asymp
 \left[
 \mathbf K_{I,\theta,j'}^{-1}
 +\frac{N\mathbf C_{u,I}}
        {1+\Delta_{N,j'}(\theta)}
 \right]^{-1}.
\end{equation}
For \(j\in I\), taking the \(j\)-th diagonal block and using the input covariance \eqref{eq:input-block-covariance} and prior variances \eqref{eq:q-adaptive} gives \eqref{eq:V-comparison}, with \(h_{N,j,j'}\) as in \eqref{eq:shrinkage-comparison-factor}.
For \(j\notin I\), the covariance comparison \eqref{eq:supp-covariance-domination} gives the same bound with \(h_{N,j,j'}=q_{j,j'}\).
\end{proof}

\begin{definition}[Standardized noise event \(\Omega_N^{\boldsymbol\Xi}\)]
\label{def:standardized-noise-event}
For a sufficiently large fixed \(C\), let
\begin{equation}\label{eq:noise-size-event}
 \Omega_N^{\boldsymbol\Xi}
 =\left\{\|\boldsymbol\Xi_{j'}\|_{\op}
 \le C(\sqrt N+\sqrt{m_{j'}})\text{ for every }j'\ge0\right\}.
\end{equation}
\end{definition}

For each output band \(j'\), applying the Gaussian matrix estimate in \citet[Corollary~5.35]{Vershynin2012} with \(t=\sqrt{N+m_{j'}}\) gives a failure probability at most \(2e^{-c(N+m_{j'})}\).
Since \(m_{j'}\asymp2^{dj'}\), summing over the output bands yields
\begin{equation}\label{eq:standardized-noise-probability}
 \PP_{\boldsymbol\Xi}(\Omega_N^{\boldsymbol\Xi})
 \ge 1-2\sum_{j'\ge0}e^{-c(N+m_{j'})}
 \ge 1-Ce^{-cN}.
\end{equation}\par

\begin{proof}[Proof of Lemma~\ref{lem:output-tails}]
We show how to choose \(C_{\mathrm{out}}\) in the output cutoff \eqref{eq:output-cutoff} so that each of the three tails in \eqref{eq:common-output-tails} is \(o(N^{-1/2})\), uniformly over the prescribed profiles and truths.
To this end, we estimate each output band \(j'>J_{\mathrm{out}}\) on the event \(\Omega_N^{\mathrm{out}} =\Omega_N^{\mathsf U}\cap\Omega_N^{\boldsymbol\Xi}\).
In the adaptive setting, we use the endpoints of the hyperprior support \eqref{eq:supports} and truth regularity range \eqref{eq:rectangle}, while for the fixed prior we take \(\alpha_-=\alpha_+=\alpha\), \(\alpha'_+=\alpha'\) and \(s'_+=s'\).

\emph{Posterior fluctuation and propagated noise.} Applying the covariance comparison \eqref{eq:noise-domination} and the Gaussian matrix estimate in \citet[Proposition~10.1]{HalkoMartinssonTropp2011}, we obtain
\begin{equation}\label{eq:svd-main}
 \E_{\Pi_\theta}[\|(\mathbf Z_\theta)_{j,j'}\|_{\op}
 \mid\calD_N]\lesssim d_{j,j'}\sqrt{q_{j,j'}},
 \quad
 \|(\mathbf N_\theta)_{j,j'}\|_{\op}
 \le\sqrt{q_{j,j'}}\|\boldsymbol\Xi_{j'}\|_{\op}.
\end{equation}
Take \(C_{\mathrm{out}}>1/d\).
By the spectral decomposition \eqref{eq:spectral-bands} and the output cutoff \eqref{eq:output-cutoff}, \(m_{j'}\asymp2^{dj'}\gtrsim N^{dC_{\mathrm{out}}}\ge N\) for \(j'>J_{\mathrm{out}}\).
Substituting the noise estimate \(\|\boldsymbol\Xi_{j'}\|_{\op} \lesssim\sqrt{m_{j'}}\le d_{j,j'}\) from \eqref{eq:noise-size-event} into \eqref{eq:svd-main} gives \(\|(\mathbf N_\theta)_{j,j'}\|_{\op} \lesssim d_{j,j'}\sqrt{q_{j,j'}}\).
The prior variances \eqref{eq:q-adaptive} give
\begin{equation}\label{eq:weighted-prior-band}
 2^{-(t'+r_2)j'}\sum_{j\ge0}2^{-tj}d_{j,j'}\sqrt{q_{j,j'}}
 =\tau 2^{-(t'-\alpha'_{j'})j'}
       \sum_{j\ge0}\rho_{j,j'}2^{-(t-\alpha_{j'})j}
 \lesssim 2^{-(t'-\alpha'_+)j'},
\end{equation}
uniformly over the prescribed profiles, since \(t>\alpha_+\).
Summing the blockwise estimates over the input blocks with the target weights \eqref{eq:standardized-loss} therefore gives \(O(2^{-(t'-\alpha'_+)j'})\) for both bandwise contributions.

\emph{Shrinkage bias.} For the shrinkage bias in \eqref{eq:ZNS}, we have \((\mathbf S_\theta)_{\cdot,j'}=\B^0_{\cdot,j'} -\mathcal M_{\theta,j'}(\U\B^0_{\cdot,j'})\).
For the first term, the norm bound from \eqref{eq:full-source-norm} and \(t>s\) give
\[
 2^{-(t'+r_2)j'}\|\D^{-t}\B^0_{\cdot,j'}\|_{\op}
 \lesssim R\,2^{-(t'-s')j'}.
\]
To bound \(\mathcal M_{\theta,j'}(\U\B^0_{\cdot,j'})\), we first use \(q_{j,j'}\U_j\U_j^{\mathsf T} \preceq\mathbf R_{\theta,j'}\) to obtain
\begin{equation}\label{eq:posterior-response-bound}
 \|q_{j,j'}\U_j^{\mathsf T}
   \mathbf R_{\theta,j'}^{-1/2}\|_{\op}
 \le\sqrt{q_{j,j'}}
 \lesssim 2^{\alpha_+j}\sqrt{q_{0,j'}}.
\end{equation}
The last inequality follows from the prior variances \eqref{eq:q-adaptive}, since \(\alpha_{j'}\le\alpha_+\), \(\rho_{j,j'}\le\rho_{0,j'}\) and \(d_{j,j'}\ge d_{0,j'}\).
On \(\Omega_N^{\mathsf U}\), the estimates in Lemma~\ref{lem:posterior-covariance} give \(\|\mathbf R_{\theta,j'}^{-1/2}\|_{\op}\lesssim(1+\Delta_{N,j'})^{-1/2}\) and \(\|\U\D^s\|_{\op}\le\bigl(\sum_{j\ge0}2^{2sj}\|\U_j\|_{\op}^2\bigr)^{1/2}\lesssim\sqrt N\), since \(r_1-s>d/2\).
The norm bound from \eqref{eq:full-source-norm} then gives \(\|\U\B^0_{\cdot,j'}\|_{\op} \lesssim R\sqrt N\,2^{(r_2+s')j'}\).
Since \(t>\alpha_+\), summing over the input blocks with weights \(2^{-tj}\) and multiplying by the output weight \(2^{-(t'+r_2)j'}\) gives
\begin{equation}\label{eq:remote-output-mean-bound}
\begin{aligned}
 2^{-(t'+r_2)j'}
 \|\D^{-t}\mathcal M_{\theta,j'}
   (\U\B^0_{\cdot,j'})\|_{\op}
 &\lesssim
 R\sqrt{\frac{Nq_{0,j'}}{1+\Delta_{N,j'}}}\,
 2^{-(t'-s')j'}\\
 &\lesssim
 R\log^K(e+N)N^{1/2+(r_1-\alpha_-)/d}
 2^{-(t'-s')j'},
\end{aligned}
\end{equation}
where the last inequality follows from \eqref{eq:tail-scale-equivalence} and the prior variances \eqref{eq:q-adaptive}.
Combining the estimates for these two terms gives \(O(R\log^K(e+N)N^{1/2+(r_1-\alpha_-)/d} 2^{-(t'-s')j'})\) for the bandwise shrinkage-bias contribution.

\emph{Summing over output bands.} Summing all three bandwise error estimates over \(j'>J_{\mathrm{out}}\) and using the output cutoff \eqref{eq:output-cutoff} gives tails of order \(O(N^{-C_{\mathrm{out}}(t'-\alpha'_+)})\) for posterior fluctuation and propagated noise, and \(O(R\log^K(e+N) N^{1/2+(r_1-\alpha_-)/d-C_{\mathrm{out}}(t'-s'_+)})\) for shrinkage bias.
Since \(t'>\max\{\alpha'_+,s'_+\}\), choosing \(C_{\mathrm{out}}>1/d\) sufficiently large makes all three tails \(o(N^{-1/2})\), uniformly over the prescribed profiles and truths.
This proves \eqref{eq:common-output-tails} on \(\Omega_N^{\mathrm{out}}\).
Finally, the probability estimate in Lemma~\ref{lem:posterior-covariance} and \eqref{eq:standardized-noise-probability} give \hfill\break\mbox{\(\PP_{\U,\boldsymbol\Xi}(\Omega_N^{\mathrm{out}}) \ge1-Ce^{-cN}\)}.
\end{proof}

\subsection{Posterior fluctuation and propagated noise bounds}
\label{app:conditional}
\label{app:centered-covariance}\label{app:uniform-bounds}\label{app:uniform-noise}

In this subsection, we construct the event \(\Omega_N^{\mathsf N}\), on which the blockwise propagated-noise estimates used in the proof of Proposition~\ref{prop:uniform-gaussian} hold uniformly over the prescribed profiles, with \(\PP_{\U,\boldsymbol\Xi}(\Omega_N^{\mathsf N})\to1\).

\begin{lemma}[Uniform bounds for propagated noise]
\label{lem:uniform-noise-sampling}
Let \(\Omega_N^{\mathsf U}\) be the input event in Lemma~\ref{lem:posterior-covariance} and \(\Omega_N^{\boldsymbol\Xi}\) the standardized noise event in Definition~\ref{def:standardized-noise-event}.
For a sufficiently large fixed \(C\), define the propagated noise event \(\Omega_N^{\mathsf N}\subseteq \Omega_N^{\mathsf U}\cap\Omega_N^{\boldsymbol\Xi}\) on which
\begin{equation}\label{eq:propagated-noise-blockwise-bound}
 \|(\mathbf N_\theta)_{j,j'}\|_{\op}
 \le C\bigl(d_{j,j'}+\sqrt{\log(e+N)}\bigr)
      \sqrt{h_{N,j,j'}(\theta)}
\end{equation}
holds for every input block \(j\ge0\) and retained output band \(0\le j'\le J_{\mathrm{out}}\), uniformly over the prescribed profiles \(\theta\), with \(J_{\mathrm{out}}\) as in \eqref{eq:output-cutoff}.
Then we have \(\PP_{\U,\boldsymbol\Xi}(\Omega_N^{\mathsf N})\to1\).
\end{lemma}

\begin{proof}
We start from a blockwise estimate with \(\U\in\Omega_N^{\mathsf U}\) fixed.
Treating resolved and unresolved inputs separately, we extend this estimate uniformly over the prescribed profiles.
Averaging the conditional failure probability over the inputs then gives \(\PP_{\U,\boldsymbol\Xi}(\Omega_N^{\mathsf N})\to1\).

For a prescribed profile \(\theta\), the posterior formula \eqref{eq:post-mean} gives \((\mathbf N_\theta)_{j,j'} =q_{j,j'}\U_j^{\mathsf T} \mathbf R_{\theta,j'}^{-1}\boldsymbol\Xi_{j'}\).
Conditional on \(\U\), the columns of \((\mathbf N_\theta)_{j,j'}\) are independent centered Gaussian vectors with covariance satisfying \eqref{eq:noise-domination}.
On \(\Omega_N^{\mathsf U}\), the posterior covariance bound \eqref{eq:V-comparison} bounds this covariance by \(Ch_{N,j,j'}(\theta)\mathbf I_{m_j}\).
Applying the Gaussian matrix estimate in \citet[Corollary~5.35]{Vershynin2012} with \(t=\sqrt{2x}\) gives
\begin{equation}\label{eq:noise-prescribed-pair}
 \|(\mathbf N_\theta)_{j,j'}\|_{\op}
 \le C(d_{j,j'}+\sqrt{x})
       \sqrt{h_{N,j,j'}(\theta)}
\end{equation}
with conditional failure probability at most \(2e^{-x}\), for \(x\ge1\), \(j\ge0\) and \(0\le j'\le J_{\mathrm{out}}\).

\emph{Resolved inputs.} To make \eqref{eq:noise-prescribed-pair} uniform over the band parameters in the adaptive setting, we apply it on a finite grid and control interpolation after dividing by \(\sqrt{h_{N,j,j'}(\theta)}\).
Differentiating the prior variance \(q_{k,j'}\) in \eqref{eq:q-adaptive} with respect to \(\alpha_{j'}\) and \(\alpha'_{j'}\) gives \(2k\log(2)\,q_{k,j'}\) and \(2j'\log(2)\,q_{k,j'}\), respectively, while \(q_{j,j'}\) and its reciprocal are bounded by fixed powers of \(N\).
Applying these derivatives to the predictive covariance \eqref{eq:KR} and \(\Delta_{N,j'}(\theta)\) in \eqref{eq:Delta}, and using the input covariance \eqref{eq:input-block-covariance} and the estimates for \(\U_k\) in Lemma~\ref{lem:posterior-covariance}, we obtain
\begin{equation}\label{eq:posterior-mean-derivative}
  \sup_{j'\le J_{\mathrm{out}}}\sup_{\theta_{j'}}
  \left(
  \|\nabla_{\theta_{j'}}\mathbf R_{\theta,j'}\|_{\op}
  +\|\nabla_{\theta_{j'}}\Delta_{N,j'}(\theta)\|
  \right)
  \lesssim N^C\sum_{k\ge0}(1+k)2^{-2(r_1-\alpha_+)k}
  \lesssim N^C,
\end{equation}
since \(j'\le J_{\mathrm{out}}=O(\log N)\) and \(r_1>\alpha_+\).
By the definition of \(h_{N,j,j'}\) in \eqref{eq:shrinkage-comparison-factor} and \eqref{eq:posterior-mean-derivative}, both \(h_{N,j,j'}(\theta)^{-1/2}\) and its parameter derivatives are bounded by a fixed power of \(N\).
Combining these estimates with \(\|\mathbf R_{\theta,j'}^{-1}\|_{\op}\le1\), the estimates for \(\U_j\) in Lemma~\ref{lem:posterior-covariance} and the noise bound \eqref{eq:noise-size-event}, we obtain, on \(\Omega_N^{\mathsf U}\cap\Omega_N^{\boldsymbol\Xi}\),
\[
  \left\|\partial_\beta\left(
  \frac{(\mathbf N_\theta)_{j,j'}}{\sqrt{h_{N,j,j'}(\theta)}}
  \right)\right\|_{\op}
  \le CN^a,
  \qquad \beta\in\{\alpha_{j'},\alpha'_{j'}\},
\]
for some fixed \(a>0\), uniformly over the prescribed profiles.

Take a grid in the parameter support \eqref{eq:supports} with mesh at most \(N^{-B}\) in each coordinate, where \(B>a\), and \(O(N^{2B})\) points.
Applying \eqref{eq:noise-prescribed-pair} with \(x=(2B+4)\log N\) over the grid and the \(O(\log^2(e+N))\) block pairs gives a conditional failure probability at most \(CN^{-4}\log^2(e+N)\).
On \(\Omega_N^{\mathsf U}\cap \Omega_N^{\boldsymbol\Xi}\), the interpolation error is at most \(CN^{a-B}\), for a sufficiently large fixed \(C\).
Thus, whenever the estimates hold on the chosen parameter grids, \eqref{eq:propagated-noise-blockwise-bound} holds for the resolved blocks uniformly over the prescribed profiles.

\emph{Unresolved inputs.} For \(j>J_{\mathrm{res}}\), we have \(m_j\gtrsim N\) and \(h_{N,j,j'}=q_{j,j'}\) by \eqref{eq:shrinkage-comparison-factor}.
The estimate for \((\mathbf N_\theta)_{j,j'}\) in \eqref{eq:svd-main} and the noise bound \eqref{eq:noise-size-event} then give
\[
  \|(\mathbf N_\theta)_{j,j'}\|_{\op}
  \le\sqrt{q_{j,j'}}\|\boldsymbol\Xi_{j'}\|_{\op}
  \lesssim d_{j,j'}\sqrt{h_{N,j,j'}(\theta)}.
\]
Together with the resolved-block estimates, this proves the stated bound uniformly over the prescribed parameter profiles once the estimates hold on the chosen parameter grids.

\emph{Failure probability.} Averaging the conditional grid failure probability over inputs in \(\Omega_N^{\mathsf U}\), and using Lemma~\ref{lem:posterior-covariance} and the probability estimate \eqref{eq:standardized-noise-probability}, we obtain
\[
\begin{aligned}
 \PP_{\U,\boldsymbol\Xi}(\Omega_N^{\mathsf N})
 &\ge
 1-\PP_\U\bigl((\Omega_N^{\mathsf U})^c\bigr)
 -\PP_{\boldsymbol\Xi}\bigl((\Omega_N^{\boldsymbol\Xi})^c\bigr)
 -CN^{-4}\log^2(e+N)\\
 &\ge1-Ce^{-cN}-CN^{-4}\log^2(e+N)\longrightarrow1.
\end{aligned}
\]
\end{proof}

\subsection{Shrinkage bias bounds}
\label{app:bias}\label{app:receiving-tail}

We first construct the input event \(\Omega_N^{\mathsf S}\) used in the proof of Proposition~\ref{prop:uniform-bias}, on which interactions between distinct resolved input blocks are controlled uniformly over the prescribed profiles.
We then bound the cross-input contribution \(\mathbf C_{\theta,j,j'}\) in \eqref{eq:exact-bias-block} on resolved receiving blocks and the full shrinkage bias on unresolved receiving blocks in Lemmas~\ref{lem:supp-resolved-bias} and~\ref{lem:supp-receiving-tail}, respectively.

\begin{lemma}[Uniform bounds for cross-input contributions]
\label{lem:cross-input-event-probability}
Let \(\Omega_N^{\mathsf U}\) be the input event in Lemma~\ref{lem:posterior-covariance}.
For a sufficiently large fixed \(C\), define the input event \(\Omega_N^{\mathsf S}\subseteq\Omega_N^{\mathsf U}\) on which
\begin{equation}\label{eq:cross-input-event-bound}
 \|q_{j,j'}\U_j^{\mathsf T}
   \mathbf R_{\theta,j'}^{-1}\U_\ell\|_{\op}
 \le C\sqrt{\frac{\log(e+N)}{N}}\,
 2^{r_1(j-\ell)}(\sqrt{m_j}+\sqrt{m_\ell})\,
 2^{-2(r_1-\alpha_{j'})(j-\ell)_+}
\end{equation}
holds for every pair \(j,\ell\in I\) with \(j\ne\ell\) and every retained output band \(0\le j'\le J_{\mathrm{out}}\), uniformly over the prescribed profiles \(\theta\).
Then we have \(\PP_\U(\Omega_N^{\mathsf S})\to1\).
\end{lemma}

\begin{proof}
We first apply Woodbury's identity to separate the interaction between two resolved input blocks.
We then estimate the factors separately at a prescribed parameter pair and extend the bound uniformly over the prescribed profiles.

Fix an output band \(0\le j'\le J_{\mathrm{out}}\).
We consider a prescribed pair \(\theta_{j'}\) in this band and distinct resolved input blocks \(j,\ell\in I\).
To prove \eqref{eq:cross-input-event-bound}, we separate the contributions of blocks \(j\) and \(\ell\) to \(\mathbf R_{\theta,j'}\) and set
\[
 \mathbf R_{-j}
 =\mathbf R_{\theta,j'}-q_{j,j'}\U_j\U_j^{\mathsf T},
 \qquad
 \mathbf R_{-(j,\ell)}
 =\mathbf R_{-j}-q_{\ell,j'}\U_\ell\U_\ell^{\mathsf T}.
\]
Applying Woodbury's identity first to remove block \(j\) from \(\mathbf R_{\theta,j'}\) and then block \(\ell\) from \(\mathbf R_{-j}\) gives
\begin{equation}\label{eq:cross-input-woodbury}
 \U_j^{\mathsf T}\mathbf R_{\theta,j'}^{-1}\U_\ell
 =(\mathbf I+q_{j,j'}\mathbf T_j)^{-1}
  \U_j^{\mathsf T}\mathbf R_{-(j,\ell)}^{-1}\U_\ell
  (\mathbf I+q_{\ell,j'}\U_\ell^{\mathsf T}
   \mathbf R_{-(j,\ell)}^{-1}\U_\ell)^{-1},
\end{equation}
where \(\mathbf T_j=\U_j^{\mathsf T}\mathbf R_{-j}^{-1}\U_j\).

\emph{Estimating \(\U_j^{\mathsf T}\mathbf R_{-(j,\ell)}^{-1}\U_\ell\).} To apply a Gaussian matrix estimate, we condition on \((\U_k)_{k\ne j}\).
Then \(\mathbf R_{-(j,\ell)}^{-1}\U_\ell\) is fixed with rank at most \(m_\ell\), while the rows of \(\U_j\) remain independent centered Gaussian vectors with covariance \(\mathbf C_{u,j}\).
Using the singular value decomposition of \(\mathbf R_{-(j,\ell)}^{-1}\U_\ell\), we apply \citet[Corollary~5.35]{Vershynin2012} with \(t=\sqrt{2L\log(e+N)}\), for a fixed \(L\ge1\) to be chosen below, and obtain
\[
 \|\U_j^{\mathsf T}\mathbf R_{-(j,\ell)}^{-1}\U_\ell\|_{\op}
 \le C_L2^{-r_1j}\sqrt{\log(e+N)}
      (\sqrt{m_j}+\sqrt{m_\ell})
      \|\mathbf R_{-(j,\ell)}^{-1}\U_\ell\|_{\op},
\]
with conditional failure probability at most \(2(e+N)^{-L}\).
On \(\Omega_N^{\mathsf U}\), by Lemma~\ref{lem:posterior-covariance}, we have \(\|\U_\ell\|_{\op}\lesssim\sqrt N\,2^{-r_1\ell}\) and \(\|\mathbf R_{-(j,\ell)}^{-1}\|_{\op} \lesssim(1+\Delta_{N,j'}(\theta))^{-1}\).
Substituting these estimates gives
\begin{equation}\label{eq:gaussian-cross-product}
 \|\U_j^{\mathsf T}\mathbf R_{-(j,\ell)}^{-1}\U_\ell\|_{\op}
 \le C_L
 \frac{\sqrt{N\log(e+N)}\,2^{-r_1(j+\ell)}
       (\sqrt{m_j}+\sqrt{m_\ell})}
      {1+\Delta_{N,j'}(\theta)},
\end{equation}
where \(C_L\) depends only on \(L\) and the fixed model parameters.
Averaging the conditional failure probability over \((\U_k)_{k\ne j}\) under the Gaussian input distribution \eqref{eq:covariances} shows that \eqref{eq:gaussian-cross-product} fails on \(\Omega_N^{\mathsf U}\) with probability at most \(2(e+N)^{-L}\).

\emph{Estimating \((\mathbf I+q_{j,j'}\mathbf T_j)^{-1}\).} We start by estimating \(\mathbf T_j\), the \(j\)-th diagonal block of \(\U_I^{\mathsf T}\mathbf R_{-j}^{-1}\U_I\).
Writing \( \mathbf R_{-j} =\mathbf R_{I^c,\theta,j'} +\sum_{k\in I\setminus\{j\}} q_{k,j'}\U_k\U_k^{\mathsf T}, \) we apply Woodbury's identity to this decomposition and obtain
\[
 (\U_I^{\mathsf T}\mathbf R_{-j}^{-1}\U_I)^{-1}
 =(\U_I^{\mathsf T}\mathbf R_{I^c,\theta,j'}^{-1}\U_I)^{-1}
  +\operatorname{diag}_{k\in I}
       (\mathbf 1_{\{k\ne j\}}q_{k,j'}\mathbf I_{m_k}).
\]
On \(\Omega_N^{\mathsf U}\), by Lemma~\ref{lem:posterior-covariance}, we have \(\mathbf R_{I^c,\theta,j'} \asymp(1+\Delta_{N,j'}(\theta))\mathbf I_N\) and \(\U_I^{\mathsf T}\U_I \asymp N\mathbf C_{u,I}\).
Consequently,
\[
 (\U_I^{\mathsf T}\mathbf R_{-j}^{-1}\U_I)^{-1}
 \asymp
 \operatorname{diag}_{k\in I}\left(
 \frac{1+\Delta_{N,j'}(\theta)}{N}\mathbf C_{u,k}^{-1}
 +\mathbf 1_{\{k\ne j\}}q_{k,j'}\mathbf I_{m_k}
 \right).
\]
The \(j\)-th block on the right is \((1+\Delta_{N,j'}(\theta))(N\mathbf C_{u,j})^{-1}\).
Inverting this comparison and taking the \(j\)-th diagonal block gives
\begin{equation}\label{eq:prefix-effective-information}
 \mathbf T_j
 \asymp \frac{N\mathbf C_{u,j}}{1+\Delta_{N,j'}(\theta)}
 \asymp \frac{N2^{-2r_1j}}{1+\Delta_{N,j'}(\theta)}
        \mathbf I_{m_j},
 \qquad j\in I,
\end{equation}
where the last comparison follows from the input covariance \eqref{eq:input-block-covariance}.
The definition of \(h_{N,j,j'}\) in \eqref{eq:shrinkage-comparison-factor} therefore gives \(\|(\mathbf I+q_{j,j'}\mathbf T_j)^{-1}\|_{\op} \le C\,\frac{h_{N,j,j'}}{q_{j,j'}}.\) Both estimates hold for every output band and prescribed profile on \(\Omega_N^{\mathsf U}\).

\emph{Estimating \((\mathbf I+q_{\ell,j'}\U_\ell^{\mathsf T} \mathbf R_{-(j,\ell)}^{-1}\U_\ell)^{-1}\).} Since \(\mathbf R_{-(j,\ell)}\preceq\mathbf R_{-\ell}\), we have \(\U_\ell^{\mathsf T} \mathbf R_{-(j,\ell)}^{-1}\U_\ell\succeq\mathbf T_\ell\).
Applying \eqref{eq:prefix-effective-information} and the definition of \(h_{N,\ell,j'}\) in \eqref{eq:shrinkage-comparison-factor} gives
\begin{equation}\label{eq:source-inverse-bound}
 \|(\mathbf I+q_{\ell,j'}\U_\ell^{\mathsf T}
       \mathbf R_{-(j,\ell)}^{-1}\U_\ell)^{-1}\|_{\op}
 \le C\,\frac{h_{N,\ell,j'}}{q_{\ell,j'}}.
\end{equation}
Combining \eqref{eq:gaussian-cross-product} and \eqref{eq:source-inverse-bound} in the Woodbury factorization \eqref{eq:cross-input-woodbury}, we obtain
\begin{equation}\label{eq:filtered-cross-input-bound}
 \frac{\|q_{j,j'}\U_j^{\mathsf T}
       \mathbf R_{\theta,j'}^{-1}\U_\ell\|_{\op}}
 {2^{r_1(j-\ell)}(\sqrt{m_j}+\sqrt{m_\ell})}
 \le C_L\sqrt{\frac{\log(e+N)}{N}}
 \left(1-\frac{h_{N,j,j'}}{q_{j,j'}}\right)
 \frac{h_{N,\ell,j'}}{q_{\ell,j'}},
\end{equation}
where we used \(\frac{N2^{-2r_1j}}{1+\Delta_{N,j'}(\theta)} h_{N,j,j'}=1-h_{N,j,j'}/q_{j,j'}\) from \eqref{eq:shrinkage-comparison-factor}.
Applying \eqref{eq:shrinkage-comparison-factor} at \(j\) and \(\ell\) gives \( \left(1-\frac{h_{N,j,j'}}{q_{j,j'}}\right) \frac{h_{N,\ell,j'}}{q_{\ell,j'}} \le \min\left\{ 1,\, 2^{-2r_1(j-\ell)} \frac{q_{j,j'}}{q_{\ell,j'}} \right\}. \) For \(j\ge\ell\), \eqref{eq:q-adaptive} gives \(q_{j,j'}/q_{\ell,j'}\lesssim2^{2\alpha_{j'}(j-\ell)}\).
This proves \eqref{eq:cross-input-event-bound} at the prescribed parameter pair.

\emph{Extending the estimate uniformly over the profiles.} As in the proof of Lemma~\ref{lem:uniform-noise-sampling}, to extend \eqref{eq:cross-input-event-bound} from a parameter grid to all prescribed pairs, we control the parameter dependence of the cross-input matrix normalized by the scale on the right-hand side.
Since \(j,\ell,j'=O(\log N)\) in the ranges considered, the prior variances \eqref{eq:q-adaptive} bound \(q_{j,j'}\) and its parameter derivatives by fixed powers of \(N\).
On \(\Omega_N^{\mathsf U}\), using \eqref{eq:posterior-mean-derivative} and \(\partial_\beta\mathbf R_{\theta,j'}^{-1}=-\mathbf R_{\theta,j'}^{-1}(\partial_\beta\mathbf R_{\theta,j'})\mathbf R_{\theta,j'}^{-1}\), with \(\|\mathbf R_{\theta,j'}^{-1}\|_{\op}\le1\), also bounds the parameter derivatives of \(\mathbf R_{\theta,j'}^{-1}\) by fixed powers of \(N\), for \(\beta\in\{\alpha_{j'},\alpha'_{j'}\}\).
Combining these estimates with \(\|\U_k\|_{\op}\lesssim\sqrt N\,2^{-r_1k}\), \(k\in I\), from Lemma~\ref{lem:posterior-covariance} gives polynomial bounds for the numerator \(q_{j,j'}\U_j^{\mathsf T}\mathbf R_{\theta,j'}^{-1}\U_\ell\) and its parameter derivatives.
The reciprocal normalization factor is also bounded by a fixed power of \(N\) in these index ranges.
Its only parameter-dependent factor is \(2^{2(r_1-\alpha_{j'})(j-\ell)_+}\), whose derivative introduces only an \(O(\log N)\) factor, so its parameter derivatives are polynomially bounded as well.
Applying the product rule, we obtain
\[
 \left\|
 \partial_\beta\!\left[
 \frac{q_{j,j'}\U_j^{\mathsf T}
       \mathbf R_{\theta,j'}^{-1}\U_\ell}
 {\sqrt{\log(e+N)/N}\,
  2^{r_1(j-\ell)}(\sqrt{m_j}+\sqrt{m_\ell})\,
  2^{-2(r_1-\alpha_{j'})(j-\ell)_+}}
 \right]\right\|_{\op}
 \le CN^a.
\]
The exponent \(a>0\) is fixed, and the bound holds uniformly over distinct resolved blocks \(j,\ell\in I\), retained output bands \(j'\), and prescribed parameter pairs.

Taking a grid of spacing \(N^{-B}\), with \(B>a\), in the prescribed parameter range gives \(O(N^{2B})\) grid points.
On \(\Omega_N^{\mathsf U}\), the normalized matrix at any prescribed parameter pair differs from its value at a nearest grid point by at most \(CN^{a-B}=o(1)\) in operator norm.
Choosing \(L=2B+4\) and summing the failure probabilities over the grid and the \(O(\log^3(e+N))\) triples \((j,\ell,j')\) shows that \eqref{eq:cross-input-event-bound} holds uniformly over the prescribed profiles on \(\Omega_N^{\mathsf U}\), except on a set of probability at most \(CN^{-4}\log^3(e+N)\), for a sufficiently large fixed \(C\).
Combining this estimate with the probability estimate in Lemma~\ref{lem:posterior-covariance} gives
\[
 \PP_\U(\Omega_N^{\mathsf S})
 \ge \PP_\U(\Omega_N^{\mathsf U})
      -CN^{-4}\log^3(e+N)
 \ge 1-Ce^{-cN}-CN^{-4}\log^3(e+N)
 \longrightarrow1.
\]
\end{proof}

\begin{lemma}[Cross-input contributions on resolved receiving blocks]
\label{lem:supp-resolved-bias}
On the input event \(\Omega_N^{\mathsf S}\) defined in Lemma~\ref{lem:cross-input-event-probability}, the cross-input contribution \(\mathbf C_{\theta,j,j'}\) in \eqref{eq:exact-bias-block} satisfies
\begin{equation}\label{eq:resolved-receiving-cross-input}
 2^{-(t'+r_2)j'}\sum_{j\in I}2^{-tj}\|\mathbf C_{\theta,j,j'}\|_{\op}
 \lesssim_{\log} R[N^{-1/2}+N^{-(t-s)/d}]2^{-(t'-s')j'},
\end{equation}
simultaneously over all prescribed profiles, retained output bands, and truths \(\A_0\in\OO(s,s',R)\).
\end{lemma}

\begin{proof}
To prove \eqref{eq:resolved-receiving-cross-input}, we decompose \(\mathbf C_{\theta,j,j'}\) into contributions from resolved and unresolved source blocks.

\emph{Resolved source blocks.} For a resolved receiving block \(j\), consider a resolved source block \(\ell\ne j\).
The \(m_\ell\times m_{j'}\) matrix \(\B^0_{\ell,j'}\) has rank at most \(\min(m_\ell,m_{j'})\).
Together with the regularity bound \eqref{eq:standard-scales}, this gives
\begin{equation}\label{eq:source-block-norms}
 \|\B^0_{\ell,j'}\|_{\op}\le CR\,2^{s\ell+(r_2+s')j'},
 \qquad
 \|\B^0_{\ell,j'}\|_{\mathrm{F}}
 \le\sqrt{\min(m_\ell,m_{j'})}\,\|\B^0_{\ell,j'}\|_{\op}.
\end{equation}
Applying the cross-input estimate in Lemma~\ref{lem:cross-input-event-probability} to this source block and inserting the target weights in \eqref{eq:standardized-loss} yields
\[
\begin{aligned}
 &\quad 2^{-tj-(t'+r_2)j'}
 \bigl\|q_{j,j'}\U_j^{\mathsf T}\mathbf R_{\theta,j'}^{-1}
        \U_\ell\B^0_{\ell,j'}\bigr\|_{\op}\\
 &\lesssim_{\log}
 RN^{-1/2}
 2^{-(t'-s')j'+(d/2-t+s)\min(j,\ell)
    -[t+r_1-2\alpha_{j'}-d/2](j-\ell)_+
    -[r_1-s-d/2](\ell-j)_+}.
\end{aligned}
\]
For \(j>\ell\), the decay exponent in \(|j-\ell|\) is \((t-\alpha_{j'})+(r_1-\alpha_{j'}-d/2)>0\), since \(\alpha_{j'}<\min\{t,r_1-d/2\}\).
For \(j<\ell\), it is \(r_1-s-d/2>0\), since \(s<r_1-d/2\).
Both exponents are uniformly positive over the prescribed ranges, yielding geometric decay in \(|j-\ell|\).
Summing over distinct \(j,\ell\in I\) and using \(2^{dJ_{\mathrm{res}}}\asymp N\) gives { \thinmuskip=2mu \medmuskip=2mu \thickmuskip=3mu \def\mintagsep{2pt}\def\minalignsep{2pt}
\begin{flalign}\label{eq:summed-prefix-transport}
\sum_{\substack{j,\ell\in I\\\ell\ne j}}\!2^{-tj-(t'+r_2)j'} \|q_{j,j'}\U_j^{\mathsf T}\mathbf R_{\theta,j'}^{-1} \U_\ell\B^0_{\ell,j'}\|_{\op} \lesssim_{\log} R(N^{-1/2}+N^{-(t-s)/d})2^{-(t'-s')j'}.
\end{flalign}
}

\emph{Unresolved source blocks.} We treat the unresolved source blocks together through \(\U_{I^c}\B^0_{I^c,j'}\).
On \(\Omega_N^{\mathsf U}\), by definition in Lemma~\ref{lem:posterior-covariance}, we have \(\|\U_k\|_{\op}^2\lesssim m_k2^{-2r_1k}\) for \(k>J_{\mathrm{res}}\).
Summing over these blocks with weights \(2^{2sk}\) gives \(\|\U_{I^c}\D^s\|_{\op}^2 \lesssim2^{-[2(r_1-s)-d]J_{\mathrm{res}}}\), since \(r_1-s>d/2\).
Using this estimate, the norm bound from \eqref{eq:full-source-norm} and \(2^{dJ_{\mathrm{res}}}\asymp N\), we obtain
\begin{equation}\label{eq:input-tail-design-bounds}
 \|\U_{I^c}\B^0_{I^c,j'}\|_{\op}
 \lesssim R2^{(r_2+s')j'}\|\U_{I^c}\D^s\|_{\op}
 \lesssim R\sqrt N\,2^{-(r_1-s)J_{\mathrm{res}}+(r_2+s')j'}.
\end{equation}
This estimate holds on \(\Omega_N^{\mathsf U}\) for every output band \(j'\ge0\), uniformly over the prescribed truths.

To estimate \(q_{j,j'}\U_j^{\mathsf T}\mathbf R_{\theta,j'}^{-1}\) for \(j\in I\), we apply Woodbury's identity to \(\mathbf R_{\theta,j'}=\mathbf R_{-j}+q_{j,j'}\U_j\U_j^{\mathsf T}\).
On \(\Omega_N^{\mathsf U}\), using the estimate \eqref{eq:prefix-effective-information} for \(\mathbf T_j=\U_j^{\mathsf T}\mathbf R_{-j}^{-1}\U_j\) and the bound \(\mathbf R_{-j}\succeq\mathbf R_{I^c,\theta,j'}\gtrsim(1+\Delta_{N,j'}(\theta))\mathbf I_N\) from Lemma~\ref{lem:posterior-covariance}, we obtain
\[
 \|q_{j,j'}\U_j^{\mathsf T}\mathbf R_{\theta,j'}^{-1}\|_{\op}^2 \le q_{j,j'}^2\|\mathbf T_j(\mathbf I+q_{j,j'}\mathbf T_j)^{-2}\|_{\op}\|\mathbf R_{-j}^{-1}\|_{\op} \le \|\mathbf T_j^{-1}\|_{\op}\|\mathbf R_{-j}^{-1}\|_{\op} \lesssim N^{-1}2^{2r_1j},
\]
where the second inequality uses \(a^2b/(1+ab)^2\le b^{-1}\) for \(a,b>0\).
Combining this bound with \eqref{eq:input-tail-design-bounds}, inserting the target weights in \eqref{eq:standardized-loss} and summing over the resolved receiving blocks gives
\[
\begin{aligned}
 \sum_{j\in I}2^{-tj-(t'+r_2)j'}
 \bigl\|q_{j,j'}\U_j^{\mathsf T}\mathbf R_{\theta,j'}^{-1}
        \U_{I^c}\B^0_{I^c,j'}\bigr\|_{\op}
 &\lesssim
 R2^{-(t'-s')j'}2^{-(r_1-s)J_{\mathrm{res}}}
 \sum_{j\in I}2^{(r_1-t)j}\\
 &\lesssim_{\log}
 R\bigl[N^{-(t-s)/d}+N^{-(r_1-s)/d}\bigr]
 2^{-(t'-s')j'},
\end{aligned}
\]
where the last inequality uses \(2^{dJ_{\mathrm{res}}}\asymp N\).
Since \(r_1-s>d/2\), combining this estimate with \eqref{eq:summed-prefix-transport} on \(\Omega_N^{\mathsf S}\subseteq\Omega_N^{\mathsf U}\) proves \eqref{eq:resolved-receiving-cross-input}.
\end{proof}

\begin{lemma}[Shrinkage bias on unresolved receiving blocks]
\label{lem:supp-receiving-tail}
On the input event \(\Omega_N^{\mathsf U}\) in Lemma~\ref{lem:posterior-covariance}, for each retained output band \(j'\), we have
\begin{equation}\label{eq:unresolved-receiving-bias}
 2^{-(t'+r_2)j'}\|\D^{-t}(\mathbf S_\theta)_{I^c,j'}\|_{\op}
 \lesssim_{\log} R\bigl[N^{-1/2}+N^{-(t-s)/d}\bigr]2^{-(t'-s')j'}.
\end{equation}
The bound holds uniformly over the truths and regularity profiles specified in Section~\ref{app:regression-bounds}.
\end{lemma}

\begin{proof}
By the definition following \eqref{eq:ZNS}, \((\mathbf S_\theta)_{I^c,j'}=\B^0_{I^c,j'} -[\mathcal M_{\theta,j'}(\U\B^0_{\cdot,j'})]_{I^c}\).
Since \(t>s\), restricting the norm bound from \eqref{eq:full-source-norm} to \(I^c\) gives
\[
 2^{-(t'+r_2)j'}\|\D^{-t}\B^0_{I^c,j'}\|_{\op}
 \lesssim R2^{-(t-s)J_{\mathrm{res}}-(t'-s')j'}
 \lesssim RN^{-(t-s)/d}2^{-(t'-s')j'},
\]
using \(2^{dJ_{\mathrm{res}}}\asymp N\) from Definition~\ref{def:sample-resolved}.
We bound \([\mathcal M_{\theta,j'}(\U\B^0_{\cdot,j'})]_{I^c}\) by separating the resolved and unresolved source blocks.

\emph{Resolved source blocks.} For \(\ell\in I\) and \(j>J_{\mathrm{res}}\), applying Woodbury's identity to \(\mathbf R_{\theta,j'}=\mathbf R_{-\ell}+q_{\ell,j'}\U_\ell\U_\ell^{\mathsf T}\) gives
\[
 q_{j,j'}\U_j^{\mathsf T}\mathbf R_{\theta,j'}^{-1}\U_\ell
 =q_{j,j'}\U_j^{\mathsf T}\mathbf R_{-\ell}^{-1}\U_\ell
      (\mathbf I+q_{\ell,j'}\mathbf T_\ell)^{-1},
\]
where \(\mathbf T_\ell=\U_\ell^{\mathsf T}\mathbf R_{-\ell}^{-1}\U_\ell\).
On \(\Omega_N^{\mathsf U}\), by Lemma~\ref{lem:posterior-covariance}, we have \(\|\mathbf R_{-\ell}^{-1}\|_{\op}\lesssim(1+\Delta_{N,j'}(\theta))^{-1}\), \(\|\U_j\|_{\op}\lesssim\sqrt{m_j}\,2^{-r_1j}\) and \(\|\U_\ell\|_{\op}\lesssim\sqrt N\,2^{-r_1\ell}\), where the first bound follows from \(\mathbf R_{-\ell}\succeq\mathbf R_{I^c,\theta,j'}\).
Applying the estimate \eqref{eq:prefix-effective-information} for \(\mathbf T_\ell\) therefore gives
\[
 \bigl\|q_{j,j'}\U_j^{\mathsf T}
        \mathbf R_{\theta,j'}^{-1}\U_\ell\bigr\|_{\op}
 \lesssim
 \frac{q_{j,j'}}{q_{\ell,j'}}
 \sqrt{\frac{m_j}{N}}\,2^{-r_1(j-\ell)}.
\]
Since \(j>\ell\), the prior variances \eqref{eq:q-adaptive} give \(q_{j,j'}/q_{\ell,j'} \lesssim2^{2\alpha_{j'}(j-\ell)}\).
Multiplying by the estimate \eqref{eq:source-block-norms} for \(\|\B^0_{\ell,j'}\|_{\op}\) and the target weight \(2^{-tj-(t'+r_2)j'}\) gives the geometric decay in \(j-\ell\) established in Lemma~\ref{lem:supp-resolved-bias}.
Summing over \(j>J_{\mathrm{res}}\) and \(\ell\in I\) as in \eqref{eq:summed-prefix-transport} gives
\[
 2^{-(t'+r_2)j'}
 \bigl\|\D^{-t}
 [\mathcal M_{\theta,j'}(\U_I\B^0_{I,j'})]_{I^c}
 \bigr\|_{\op}
 \lesssim_{\log}
 R\bigl[N^{-1/2}+N^{-(t-s)/d}\bigr]
 2^{-(t'-s')j'}.
\]

\emph{Unresolved source blocks.} On \(\Omega_N^{\mathsf U}\), we have \(\mathbf R_{\theta,j'}\succeq\mathbf R_{I^c,\theta,j'} \gtrsim(1+\Delta_{N,j'}(\theta))\mathbf I_N\).
Applying the bound \eqref{eq:posterior-response-bound} for \(q_{j,j'}\U_j^{\mathsf T} \mathbf R_{\theta,j'}^{-1/2}\) and summing over \(j>J_{\mathrm{res}}\) with weights \(2^{-tj}\) gives
\[
\begin{aligned}
 \sum_{j>J_{\mathrm{res}}}2^{-tj}
 \|q_{j,j'}\U_j^{\mathsf T}
   \mathbf R_{\theta,j'}^{-1}\|_{\op}
 &\lesssim
 2^{-tJ_{\mathrm{res}}}
 \sqrt{\frac{q_{J_{\mathrm{res}},j'}}
            {1+\Delta_{N,j'}(\theta)}}\lesssim
 N^{-1/2}2^{(r_1-t)J_{\mathrm{res}}},
\end{aligned}
\]
where the first inequality uses the prior variances \eqref{eq:q-adaptive} and \(t>\alpha_+\), and the second follows from \eqref{eq:tail-scale-equivalence}.
Combining this estimate with \eqref{eq:input-tail-design-bounds} for \(\|\U_{I^c}\B^0_{I^c,j'}\|_{\op}\) and inserting the output weight gives
\[
 2^{-(t'+r_2)j'}
 \bigl\|\D^{-t}
 [\mathcal M_{\theta,j'}
   (\U_{I^c}\B^0_{I^c,j'})]_{I^c}
 \bigr\|_{\op}
 \lesssim
 RN^{-(t-s)/d}2^{-(t'-s')j'}.
\]
Combining the estimates for the two parts of the posterior mean with the bound for \(\B^0_{I^c,j'}\) in the initial decomposition proves \eqref{eq:unresolved-receiving-bias}.
\end{proof}

\section{Proofs for Section~\ref{sec:assembly}}
\label{app:fixed-results}

In this section, we estimate the posterior covariance scale \(h_{N,j,j'}\) in \eqref{eq:shrinkage-comparison-factor} over the resolved and unresolved input ranges.
Combined with Propositions~\ref{prop:uniform-gaussian}--\ref{prop:uniform-bias}, these estimates give the bandwise rates used in the proof of Theorem~\ref{thm:fixed}.

\begin{lemma}[Bandwise covariance scale estimates]
\label{lem:fixed-profile-scales}
Fix \(0\le j'\le J_{\mathrm{out}}\) and consider the parameter pair \(\theta_{j'}=(\alpha,\alpha')\) in this band.
Under the assumptions of Theorem~\ref{thm:fixed} in the fixed-prior setting or Theorem~\ref{thm:adaptive} in the adaptive setting, we have
\begin{align}
 2^{-(t'+r_2)j'}\sup_{j\ge0}
 2^{-tj}d_{j,j'}\sqrt{h_{N,j,j'}}
 &\lesssim_{\log}N^{-\gfix},
 \label{eq:fixed-band-fluctuation-noise}\\
 \max_{0\le j\le J_{\mathrm{res}}}
 2^{-(t-s)j-(t'-s')j'}
 \frac{h_{N,j,j'}}{q_{j,j'}}
 &\lesssim_{\log}N^{-\gfix}.
 \label{eq:fixed-band-shrinkage}
\end{align}
These bounds are uniform over the retained output bands, with \(\gfix=\gfix(\alpha,\alpha';s,s')\) defined in \eqref{eq:gamma-fixed}.
In the adaptive setting, they are also uniform over \((s,s')\in\mathsf S\) and \((\alpha,\alpha')\) in the hyperprior support \eqref{eq:supports}.
\end{lemma}

\begin{proof}
\emph{Estimate for \(h_{N,j,j'}\).} We estimate the posterior covariance scale \(h_{N,j,j'}\) over the resolved input range and use the prior variance bound beyond the input cutoff \(J_{\mathrm{res}}\).
By the definition of \(\gfix\) in \eqref{eq:gamma-fixed}, we have \(0<\gfix\le1/2\) and
\[
 \gfix[2(r_1-\alpha)+d]\le\min\{t-\alpha,t-s\},
 \quad
 \gfix[d-2(r_2+\alpha')]_+
 \le\min\{t'-\alpha',t'-s'\}.
\]
For \(j\le J_{\mathrm{res}}\), substituting the prior variances \eqref{eq:q-adaptive} and using \(d_{j,j'}^2\lesssim2^{d(j+j')}\) gives \(P_{j,j'}/L_{j,j'} \lesssim N^{-1}\rho_{j,j'}^{-2} 2^{[2(r_1-\alpha)+d]j+[d-2(r_2+\alpha')]_+j'}\).
Inserting this estimate for \(P_{j,j'}/L_{j,j'}\) and the estimate \eqref{eq:tail-scale-equivalence} for \(\Delta_{N,j'}\) into \eqref{eq:leading-correction-split} therefore gives
\begin{equation}\label{eq:resolved-covariance-ratio}
 h_{N,j,j'}
 \le q_{j,j'}\left[
 \min\left\{1,\frac{P_{j,j'}}{L_{j,j'}}\right\}
 +C2^{-2(r_1-\alpha)(J_{\mathrm{res}}-j)}
 \right].
\end{equation}

\emph{Estimating \eqref{eq:fixed-band-fluctuation-noise}.} For \(j\le J_{\mathrm{res}}\), applying \(\min\{1,x\}^{1/2}\le x^{\gfix}\) with \(x=P_{j,j'}/L_{j,j'}\) therefore gives
\begin{equation}\label{eq:minimum-scale-bound}
 \min\left\{1,\frac{P_{j,j'}}{L_{j,j'}}\right\}^{1/2}
 \lesssim N^{-\gfix}\rho_{j,j'}^{-2\gfix}
 2^{\gfix[2(r_1-\alpha)+d]j
    +\gfix[d-2(r_2+\alpha')]_+j'}.
\end{equation}
We then apply \(\sqrt{a+b}\le\sqrt a+\sqrt b\) in \eqref{eq:resolved-covariance-ratio}.
Using \eqref{eq:minimum-scale-bound} and inserting the target weights gives
\[
 2^{-tj-(t'+r_2)j'}d_{j,j'}\sqrt{h_{N,j,j'}}
 \lesssim N^{-\gfix}\rho_{j,j'}^{1-2\gfix}
 +2^{-(t-\alpha)j-(r_1-\alpha)(J_{\mathrm{res}}-j)}
 \lesssim N^{-\gfix},
\]
where the last inequality uses \(\rho_{j,j'}\le1\), \(d\gfix\le\min\{t-\alpha,r_1-\alpha\}\), and \(2^{dJ_{\mathrm{res}}}\asymp N\).

For \(j>J_{\mathrm{res}}\), we have \(h_{N,j,j'}=q_{j,j'}\) by \eqref{eq:shrinkage-comparison-factor}.
The prior variances \eqref{eq:q-adaptive} and \(t'>\alpha'\) directly give
\[
 2^{-tj-(t'+r_2)j'}d_{j,j'}\sqrt{h_{N,j,j'}}
 =\tau\rho_{j,j'}2^{-(t-\alpha)j-(t'-\alpha')j'}
 \lesssim2^{-(t-\alpha)J_{\mathrm{res}}}
 \lesssim N^{-\gfix}.
\]
Combining the estimates for resolved and unresolved inputs and taking the supremum over \(j\ge0\) proves \eqref{eq:fixed-band-fluctuation-noise}.

\emph{Estimating \eqref{eq:fixed-band-shrinkage}.} Using \(\min\{1,x\}\le\min\{1,x\}^{1/2}\), we obtain the same bound for \(\min\{1,P_{j,j'}/L_{j,j'}\}\) as in \eqref{eq:minimum-scale-bound}.
Dividing \eqref{eq:resolved-covariance-ratio} by \(q_{j,j'}\) and inserting the weight \(2^{-(t-s)j-(t'-s')j'}\) therefore gives
\[
 2^{-(t-s)j-(t'-s')j'}
 \frac{h_{N,j,j'}}{q_{j,j'}}
 \lesssim N^{-\gfix}\rho_{j,j'}^{-2\gfix}
 +2^{-(t-s)j-2(r_1-\alpha)(J_{\mathrm{res}}-j)}
 \lesssim_{\log}N^{-\gfix}.
\]
Here \(\rho_{j,j'}^{-2\gfix} \lesssim\log^{2p\gfix}(e+N)\) on the resolved input and retained output ranges, while \(d\gfix\le\min\{t-s,2(r_1-\alpha)\}\) and \(2^{dJ_{\mathrm{res}}}\asymp N\).
Taking the maximum over \(0\le j\le J_{\mathrm{res}}\) proves \eqref{eq:fixed-band-shrinkage}.
In the adaptive setting, the support conditions \eqref{eq:supports} give \(\min\{t-s,t-\alpha\}\ge t-\alpha_+>0\), \(\min\{t'-s',t'-\alpha'\}\ge t'-\alpha'_+>0\) and \(r_1-\alpha-d/2\ge r_1-\alpha_+-d/2>0\).
The same constants and logarithmic powers therefore apply uniformly over the stated parameter ranges.
\end{proof}

\section{Proofs for Section~\ref{sec:localization}}\label{app:selection}
\label{app:adaptive-proof}

In this section, we prove Proposition~\ref{prop:localization} under the assumptions of Theorem~\ref{thm:adaptive} by showing that the expected hyperposterior mass of \(G_N^c\) tends to zero.
In Section~\ref{app:selection-reduction}, we classify the retained output bands as informative or weakly informed.
In Section~\ref{app:likelihood}, we use Bayes' formula to give a sufficient condition for excluding a general parameter set by finding comparison pairs that the observations increasingly favor over the corresponding candidate pairs.
Section~\ref{app:upper} constructs comparison pairs satisfying this condition to exclude profiles violating the conditions defining \(G_N\) on informative output bands.
For weakly informed bands, we further combine verification of this condition with the use of the output hyperprior to exclude the remaining profiles in \(G_N^c\).
In Section~\ref{app:selection-conclusion}, we combine these estimates to complete the proof.

\subsection{\texorpdfstring{Partition of the retained output bands}{Partition of the retained output bands}}
\label{app:selection-reduction}

Recall the set \(G_N\) of suitable parameter profiles defined in Section~\ref{sec:selection-mechanisms}:
\[
 G_N=\left\{\theta:
 \max\{v_{N,j'}(\theta_{j'}),
       b_{N,j'}(\theta_{j'};\A_0)\}
 \le\varepsilon_N,\quad
 \forall\,0\le j'\le J_{\mathrm{out}}\right\}.
\]
Let \(Q_{N,j'}(\cdot\mid\calD_N)\) denote the marginal hyperposterior of the parameter pair \(\theta_{j'}\) in output band \(j'\).
Then we have
\begin{equation}\label{eq:bandwise-hyperposterior-reduction}
 Q_N(G_N^c\mid\calD_N)
 \le \sum_{j'=0}^{J_{\mathrm{out}}}
 Q_{N,j'}\!\left(
 v_{N,j'}>\varepsilon_N\ \text{or}\
 b_{N,j'}>\varepsilon_N
 \,\middle|\,\calD_N\right).
\end{equation}
It therefore remains to control the hyperposterior mass of these pairs in the retained output bands.
For the bandwise hierarchy, the \(m_{j'}\) column regressions in the observation model \eqref{eq:standardized} share the parameter pair \(\theta_{j'}\) and jointly contribute to its posterior update.
At fine output resolutions, the contribution of the true operator may be small on average across these columns.
The observations may then provide too little information to rule out all unsuitable pairs.
Applying the norm bound from \eqref{eq:full-source-norm} and Lemma~\ref{lem:posterior-covariance} gives, on \(\Omega_N^{\mathsf U}\),
\begin{equation}\label{eq:source-response-bound}
 \|\U\B^0_{\cdot,j'}\|_{\mathrm{F}}^2
 \lesssim R^2 2^{2(r_2+s')j'}\sum_{\ell\ge0}2^{2s\ell}\|\U_\ell\|_{\mathrm{F}}^2
 \lesssim R^2N2^{2(r_2+s')j'},
\end{equation}
uniformly over the prescribed truths and output bands, where the last inequality follows from \(r_1-s>d/2\).
We identify the weakly informed bands as those for which this bound is logarithmically small relative to the band dimension \(m_{j'}\asymp2^{dj'}\).
For a sufficiently large fixed \(A_{\mathrm{weak}}>0\), set
\begin{equation}\label{eq:selection-output-ranges}
 \mathcal J_N^{\mathrm{weak}}
 =\bigl\{0\le j'\le J_{\mathrm{out}}:
   N2^{2(r_2+s')j'}\log^{A_{\mathrm{weak}}}(e+N)
   <2^{dj'}\bigr\}.
\end{equation}
The remaining retained bands form the set \(\mathcal J_N^{\mathrm{inf}}\) of informative output bands.

\subsection{A sufficient condition for excluding parameter profiles}
\label{app:likelihood}\label{app:mesh}

In this subsection, we give a sufficient condition for excluding a general parameter set.
Starting from Bayes' formula, we seek comparison pairs in the hyperprior support that the observations increasingly favor over the parameter pairs to be excluded.
The following lemma gives conditions on these comparison pairs in terms of the conditional mean and variance of the log marginal likelihood gain.
In Section~\ref{app:upper}, it therefore suffices to verify these conditions to show that the corresponding sets of profiles have vanishing expected hyperposterior mass.

\begin{lemma}[A sufficient condition for excluding profiles]
\label{lem:likelihood-comparison}\label{lem:likelihood-parameters}
Let \(\mathcal L_N(\U)\) be a general measurable set of regularity profiles, possibly depending on the input design \(\U\), with band parameters in the hyperprior support specified by \eqref{eq:supports}.
For the bandwise observation model \eqref{eq:standardized}, define the log marginal likelihood relative to the standard Gaussian noise density by
\begin{equation}\label{eq:band-evidence}
 \ell_{j'}(\theta_{j'})
 =-\frac{m_{j'}}2\log\det\mathbf R_{\theta,j'}
   +\frac12\tr\!\left[
     \Y_{j'}^{\mathsf T}
     (\mathbf I_N-\mathbf R_{\theta,j'}^{-1})
     \Y_{j'}\right],
\end{equation}
where \(\mathbf R_{\theta,j'}\) is the prior predictive covariance in \eqref{eq:KR}.

If, with \(\PP_\U\)-probability \(1-o(1)\) uniformly over the stated truth classes, for every \(\theta\in\mathcal L_N(\U)\), there exist a retained output band \(0\le j'\le J_{\mathrm{out}}\) and a comparison pair \(\theta^*_{j'}\) in the hyperprior support such that, for fixed constants \(c_0,C_0>0\),
\begin{equation}\label{eq:likelihood-comparison-conditions}
 \mu_{j'}(\theta_{j'},\theta^*_{j'})
 \ge c_0\log^2(e+N),
 \qquad
 \operatorname{Var}_{\boldsymbol\Xi}(\Delta\ell\mid\U)
 \le C_0\mu_{j'}(\theta_{j'},\theta^*_{j'}),
\end{equation}
where \(\Delta\ell =\ell_{j'}(\theta^*_{j'})-\ell_{j'}(\theta_{j'})\) and \(\mu_{j'}(\theta_{j'},\theta^*_{j'}) =\E_{\boldsymbol\Xi}[\Delta\ell\mid\U]\) are the log marginal likelihood gain and its conditional mean, respectively, then
\begin{equation}\label{eq:likelihood-posterior-comparison}
 \sup_{(s,s')\in\mathsf S}\sup_{\A_0\in\OO(s,s',R)}
 \E_{\A_0}Q_N(\mathcal L_N(\U)\mid\calD_N)\longrightarrow0.
\end{equation}
\end{lemma}

\begin{proof}
Conditional on the observed inputs, the bandwise observation model \eqref{eq:standardized} and the independent band priors \eqref{eq:hierarchy} give, for a general measurable set \(\mathcal B\) of band parameters,
\begin{equation}\label{eq:band-hyperposterior-ratio}
 Q_{N,j'}(\mathcal B\mid\calD_N)
 =\frac{\int_{\mathcal B}e^{\ell_{j'}(\eta)}\,\nu_{j'}(d\eta)}
        {\int e^{\ell_{j'}(\eta)}\,\nu_{j'}(d\eta)},
\end{equation}
where \(\nu_{j'}\) denotes the hyperprior for output band \(j'\).
Taking the product of these bandwise posteriors gives the hyperposterior \(Q_N(\cdot\mid\calD_N)\).
We first bound the denominator in Bayes' formula from below by integrating the marginal likelihood against the band hyperprior over a neighborhood of the comparison pair.
The mean and variance conditions in \eqref{eq:likelihood-comparison-conditions} then yield a likelihood gain large enough to offset the small prior mass of this neighborhood, driving the expected hyperposterior mass to zero.

\emph{Lower bound for the Bayes denominator.} We choose a small neighborhood of the comparison pair \(\theta^*_{j'}\) on which the log marginal likelihood differs from \(\ell_{j'}(\theta^*_{j'})\) by at most one.
On \(\Omega_N^{\mathsf U}\cap\Omega_N^{\boldsymbol\Xi}\), inserting the estimate \eqref{eq:source-response-bound} for \(\U\B^0_{\cdot,j'}\) and the bound \eqref{eq:noise-size-event} for \(\boldsymbol\Xi_{j'}\) into the observation model \eqref{eq:standardized} gives a polynomial bound in \(N\) for \(\|\Y_{j'}\|_{\mathrm{F}}\), uniformly over the \(O(\log N)\) retained output bands.
To control the parameter dependence of \(\ell_{j'}\), we differentiate \eqref{eq:band-evidence} and apply the estimate \eqref{eq:posterior-mean-derivative} for \(\nabla_{\theta_{j'}}\mathbf R_{\theta,j'}\), obtaining
\[
 \|\nabla_{\theta_{j'}}\ell_{j'}(\theta_{j'})\|
 \lesssim \bigl(Nm_{j'}+\|\Y_{j'}\|_{\mathrm{F}}^2\bigr)
          \|\nabla_{\theta_{j'}}\mathbf R_{\theta,j'}\|_{\op}
 \le N^k,
\]
for some fixed \(k>0\), uniformly over the retained bands and supported pairs.
A ball of radius \(N^{-k}\) therefore suffices.
Its intersection with the support \eqref{eq:supports} has area at least \(cN^{-2k}\).
The input-density lower bound \eqref{eq:input-density} and the output density \eqref{eq:output-density} give this neighborhood prior mass at least \( cN^{-2k}e^{-(j'+1)(\alpha'_+-\alpha'_-)} \ge cN^{-b} \) for some fixed \(b>0\), since \(J_{\mathrm{out}}=O(\log N)\).
Applying this prior mass estimate at both \(\theta_{j'}\) and \(\theta^*_{j'}\) gives
\begin{equation}\label{eq:evidence-comparison}
 \frac{e^{\ell_{j'}(\theta_{j'})}}
      {\int e^{\ell_{j'}(\eta)}\,\nu_{j'}(d\eta)}
 \le
 \frac{e^{\ell_{j'}(\theta_{j'})}}
      {cN^{-b}e^{\max\{\ell_{j'}(\theta_{j'}),
                        \ell_{j'}(\theta^*_{j'})\}-1}}
 \le CN^b\min\{1,e^{-\Delta\ell}\}.
\end{equation}

\emph{Marginal likelihood comparison.} We now show that the conditions in \eqref{eq:likelihood-comparison-conditions} make the likelihood gain \(\Delta\ell\) large enough to offset \(N^b\) in \eqref{eq:evidence-comparison} with high conditional probability.
Denote \(\mu_{j'}(\theta_{j'},\theta^*_{j'})\) by \(\mu\).
Substituting the bandwise observation model \eqref{eq:standardized} into \(\Delta\ell\) then gives
\begin{equation}\label{eq:likelihood-gain-decomposition}
 \Delta\ell-\mu
 =\tr[\boldsymbol\Xi_{j'}^{\mathsf T}
   (\mathbf R_{\theta,j'}^{-1}-\mathbf R_{\theta^*,j'}^{-1})
   \U\B^0_{\cdot,j'}]
 +\tfrac12\tr[
   (\mathbf R_{\theta,j'}^{-1}-\mathbf R_{\theta^*,j'}^{-1})
   (\boldsymbol\Xi_{j'}\boldsymbol\Xi_{j'}^{\mathsf T}
      -m_{j'}\mathbf I_N)].
\end{equation}
The mean condition in \eqref{eq:likelihood-comparison-conditions} gives \(\mu\ge c_0\log^2(e+N)\), so \(\mu/2-b\log N\to\infty\) and hence \(N^be^{-\Delta\ell}\to0\) whenever \(\Delta\ell\ge\mu/2\).
It remains to bound the probability that \(\Delta\ell<\mu/2\).

Recall that \(\boldsymbol\Xi_{j'}\) has independent standard Gaussian entries.
Both terms in \eqref{eq:likelihood-gain-decomposition} have conditional mean zero, and their conditional covariance vanishes because centered Gaussian third moments vanish.
A direct calculation therefore gives
\begin{equation}\label{eq:likelihood-comparison-variance}
 \operatorname{Var}_{\boldsymbol\Xi}(\Delta\ell\mid\U)
 =\bigl\|(\mathbf R_{\theta,j'}^{-1}-\mathbf R_{\theta^*,j'}^{-1})
          \U\B^0_{\cdot,j'}\bigr\|_{\mathrm{F}}^2
  +\tfrac{m_{j'}}2\bigl\|\mathbf R_{\theta,j'}^{-1}
          -\mathbf R_{\theta^*,j'}^{-1}\bigr\|_{\mathrm{F}}^2\le C_0\mu .
\end{equation}
The last inequality follows from the variance condition in \eqref{eq:likelihood-comparison-conditions}.
Conditional on \(\U\), we apply the Gaussian concentration inequality \citep[Proposition~5.34]{Vershynin2012} and the Hanson--Wright inequality \citep[Theorem~1.1]{RudelsonVershynin2013} to the linear and centered quadratic terms in \eqref{eq:likelihood-gain-decomposition}, respectively, at threshold \(\mu/4\).
Using the variance bound above and \(\|\mathbf R_{\theta,j'}^{-1}-\mathbf R_{\theta^*,j'}^{-1}\|_{\op}\le1\) from the predictive covariance \eqref{eq:KR}, we then obtain \(\PP_{\boldsymbol\Xi}(\Delta\ell<\mu/2\mid\U)\le4e^{-c\mu}\).

\emph{Hyperposterior mass.} For every comparison satisfying \eqref{eq:likelihood-comparison-conditions}, we now have
\[
 \E_{\boldsymbol\Xi}\!\left[\min\{1,e^{-\Delta\ell}\}\mid\U\right]
 \le e^{-\mu/2}
    +\PP_{\boldsymbol\Xi}\!\left(\Delta\ell<\mu/2\mid\U\right)
 \le Ce^{-c'\log^2(e+N)} .
\]
Integrating \eqref{eq:evidence-comparison} over the pairs satisfying \eqref{eq:likelihood-comparison-conditions} in each band and summing over \(j'\le J_{\mathrm{out}}\) bounds \(\E_{\boldsymbol\Xi}[\mathbf1_{\Omega_N^{\boldsymbol\Xi}}Q_N(\mathcal L_N(\U)\mid\calD_N)\mid\U]\) by \(C(J_{\mathrm{out}}+1)N^b e^{-c'\log^2(e+N)}=o(1)\) on \(\Omega_N^{\mathsf U}\) whenever the comparison assumption holds.
Adding the failure probabilities from Lemma~\ref{lem:posterior-covariance} and \eqref{eq:standardized-noise-probability}, together with the assumed \(o(1)\) failure probability of the comparison conditions in \eqref{eq:likelihood-comparison-conditions}, proves \eqref{eq:likelihood-posterior-comparison} uniformly over the stated truth classes.
\end{proof}

\begin{remark}[Conditional mean of the likelihood gain]
\label{rem:expected-likelihood-gain}
To calculate \(\mu_{j'}(\theta_{j'},\theta^*_{j'})\), we take the conditional expectation of \(\Delta\ell\) given \(\U\) under the bandwise observation model \eqref{eq:standardized}, obtaining
\begin{equation}\label{eq:expected-score-main}
 2\mu_{j'}(\theta_{j'},\theta^*_{j'})
 =(T_{\theta_{j'}}-T_{\theta^*_{j'}})+(H_{\theta_{j'}}-H_{\theta^*_{j'}}),
\end{equation}
where, for \(f(x)=\log(1+x)-x/(1+x)\),
\begin{equation}\label{eq:likelihood-costs}
 T_{\theta_{j'}}=\|\mathbf R_{\theta,j'}^{-1/2}\U\B^0_{\cdot,j'}\|_{\mathrm{F}}^2,
 \qquad H_{\theta_{j'}}=m_{j'}\tr f(\mathbf R_{\theta,j'}-\mathbf I_N).
\end{equation}
Here \(T_{\theta_{j'}}\) contains the noiseless response \(\U\B^0_{\cdot,j'}\), while \(H_{\theta_{j'}}\) depends only on the prior predictive covariance \(\mathbf R_{\theta,j'}\).
\end{remark}

\subsection{Parameter selection on retained output bands}
\label{app:lower}\label{app:upper}

In this section, we first exclude profiles with \(b_{N,j'}>\varepsilon_N\) on retained output bands in Lemma~\ref{lem:bias-selection}.
We then treat profiles with \(v_{N,j'}>\varepsilon_N\) separately on informative and weakly informed output bands in Lemmas~\ref{lem:informative-variation-selection} and~\ref{lem:weak-variation-selection}, respectively.

\begin{lemma}[Exclusion of profiles with \(b_{N,j'}>\varepsilon_N\)]
\label{lem:bias-selection}
Under the assumptions of Theorem~\ref{thm:adaptive}, for any fixed \(R>0\) and sufficiently large fixed \(K_0\), we have
\begin{equation}\label{eq:bias-selection}
 \sup_{(s,s')\in\mathsf S}\,
 \sup_{\A_0\in\OO(s,s',R)}
 \E_{\A_0}Q_N\!\left(
   \exists\,0\le j'\le J_{\mathrm{out}}:
   b_{N,j'}(\theta_{j'};\A_0)>\varepsilon_N
   \,\middle|\,\calD_N\right)\longrightarrow0.
\end{equation}
\end{lemma}

\begin{proof}
\emph{Choice of comparison pair.} We first relate the parameter profiles to the conditions in Lemma~\ref{lem:likelihood-comparison}.
Fix a retained output band \(0\le j'\le J_{\mathrm{out}}\) with \(b_{N,j'}(\theta_{j'};\A_0)>\varepsilon_N\), and choose the input block \(j\le J_{\mathrm{res}}\) attaining the maximum in the definition of \(b_{N,j'}\).
Since \(H_{\theta_{j'}}\ge0\), Remark~\ref{rem:expected-likelihood-gain} shows that the mean condition in \eqref{eq:likelihood-comparison-conditions} holds once
\[
  T_{\theta_{j'}}-T_{\theta^*_{j'}}
  \ge H_{\theta^*_{j'}}+2c_0\log^2(e+N).
\]

We seek a comparison pair for which the decrease \(T_{\theta_{j'}}-T_{\theta^*_{j'}}\) dominates the covariance cost \(H_{\theta^*_{j'}}\).
To guide this choice, we first use \(b_{N,j'}(\theta_{j'};\A_0)>\varepsilon_N\) to derive a lower bound for this decrease from the selected input block.
Applying \eqref{eq:resolved-covariance-ratio} at this block gives
\[
 b_{N,j'}
 \le
 2^{-tj-(t'+r_2)j'}\|\B^0_{j,j'}\|_{\op}
 \left[
 \min\left\{1,\frac{1}{L_{j,j'}q_{j,j'}}\right\}
 +C2^{-2(r_1-\alpha_{j'})(J_{\mathrm{res}}-j)}
 \right].
\]
For the first term, we use \(\min\{1,x^{-1}\}\le2/(1+x)\), with \(x=L_{j,j'}q_{j,j'}\).
For the second term, the regularity bound \eqref{eq:standard-scales} gives \(2^{-tj-(t'+r_2)j'}\|\B^0_{j,j'}\|_{\op}\lesssim R2^{-(t-s)j-(t'-s')j'}\).
Since \(t'>s'\) and \(d\gs(s,s')\le\min\{t-s,2(r_1-\alpha_{j'})\}\), this estimate, together with \(2^{dJ_{\mathrm{res}}}\asymp N\) from Definition~\ref{def:sample-resolved}, bounds this term by \(CR2^{-d\gs(s,s')J_{\mathrm{res}}}\lesssim RN^{-\gs(s,s')}=o(\varepsilon_N)\).
Combining these estimates with \(b_{N,j'}>\varepsilon_N\), we obtain
\begin{equation}\label{eq:local-source-budget}
 2^{-tj-(t'+r_2)j'}\|\B^0_{j,j'}\|_{\op}
 \gtrsim \varepsilon_N
 \bigl(1+L_{j,j'}q_{j,j'}(\theta_{j'})\bigr).
\end{equation}
Applying \(A^{-1}-B^{-1}\succeq B^{-1}(B-A)B^{-1}\) to \(A=\mathbf R_{\theta,j'}\) and \(B=\mathbf R_{\theta^*,j'}\) gives
\begin{equation}\label{eq:bias-response-gain-lower}
\begin{aligned}
T_{\theta_{j'}}-T_{\theta^*_{j'}}
&=\tr\!\left[
(\U\B^0_{\cdot,j'})^{\mathsf T}
(\mathbf R_{\theta,j'}^{-1}-\mathbf R_{\theta^*,j'}^{-1})
\U\B^0_{\cdot,j'}
\right]\\
&\ge \sum_{\ell\ge0}
\bigl(q_{\ell,j'}(\theta^*_{j'})-q_{\ell,j'}(\theta_{j'})\bigr)
\|\U_\ell^{\mathsf T}\mathbf R_{\theta^*,j'}^{-1}\U\B^0_{\cdot,j'}\|_{\mathrm{F}}^2\\
&\ge \bigl(q_{j,j'}(\theta^*_{j'})-q_{j,j'}(\theta_{j'})\bigr)
\|\U_j^{\mathsf T}\mathbf R_{\theta^*,j'}^{-1}\U\B^0_{\cdot,j'}\|_{\mathrm{F}}^2
\end{aligned}
\end{equation}
for every \(\theta^*_{j'}\) in the support \eqref{eq:supports} satisfying \(q_{\ell,j'}(\theta^*_{j'}) \ge q_{\ell,j'}(\theta_{j'})\) for every \(\ell\).

To estimate the lower bound in \eqref{eq:bias-response-gain-lower}, we first show that, for the selected input block \(j\), there holds
\begin{equation}\label{eq:selection-cross-input-bound}
 \|q_{j,j'}(\theta^*_{j'})\U_j^{\mathsf T}
   \mathbf R_{\theta^*,j'}^{-1}
   \U\B^0_{\cdot,j'}\|_{\op}
 \gtrsim \|\B^0_{j,j'}\|_{\op}
\end{equation}
whenever \(L_{j,j'}q_{j,j'}(\theta^*_{j'})\ge1\).
On the input event \(\Omega_N^{\mathsf S}\subseteq\Omega_N^{\mathsf U}\) in Lemma~\ref{lem:cross-input-event-probability}, write \(\U\B^0_{\cdot,j'} =\U_j\B^0_{j,j'} +\sum_{\ell\ne j}\U_\ell\B^0_{\ell,j'}\).
For the selected input block \(j\), the estimate \eqref{eq:tail-scale-equivalence} and the prior variances \eqref{eq:q-adaptive} give \(\Delta_{N,j'}(\theta^*) \lesssim L_{j,j'}q_{j,j'}(\theta^*_{j'})\).
Applying Woodbury's identity to \(\mathbf R_{\theta^*,j'}=\mathbf R_{-j}(\theta^*)+q_{j,j'}(\theta^*_{j'})\U_j\U_j^{\mathsf T}\) in \eqref{eq:KR} and using \eqref{eq:prefix-effective-information} yields
\[
\|q_{j,j'}(\theta^*_{j'})\U_j^{\mathsf T}\mathbf R_{\theta^*,j'}^{-1}\U_j\B^0_{j,j'}\|_{\op}\gtrsim\frac{L_{j,j'}q_{j,j'}(\theta^*_{j'})}{1+\Delta_{N,j'}(\theta^*)+L_{j,j'}q_{j,j'}(\theta^*_{j'})}\|\B^0_{j,j'}\|_{\op}\gtrsim\|\B^0_{j,j'}\|_{\op},
\]
whenever \(L_{j,j'}q_{j,j'}(\theta^*_{j'})\ge1\).

For the sum over \(\ell\ne j\), applying the cross-input estimate \eqref{eq:resolved-receiving-cross-input} in Lemma~\ref{lem:supp-resolved-bias} gives
\[
 2^{-tj-(t'+r_2)j'}
 \bigl\|q_{j,j'}(\theta^*_{j'})\U_j^{\mathsf T}
 \mathbf R_{\theta^*,j'}^{-1}
 \sum_{\ell\ne j}\U_\ell\B^0_{\ell,j'}\bigr\|_{\op}
 \lesssim_{\log}
 R\bigl[N^{-1/2}+N^{-(t-s)/d}\bigr]
 2^{-(t'-s')j'},
\]
which is \(o(\varepsilon_N)\) uniformly over the prescribed truths and profiles, for sufficiently large \(K_0\).
Applying \eqref{eq:local-source-budget} and the reverse triangle inequality proves \eqref{eq:selection-cross-input-bound}.

Substituting \eqref{eq:selection-cross-input-bound} into \eqref{eq:bias-response-gain-lower}, we have \( T_{\theta_{j'}}-T_{\theta^*_{j'}} \gtrsim \frac{q_{j,j'}(\theta^*_{j'})-q_{j,j'}(\theta_{j'})} {q_{j,j'}(\theta^*_{j'})^2} \|\B^0_{j,j'}\|_{\op}^2.\) Applying \eqref{eq:local-source-budget} then gives
\begin{equation}\label{eq:bias-general-response-gain}
 T_{\theta_{j'}}-T_{\theta^*_{j'}}
 \gtrsim
 \varepsilon_N^2\,2^{2tj+2(t'+r_2)j'}
 \frac{\bigl(q_{j,j'}(\theta^*_{j'})-q_{j,j'}(\theta_{j'})\bigr)
       \bigl(1+L_{j,j'}q_{j,j'}(\theta_{j'})\bigr)^2}
      {q_{j,j'}(\theta^*_{j'})^2},
\end{equation}
where the factor \(\bigl(q_{j,j'}(\theta^*_{j'})-q_{j,j'}(\theta_{j'})\bigr)/q_{j,j'}(\theta^*_{j'})^2\) is maximized when \(q_{j,j'}(\theta^*_{j'})=2q_{j,j'}(\theta_{j'})\).
To obtain a decrease in \(T\) large enough for the mean condition while ensuring \(L_{j,j'}q_{j,j'}(\theta^*_{j'})\ge1\), we therefore choose a comparison pair with
\[
  q_{j,j'}(\theta^*_{j'})
  =2q_{j,j'}(\theta_{j'})+L_{j,j'}^{-1}.
\]
To see that this variance is attainable in the support \eqref{eq:supports}, note that, by the definition in \eqref{eq:shrinkage-comparison-factor}, \(h_{N,j,j'}(s,s')/q_{j,j'}(s,s') \ge(1+L_{j,j'}q_{j,j'}(s,s'))^{-1}\), since \(\Delta_{N,j'}(s,s')\ge0\).
The regularity bound \eqref{eq:standard-scales} and \eqref{eq:fixed-band-shrinkage} give \(b_{N,j'}((s,s');\A_0) \lesssim_{\log}RN^{-\gs(s,s')}=o(\varepsilon_N)\) for sufficiently large \(K_0\).
Applying the definition of \(b_{N,j'}\) at the selected block and using \eqref{eq:local-source-budget}, we obtain
\[
 \frac{1+L_{j,j'}q_{j,j'}(\theta_{j'})}{1+L_{j,j'}q_{j,j'}(s,s')}
 \lesssim \frac{b_{N,j'}((s,s');\A_0)}{\varepsilon_N}=o(1).
\]
For sufficiently large \(N\), the prescribed variance lies between \(q_{j,j'}(\theta_{j'})\) and \(q_{j,j'}(s,s')\le q_{j,j'}(\alpha_+,\alpha'_+)\).
By continuity of \(q_{j,j'}\) in \eqref{eq:q-adaptive}, this variance can be attained by increasing the band parameters from \(\theta_{j'}\) toward \((\alpha_+,\alpha'_+)\), while also ensuring \(q_{\ell,j'}(\theta^*_{j'})\ge q_{\ell,j'}(\theta_{j'})\) for every \(\ell\).

\emph{Verification of the mean condition.} Substituting the chosen prior variance into \eqref{eq:bias-general-response-gain} and using \(L_{j,j'}=N2^{-2r_1j}\) gives
\begin{equation}\label{eq:bias-response-gain}
 T_{\theta_{j'}}-T_{\theta^*_{j'}}
 \gtrsim
 N{\varepsilon_N}^2\,2^{2(t-r_1)j+2(t'+r_2)j'}
 L_{j,j'}q_{j,j'}(\theta^*_{j'}).
\end{equation}
Applying the regularity bound \eqref{eq:standard-scales} in \eqref{eq:local-source-budget} gives \(2^{(t-s)j+(t'-s')j'}\lesssim R/\varepsilon_N\).
Using the definition of \(\gs(s,s')\) in \eqref{eq:gamma-star}, we then obtain \(2^{[2(t-r_1)-d]j+[2(t'+r_2)-d]j'}\ge2^{-(1/\gs(s,s')-2)[(t-s)j+(t'-s')j']}\gtrsim_R\varepsilon_N^{1/\gs(s,s')-2}\).
Substituting this estimate into \eqref{eq:bias-response-gain} and using \(m_jm_{j'}\asymp2^{d(j+j')}\) yields
\[
  T_{\theta_{j'}}-T_{\theta^*_{j'}}
  \ge c(R)m_jm_{j'}L_{j,j'}q_{j,j'}(\theta^*_{j'})
  N\varepsilon_N^{1/\gs(s,s')},
\]
where \(c(R)>0\) depends on the fixed radius \(R\).

To bound \(H_{\theta^*_{j'}}\), we first consider a general supported profile \(\eta\).
Applying \(f(x)\le\log(1+x)\) in the definition \eqref{eq:likelihood-costs} gives \(H_{\eta_{j'}}\le m_{j'}\log\det\mathbf R_{\eta,j'}\).
On \(\Omega_N^{\mathsf U}\), we have \(\tr(\U_\ell^{\mathsf T}\U_\ell) \lesssim m_\ell L_{\ell,j'}\) by Lemma~\ref{lem:posterior-covariance}.
Log-determinant subadditivity and Jensen's inequality on each block therefore give
\begin{equation}\label{eq:input-determinant-bound}
 \log\det\mathbf R_{\eta,j'}\le
 \sum_{\ell\ge0}m_\ell\log(1+CL_{\ell,j'}q_{\ell,j'}(\eta_{j'})).
\end{equation}
We split the input scales at \(j\).
The input scales \(\ell\le j\) contribute \(O(m_j\log(e+N))\), since each logarithm is \(O(\log(e+N))\) and \(\sum_{\ell\le j}m_\ell\lesssim m_j\).
For \(\ell>j\), the prior variances \eqref{eq:q-adaptive} give \(L_{\ell,j'}q_{\ell,j'}(\eta_{j'}) \lesssim 2^{-2(r_1-\alpha_+)(\ell-j)}L_{j,j'}q_{j,j'}(\eta_{j'})\).
Using \(\log(1+x)\le x\) and \(2(r_1-\alpha_+)>d\), summing over \(\ell>j\) gives a contribution of \(O(m_jL_{j,j'}q_{j,j'}(\eta_{j'}))\).
Combining the two estimates gives
\begin{equation}\label{eq:covariance-cost-at-cutoff}
 H_{\eta_{j'}}\le m_{j'}\log\det\mathbf R_{\eta,j'}
 \lesssim m_{j'}m_j\{\log(e+N)+L_{j,j'}q_{j,j'}(\eta_{j'})\}.
\end{equation}
Applying \eqref{eq:covariance-cost-at-cutoff} with \(\eta=\theta^*\) and using \(L_{j,j'}q_{j,j'}(\theta^*_{j'})\ge1\), we obtain
\begin{equation}\label{eq:comparator-determinant-cost}
  H_{\theta^*_{j'}}
  \lesssim m_jm_{j'}L_{j,j'}q_{j,j'}(\theta^*_{j'})
  \log(e+N).
\end{equation}
Since \(N{\varepsilon_N}^{1/\gs(s,s')}=\log^{K_0/\gs(s,s')}(e+N)\), sufficiently large \(K_0\) then gives \(H_{\theta^*_{j'}}+\log^2(e+N) =o(T_{\theta_{j'}}-T_{\theta^*_{j'}})\).
By \eqref{eq:expected-score-main}, this verifies the mean condition in \eqref{eq:likelihood-comparison-conditions} and gives \(\mu_{j'}(\theta_{j'},\theta^*_{j'}) \gtrsim T_{\theta_{j'}}-T_{\theta^*_{j'}}\).

\emph{Verification of the variance condition.} By construction, \(0\preceq\mathbf R_{\theta,j'}^{-1}-\mathbf R_{\theta^*,j'}^{-1} \preceq\mathbf I_N-\mathbf R_{\theta^*,j'}^{-1}\preceq\mathbf I_N\).
Thus \(\|(\mathbf R_{\theta,j'}^{-1} -\mathbf R_{\theta^*,j'}^{-1}) \U\B^0_{\cdot,j'}\|_{\mathrm{F}}^2 \le T_{\theta_{j'}}-T_{\theta^*_{j'}}\).
For the centered quadratic term in \eqref{eq:likelihood-gain-decomposition}, applying \((1-(1+x)^{-1})^2=(x/(1+x))^2\le2f(x)\), with \(f\) as in \eqref{eq:likelihood-costs}, to the eigenvalues of \(\mathbf R_{\theta^*,j'}-\mathbf I_N\) gives
\[
\frac{m_{j'}}2
\|\mathbf R_{\theta,j'}^{-1}-\mathbf R_{\theta^*,j'}^{-1}\|_{\mathrm{F}}^2
\le
\frac{m_{j'}}2
\|\mathbf I_N-\mathbf R_{\theta^*,j'}^{-1}\|_{\mathrm{F}}^2
\le H_{\theta^*_{j'}}.
\]
Hence
\[
 \operatorname{Var}_{\boldsymbol\Xi}
 [\ell_{j'}(\theta^*_{j'})-\ell_{j'}(\theta_{j'})\mid\U]
 \le T_{\theta_{j'}}-T_{\theta^*_{j'}}+H_{\theta^*_{j'}}
 \lesssim\mu_{j'}(\theta_{j'},\theta^*_{j'}).
\]
Thus both conditions in \eqref{eq:likelihood-comparison-conditions} hold on \(\Omega_N^{\mathsf S}\), uniformly over \((s,s')\in\mathsf S\) and \(\A_0\in\OO(s,s',R)\).
Since Lemma~\ref{lem:cross-input-event-probability} gives \(\PP_{\U}((\Omega_N^{\mathsf S})^c)=o(1)\), applying Lemma~\ref{lem:likelihood-comparison} therefore proves \eqref{eq:bias-selection}.
\end{proof}

\begin{lemma}[Exclusion of profiles with \(v_{N,j'}>\varepsilon_N\) on informative output bands]
\label{lem:informative-variation-selection}\label{lem:variation-selection}
Under the assumptions of Theorem~\ref{thm:adaptive}, for any fixed \(R>0\) and sufficiently large fixed \(K_0\), we have
\begin{equation}\label{eq:var-selection}
 \sup_{(s,s')\in\mathsf S}\,
 \sup_{\A_0\in\OO(s,s',R)}
 \E_{\A_0}Q_N\!\left(
 \exists\,j'\in\mathcal J_N^{\mathrm{inf}}:
 v_{N,j'}(\theta_{j'})>\varepsilon_N
 \,\middle|\,\calD_N\right)\longrightarrow0.
\end{equation}
\end{lemma}

\begin{proof}
\emph{Choice of comparison pair.} We first examine how the parameter profiles enter the conditions in Lemma~\ref{lem:likelihood-comparison}.
Fix an informative output band \(j'\in\mathcal J_N^{\mathrm{inf}}\) and a parameter pair \(\theta_{j'}\) with \(v_{N,j'}(\theta_{j'})>\varepsilon_N\), and work on the input event \(\Omega_N^{\mathsf U}\) of Lemma~\ref{lem:posterior-covariance}.
By Remark~\ref{rem:expected-likelihood-gain} and \(T_{\theta_{j'}}\ge0\), the mean condition in \eqref{eq:likelihood-comparison-conditions} follows if
\begin{equation}\label{eq:comparison-mean-target}
 H_{\theta_{j'}}
 \ge H_{\theta^*_{j'}}+T_{\theta^*_{j'}}
    +2c_0\log^2(e+N).
\end{equation}
For \(\theta_{j'}\) in the hyperprior support \eqref{eq:supports}, applying the input covariance comparison in Lemma~\ref{lem:posterior-covariance} to the predictive covariance \eqref{eq:KR} gives \(\mathbf R_{\theta,j'}-\mathbf I_N\succeq q_{\ell,j'}(\theta_{j'})\U_\ell\U_\ell^{\mathsf T}\), with \(\U_\ell^{\mathsf T}\U_\ell\succeq c_1L_{\ell,j'}\mathbf I_{m_\ell}\).
Hence
\begin{equation}\label{eq:blockwise-covariance-cost-lower}
 H_{\theta_{j'}}
 \ge m_{j'}m_\ell
 f\!\left(c_1L_{\ell,j'}q_{\ell,j'}(\theta_{j'})\right),
 \qquad 0\le\ell\le J_{\mathrm{res}},
\end{equation}
with \(f\) defined in \eqref{eq:likelihood-costs} and \(c_1>0\) a fixed lower comparison constant.
The resolved input scale \(\ell\) will be chosen below so that this lower bound dominates the right-hand side of \eqref{eq:comparison-mean-target}.

We next estimate \(H_{\theta^*_{j'}}+T_{\theta^*_{j'}}\) in \eqref{eq:comparison-mean-target} to guide our choice of comparison pair.
We start with \(T_{\theta^*_{j'}}\).
For a general input scale \(0\le k\le J_{\mathrm{res}}\), splitting at \(k\) and using the prior predictive covariance \eqref{eq:KR} gives \(\mathbf R_{\theta^*,j'}\succeq\mathbf I_N+\sum_{\ell\le k}q_{\ell,j'}(\theta^*_{j'})\U_\ell\U_\ell^{\mathsf T}\).
Hence
\[
 \left\|\mathbf R_{\theta^*,j'}^{-1/2}
       \sum_{\ell\le k}\U_\ell\B^0_{\ell,j'}\right\|_{\mathrm{F}}^2
 \le\sum_{\ell\le k}
       \frac{\|\B^0_{\ell,j'}\|_{\mathrm{F}}^2}
            {q_{\ell,j'}(\theta^*_{j'})}.
\]
For the sum over \(\ell>k\), applying the norm bound from \eqref{eq:full-source-norm} and the estimates on \(\Omega_N^{\mathsf U}\) in Lemma~\ref{lem:posterior-covariance} gives
\[
\begin{aligned}
 \left\|\sum_{\ell>k}\U_\ell\B^0_{\ell,j'}\right\|_{\mathrm{F}}^2
 &{}\lesssim R^2 2^{2(r_2+s')j'}\min\{\|\U_{>k}\D^s\|_{\mathrm{HS}}^2,m_{j'}\|\U_{>k}\D^s\|_{\op}^2\}\\
 &{}\lesssim R^2N2^{2(r_2+s')j'-2(r_1-s)k}\min\{m_k,m_{j'}\}.
\end{aligned}
\]
Using \(\mathbf R_{\theta^*,j'}\succeq c(1+\Delta_{N,j'}(\theta^*))\mathbf I_N\) from Lemma~\ref{lem:posterior-covariance} and combining the two contributions gives
\begin{equation}\label{eq:comparison-response-bound}
 T_{\theta^*_{j'}}
 \lesssim\sum_{\ell\le k}
   \frac{\|\B^0_{\ell,j'}\|_{\mathrm{F}}^2}
        {q_{\ell,j'}(\theta^*_{j'})}
 +\frac{R^2N2^{2(r_2+s')j'-2(r_1-s)k}
        \min\{m_k,m_{j'}\}}
       {1+\Delta_{N,j'}(\theta^*)}.
\end{equation}

We first evaluate \eqref{eq:comparison-response-bound} at the matched pair \((s,s')\), where the regularity factors in \eqref{eq:source-block-norms} and the prior variances \eqref{eq:q-adaptive} cancel, giving
\begin{equation}\label{eq:matched-coefficient-ratio}
 \frac{\|\B^0_{\ell,j'}\|_{\mathrm{F}}^2}
      {q_{\ell,j'}(s,s')}
 \lesssim R^2\rho_{\ell,j'}^{-2}m_\ell m_{j'}.
\end{equation}
Substituting this estimate into \eqref{eq:comparison-response-bound} gives
\[
 T_{(s,s')}
 \lesssim R^2\rho_{k,j'}^{-2}m_km_{j'}
 \left[1+
 \frac{L_{k,j'}q_{k,j'}(s,s')}
      {1+\Delta_{N,j'}(s,s')}\right],
\]
where the upper bound suggests the threshold \(L_{k,j'}q_{k,j'}(s,s')\asymp1\), corresponding to the prior--data boundary in \eqref{eq:population-information-region}.
Let \(J\le J_{\mathrm{res}}\) be the largest resolved input scale satisfying \(L_{J,j'}q_{J,j'}(s,s')\ge1\), taking \(J=0\) if no such scale exists.
By the definition of \(J\) and the estimate \eqref{eq:tail-scale-equivalence} for \(\Delta_{N,j'}(s,s')\), we have \(L_{J,j'}q_{J,j'}(s,s')/(1+\Delta_{N,j'}(s,s'))\lesssim1\).
Taking \(k=J\) therefore gives \(T_{(s,s')}\lesssim_{\log}R^2m_{j'}m_J\).
Besides, the determinant estimate \eqref{eq:covariance-cost-at-cutoff}, together with \(\log\det\mathbf R_{(s,s'),j'}\le N\log\|\mathbf R_{(s,s'),j'}\|_{\op}\lesssim N\log(e+N)\), gives \(H_{(s,s')}\lesssim_{\log}m_{j'}m_J\).
Thus, we have
\begin{equation}\label{eq:matched-score-cost}
 H_{(s,s')}+T_{(s,s')}
 \lesssim_{\log}(1+R^2)m_{j'}m_J,
\end{equation}
where the upper bound involves \(m_J\), up to logarithmic factors.
To satisfy \eqref{eq:comparison-mean-target}, we seek a finer resolved input scale at which the lower bound for \(H_{\theta_{j'}}\) dominates this upper bound and \(2c_0\log^2(e+N)\).
We therefore evaluate \eqref{eq:blockwise-covariance-cost-lower} at
\begin{equation}\label{eq:comparison-input-scale}
 \ell_*=\min\{J+\lceil c\log\log(e+N)\rceil,
             J_{\mathrm{res}}\},
\end{equation}
where \(c>0\) is sufficiently large.
When \(J_{\mathrm{res}}-J\ge \lceil c\log\log(e+N)\rceil\), the ratio \(m_{\ell_*}/m_J\asymp2^{d(\ell_*-J)}\) can absorb the logarithmic factors in the upper bound for \(H_{(s,s')}+T_{(s,s')}\) in \eqref{eq:matched-score-cost}, allowing the lower bound for \(H_{\theta_{j'}}\) in \eqref{eq:blockwise-covariance-cost-lower} to dominate this upper bound.
Thus, it suffices to take \(\theta^*_{j'}=(s,s')\) and use the splitting scale \(k=J\).

When \(J_{\mathrm{res}}-J< \lceil c\log\log(e+N)\rceil\), we have \(\ell_*=J_{\mathrm{res}}\), and the ratio \(m_{\ell_*}/m_J\) may not be large enough to yield the desired comparison.
We therefore increase the matched prior variances to remove the factor \(\rho_{\ell,j'}^{-2}\) in \eqref{eq:matched-coefficient-ratio} by taking
\begin{equation}\label{eq:saturation-comparator}
 \theta^*_{j'}=\left(s,\ s'+
 \frac{p\log_2(1+J_{\mathrm{res}}+j')}{j'}\right),
\end{equation}
for which \(q_{\ell,j'}(\theta^*_{j'})= \rho_{J_{\mathrm{res}},j'}^{-2}q_{\ell,j'}(s,s')\).
In this case, \(J=J_{\mathrm{res}}-O(\log\log(e+N))>0\) for sufficiently large \(N\).
Substituting the prior variance \eqref{eq:q-adaptive} into \(L_{J,j'}q_{J,j'}(s,s')\ge1\) gives
\[
 2(r_2+s')j'
 \ge2(r_1-s)J-\log_2N-C
 \gtrsim\log N,
\]
since \(r_1-s>d/2\) and \(2^{dJ_{\mathrm{res}}}\asymp N\).
Hence \(j'\gtrsim\log N\), and \(\frac{p\log_2(1+J_{\mathrm{res}}+j')}{j'} =O\!\left(\frac{\log\log N}{\log N}\right)=o(1)\).
Since \(s'\le s'_+<\alpha'_+\), the adjusted pair belongs to the hyperprior support \eqref{eq:supports} for sufficiently large \(N\).
We evaluate \eqref{eq:comparison-response-bound} at \(k=\ell_*=J_{\mathrm{res}}\), which suffices to obtain the desired comparison for this adjusted pair, as shown below.

\emph{Verification of the mean condition.} We start by evaluating \eqref{eq:blockwise-covariance-cost-lower} at the input scale \(\ell_*\) to bound \(H_{\theta_{j'}}\) from below.
To this end, we first show that \(v_{N,j'}(\theta_{j'})>\varepsilon_N\) implies
\begin{equation}\label{eq:selected-input-information}
 L_{\ell_*,j'}q_{\ell_*,j'}(\theta_{j'})
 >
 \log^{D+1}(e+N)\{1+\Delta_{N,j'}(s,s')\},
\end{equation}
for fixed \(D>2p\) and sufficiently large \(K_0\).
By the definition of \(v_{N,j'}\) in Section~\ref{sec:selection-mechanisms}, splitting at input scale \(\ell_*\) gives
\[
 v_{N,j'}(\theta_{j'})
 =2^{-(t'+r_2)j'}\max\!\left\{
 \max_{\ell\le\ell_*}2^{-t\ell}d_{\ell,j'}
 \sqrt{h_{N,\ell,j'}(\theta)},\
 \sup_{\ell>\ell_*}2^{-t\ell}d_{\ell,j'}
 \sqrt{h_{N,\ell,j'}(\theta)}\right\}.
\]
At the matched pair, the informative-band condition \eqref{eq:selection-output-ranges} and the prior variances \eqref{eq:q-adaptive} give \(L_{0,j'}q_{0,j'}(s,s')\gtrsim_{\log}1\), so the definition of \(J\) guarantees \(L_{J,j'}q_{J,j'}(s,s')\gtrsim_{\log}1\).
Since \(\ell_*-J=O(\log\log(e+N))\) by \eqref{eq:comparison-input-scale}, we have
\[
 L_{\ell,j'}q_{\ell,j'}(s,s')
 \gtrsim L_{\ell_*,j'}q_{\ell_*,j'}(s,s')
 \gtrsim_{\log}L_{J,j'}q_{J,j'}(s,s'),
 \qquad \ell\le\ell_*.
\]
Besides, the estimate \eqref{eq:tail-scale-equivalence} for \(\Delta_{N,j'}(s,s')\) and the prior variances \eqref{eq:q-adaptive} give \(\Delta_{N,j'}(s,s')\allowbreak\asymp L_{J_{\mathrm{res}},j'}q_{J_{\mathrm{res}},j'}(s,s')\lesssim L_{\ell_*,j'}q_{\ell_*,j'}(s,s')\).
Combining these estimates, we obtain
\begin{equation}\label{eq:matched-resolved-information}
 L_{\ell,j'}q_{\ell,j'}(s,s')
 \gtrsim_{\log}1+\Delta_{N,j'}(s,s'),
 \qquad \ell\le\ell_*.
\end{equation}
If \eqref{eq:selected-input-information} fails, applying the same comparison to \(\Delta_{N,j'}(\theta)\) gives
\[
 \Delta_{N,j'}(\theta)
 \lesssim L_{\ell_*,j'}q_{\ell_*,j'}(\theta_{j'})
 \le \log^{D+1}(e+N)\{1+\Delta_{N,j'}(s,s')\}.
\]
Thus, for \(\ell\le\ell_*\), the definition of \(h_{N,\ell,j'}\) in \eqref{eq:shrinkage-comparison-factor} gives
\[
 h_{N,\ell,j'}(\theta)
 \le\frac{1+\Delta_{N,j'}(\theta)}{L_{\ell,j'}}
 \lesssim_{\log}
 \frac{1+\Delta_{N,j'}(s,s')}{L_{\ell,j'}}
 \lesssim_{\log}h_{N,\ell,j'}(s,s').
\]

For \(\ell>\ell_*\), applying the prior variance \eqref{eq:q-adaptive} yields
\[
 2^{-t\ell}d_{\ell,j'}\sqrt{q_{\ell,j'}(\theta_{j'})}
 =\tau\rho_{\ell,j'}2^{-(t-\alpha_{j'})\ell+(r_2+\alpha'_{j'})j'},
\]
which decreases in \(\ell\) since \(t>\alpha_+\) and \(\rho_{\ell,j'}\) is nonincreasing.
Using \eqref{eq:matched-resolved-information} at \(\ell=\ell_*\), together with the assumed failure of \eqref{eq:selected-input-information}, we obtain
\[
 q_{\ell_*,j'}(\theta_{j'})
 \le\log^{D+1}(e+N)
 \frac{1+\Delta_{N,j'}(s,s')}{L_{\ell_*,j'}}
 \lesssim_{\log}h_{N,\ell_*,j'}(s,s').
\]
Using \(h_{N,\ell,j'}(\theta)\le q_{\ell,j'}(\theta_{j'})\), we therefore obtain
\[
 \sup_{\ell>\ell_*}2^{-t\ell}d_{\ell,j'}
 \sqrt{h_{N,\ell,j'}(\theta)}
 \le 2^{-t\ell_*}d_{\ell_*,j'}
 \sqrt{q_{\ell_*,j'}(\theta_{j'})}
 \lesssim_{\log}2^{-t\ell_*}d_{\ell_*,j'}
 \sqrt{h_{N,\ell_*,j'}(s,s')}.
\]

Combining the estimates for \(\ell\le\ell_*\) and \(\ell>\ell_*\) and applying Lemma~\ref{lem:fixed-profile-scales} at \((s,s')\) gives
\[
 v_{N,j'}(\theta_{j'})
 \lesssim_{\log}v_{N,j'}(s,s')
 \lesssim_{\log}N^{-\gs(s,s')}
 =o(\varepsilon_N)
\]
for sufficiently large \(K_0\), contradicting \(v_{N,j'}(\theta_{j'})>\varepsilon_N\).
Thus \eqref{eq:selected-input-information} holds.
Substituting it into \eqref{eq:blockwise-covariance-cost-lower} at \(\ell=\ell_*\) and using \(f(x)\ge f(1)>0\) for \(x\ge1\) gives, for sufficiently large \(N\), the lower bound \(H_{\theta_{j'}}\gtrsim m_{j'}m_{\ell_*}\).

For the matched pair \((s,s')\), we have \(J_{\mathrm{res}}-J\ge\lceil c\log\log(e+N)\rceil\).
Combining the lower bound for \(H_{\theta_{j'}}\) with the upper bound for \(H_{(s,s')}+T_{(s,s')}\) in \eqref{eq:matched-score-cost} gives, for sufficiently large \(c\) in \eqref{eq:comparison-input-scale},
\begin{equation}\label{eq:crossover-curvature}
 H_{(s,s')}+T_{(s,s')}+\log^2(e+N)=o(H_{\theta_{j'}}).
\end{equation}
Combining these estimates in \eqref{eq:expected-score-main}, we obtain \(\mu_{j'}(\theta_{j'},(s,s')) \gtrsim T_{\theta_{j'}}+H_{\theta_{j'}}\), which verifies the mean condition in \eqref{eq:likelihood-comparison-conditions}.

For the adjusted pair \eqref{eq:saturation-comparator}, we have \(\ell_*=J_{\mathrm{res}}\).
The estimate \eqref{eq:tail-scale-equivalence} gives \(\Delta_{N,j'}(\theta) \asymp L_{\ell_*,j'}q_{\ell_*,j'}(\theta_{j'})\).
Applying \eqref{eq:selected-input-information} therefore gives, for sufficiently large \(N\),
\begin{equation}\label{eq:tail-covariance-localization}
 \Delta_{N,j'}(\theta)>
 \log^D(e+N)\{1+\Delta_{N,j'}(s,s')\}.
\end{equation}

We now bound \(H_{\theta_{j'}}-H_{\theta^*_{j'}}\) from below.
For a general pair \(\eta_{j'}\) in the hyperprior support \eqref{eq:supports}, on \(\Omega_N^{\mathsf U}\) we have \(\mathbf R_{I^c,\eta,j'}\asymp(1+\Delta_{N,j'}(\eta))\mathbf I_N\) by Lemma~\ref{lem:posterior-covariance}.
The prior variances \eqref{eq:q-adaptive} and the estimate \eqref{eq:tail-scale-equivalence} for \(\Delta_{N,j'}\) give \(L_{\ell,j'}q_{\ell,j'}(\eta_{j'})/ (1+\Delta_{N,j'}(\eta)) \lesssim2^{C(J_{\mathrm{res}}-\ell)}\) for \(\ell\le J_{\mathrm{res}}\).
On \(\Omega_N^{\mathsf U}\), Lemma~\ref{lem:posterior-covariance} and the input covariance \eqref{eq:input-block-covariance} give \(\tr(\U_\ell^{\mathsf T}\U_\ell) \lesssim m_\ell L_{\ell,j'}\).
Using \(\mathbf R_{I^c,\eta,j'}^{-1} \preceq C(1+\Delta_{N,j'}(\eta))^{-1}\mathbf I_N\), we obtain
\[
 q_{\ell,j'}(\eta_{j'})
 \tr\!\left(\U_\ell^{\mathsf T}
 \mathbf R_{I^c,\eta,j'}^{-1}\U_\ell\right)
 \lesssim\frac{m_\ell L_{\ell,j'}q_{\ell,j'}(\eta_{j'})}
 {1+\Delta_{N,j'}(\eta)}.
\]
Applying the blockwise determinant argument in \eqref{eq:input-determinant-bound} to \(\mathbf R_{I^c,\eta,j'}^{-1/2} \mathbf R_{\eta,j'}\mathbf R_{I^c,\eta,j'}^{-1/2}\) therefore gives
\[
\begin{aligned}
 0\le\log\frac{\det\mathbf R_{\eta,j'}}
                 {\det\mathbf R_{I^c,\eta,j'}}
 &\le\sum_{\ell\le J_{\mathrm{res}}}m_\ell
 \log\!\left(1+
 \frac{CL_{\ell,j'}q_{\ell,j'}(\eta_{j'})}
 {1+\Delta_{N,j'}(\eta)}\right) \lesssim\sum_{\ell\le J_{\mathrm{res}}}
 m_\ell(1+J_{\mathrm{res}}-\ell)\lesssim N.
\end{aligned}
\]
Combining the determinant estimate above with \(\mathbf R_{I^c,\eta,j'} \asymp(1+\Delta_{N,j'}(\eta))\mathbf I_N\) gives \(\log\det\mathbf R_{\eta,j'} =N\log(1+\Delta_{N,j'}(\eta))+O(N)\).
Substituting this into the definition \eqref{eq:likelihood-costs} and using \(0\le\tr(\mathbf I_N-\mathbf R_{\eta,j'}^{-1})\le N\), we obtain
\begin{equation}\label{eq:saturation-determinant-bounds}
 H_{\eta_{j'}}
 =Nm_{j'}\log(1+\Delta_{N,j'}(\eta))+O(Nm_{j'}).
\end{equation}
By the prior variance relation in \eqref{eq:saturation-comparator}, \(\Delta_{N,j'}(\theta^*) =\rho_{J_{\mathrm{res}},j'}^{-2}\Delta_{N,j'}(s,s')\).
Since \(J_{\mathrm{res}},j'=O(\log N)\), we have \(\rho_{J_{\mathrm{res}},j'}^{-2}=(1+J_{\mathrm{res}}+j')^{2p}\lesssim\log^{2p}(e+N)\), so \(1+\Delta_{N,j'}(\theta^*)\lesssim\log^{2p}(e+N)\{1+\Delta_{N,j'}(s,s')\}\).
Since \(D>2p\), applying \eqref{eq:tail-covariance-localization} gives \(\frac{1+\Delta_{N,j'}(\theta)}{1+\Delta_{N,j'}(\theta^*)}\gtrsim\log^{D-2p}(e+N)\).
Taking the difference in \eqref{eq:saturation-determinant-bounds} between \(\theta_{j'}\) and \(\theta^*_{j'}\), we obtain
\[
 H_{\theta_{j'}}-H_{\theta^*_{j'}}
 \gtrsim Nm_{j'}\log\log(e+N).
\]\par

We then estimate \(T_{\theta^*_{j'}}\) using \eqref{eq:comparison-response-bound} with \(k=\ell_*=J_{\mathrm{res}}\).
Using the relation \(q_{\ell,j'}(\theta^*_{j'}) =\rho_{J_{\mathrm{res}},j'}^{-2}q_{\ell,j'}(s,s')\) from \eqref{eq:saturation-comparator} in \eqref{eq:matched-coefficient-ratio}, and summing over \(\ell\le J_{\mathrm{res}}\), we obtain
\[
 \sum_{\ell\le J_{\mathrm{res}}}
 \frac{\|\B^0_{\ell,j'}\|_{\mathrm{F}}^2}
      {q_{\ell,j'}(\theta^*_{j'})}
 \lesssim R^2m_{j'}\sum_{\ell\le J_{\mathrm{res}}}
 \left(\frac{\rho_{J_{\mathrm{res}},j'}}{\rho_{\ell,j'}}\right)^2m_\ell
 \lesssim R^2Nm_{j'},
\]
since \(\rho_{J_{\mathrm{res}},j'}\le\rho_{\ell,j'}\) on this range and \(\sum_{\ell\le J_{\mathrm{res}}}m_\ell\asymp N\).
For the second term in \eqref{eq:comparison-response-bound}, applying \eqref{eq:q-adaptive} at \(\theta^*_{j'}\) and the estimate \eqref{eq:tail-scale-equivalence} for \(\Delta_{N,j'}(\theta^*)\) yields
\[
 \frac{R^2N2^{2(r_2+s')j'-2(r_1-s)J_{\mathrm{res}}}
       \min\{m_{J_{\mathrm{res}}},m_{j'}\}}
      {1+\Delta_{N,j'}(\theta^*)}
 \lesssim R^2d_{J_{\mathrm{res}},j'}^2
          \min\{m_{J_{\mathrm{res}}},m_{j'}\}
 \lesssim R^2Nm_{j'}.
\]
Combining the two estimates then gives \(T_{\theta^*_{j'}}\lesssim R^2Nm_{j'}\).
Inserting this estimate and the lower bound for \(H_{\theta_{j'}}-H_{\theta^*_{j'}}\) into \eqref{eq:expected-score-main}, we obtain \(\mu_{j'}(\theta_{j'},\theta^*_{j'}) \gtrsim T_{\theta_{j'}}+Nm_{j'}\), which verifies the mean condition in \eqref{eq:likelihood-comparison-conditions}.

\emph{Verification of the variance condition.} To verify the variance condition in \eqref{eq:likelihood-comparison-conditions}, we estimate the contributions of the Gaussian linear and centered quadratic terms to the conditional variance in \eqref{eq:likelihood-comparison-variance}.
Since \(\mathbf R_{\theta,j'},\mathbf R_{\theta^*,j'}\succeq\mathbf I_N\), the contribution from the Gaussian linear term in \eqref{eq:likelihood-gain-decomposition} to the conditional variance is bounded by \(2(T_{\theta_{j'}}+T_{\theta^*_{j'}})\).
For the centered quadratic term, we apply \(\bigl(1-(1+x)^{-1}\bigr)^2\le2f(x)\), with \(f\) defined in \eqref{eq:likelihood-costs}, to the eigenvalues of \(\mathbf R_{\theta,j'}-\mathbf I_N\) and \(\mathbf R_{\theta^*,j'}-\mathbf I_N\).
Together with \(\|\mathbf R_{\theta,j'}^{-1} -\mathbf R_{\theta^*,j'}^{-1}\|_{\op}\le1\), this gives
\begin{equation}\label{eq:likelihood-variance-cost}
\begin{aligned}
 m_{j'}\bigl\|\mathbf R_{\theta,j'}^{-1}
       -\mathbf R_{\theta^*,j'}^{-1}\bigr\|_{\mathrm{F}}^2
 &\lesssim
 \min\{H_{\theta_{j'}}+H_{\theta^*_{j'}},Nm_{j'}\},\\
 \operatorname{Var}_{\boldsymbol\Xi}(\Delta\ell\mid\U)
 &\lesssim T_{\theta_{j'}}+T_{\theta^*_{j'}}
       +\min\{H_{\theta_{j'}}+H_{\theta^*_{j'}},Nm_{j'}\}.
\end{aligned}
\end{equation}
These estimates hold for any candidate \(\theta_{j'}\) and comparison pair \(\theta^*_{j'}\) in the hyperprior support \eqref{eq:supports}.

For the matched pair, substituting the bound for \(T_{(s,s')}+H_{(s,s')}\) in \eqref{eq:crossover-curvature} into the variance estimate \eqref{eq:likelihood-variance-cost} gives \(\operatorname{Var}_{\boldsymbol\Xi}(\Delta\ell\mid\U) \lesssim T_{\theta_{j'}}+H_{\theta_{j'}}\).
Using the same bound \eqref{eq:crossover-curvature} again in \eqref{eq:expected-score-main} gives \(T_{\theta_{j'}}+H_{\theta_{j'}} \lesssim\mu_{j'}(\theta_{j'},(s,s'))\), which verifies the variance condition in \eqref{eq:likelihood-comparison-conditions}.
For the adjusted pair, substituting \(T_{\theta^*_{j'}}\lesssim R^2Nm_{j'}\) into \eqref{eq:likelihood-variance-cost} and using \(\mu_{j'}(\theta_{j'},\theta^*_{j'}) \gtrsim T_{\theta_{j'}}+Nm_{j'}\) gives \(\operatorname{Var}_{\boldsymbol\Xi}(\Delta\ell\mid\U) \lesssim\mu_{j'}(\theta_{j'},\theta^*_{j'})\).

Thus both conditions in \eqref{eq:likelihood-comparison-conditions} hold on \(\Omega_N^{\mathsf U}\), uniformly over the stated truth classes.
Since Lemma~\ref{lem:posterior-covariance} gives \(\PP_{\U}((\Omega_N^{\mathsf U})^c)=o(1)\), applying Lemma~\ref{lem:likelihood-comparison} proves \eqref{eq:var-selection}.
\end{proof}

\begin{lemma}[Exclusion of profiles with \(v_{N,j'}>\varepsilon_N\) on weakly informed output bands]
\label{lem:weak-variation-selection}
Under the assumptions of Theorem~\ref{thm:adaptive}, for sufficiently large fixed \(K_0\) in the definition of \(\varepsilon_N\),
\begin{equation}\label{eq:weak-var-selection}
 \sup_{(s,s')\in\mathsf S}\sup_{\A_0\in\OO(s,s',R)}
 \E_{\A_0}Q_N\!\left(
 v_{N,j'}(\theta_{j'})>\varepsilon_N
 \text{ for some }j'\in\mathcal J_N^{\mathrm{weak}}
 \,\middle|\,\calD_N\right)\longrightarrow0.
\end{equation}
\end{lemma}

\begin{proof}
As in the proof of Lemma~\ref{lem:informative-variation-selection}, we use the matched pair \((s,s')\) as the comparison pair and determine when the mean and variance conditions in \eqref{eq:likelihood-comparison-conditions} hold.
For candidates not covered by these estimates, we use the output hyperprior to control their expected hyperposterior mass.

\emph{Verification of the mean and variance conditions.} Fix \(j'\in\mathcal J_N^{\mathrm{weak}}\) and an arbitrary candidate pair \(\theta_{j'}\) with \(v_{N,j'}(\theta_{j'})>\varepsilon_N\).
On the input event \(\Omega_N^{\mathsf U}\) of Lemma~\ref{lem:posterior-covariance}, we use \eqref{eq:expected-score-main} to verify the mean condition by bounding \(H_{\theta_{j'}}-H_{(s,s')}\) from below and \(T_{(s,s')}-T_{\theta_{j'}}\) from above.

By the definition of \(\mathcal J_N^{\mathrm{weak}}\) in \eqref{eq:selection-output-ranges} and the contraction exponent \(\gs(s,s')\) in \eqref{eq:gamma-star}, we have \(2^{-(t'-s')j'}\le N^{-\gs(s,s')}\).
Besides, the prior variance \eqref{eq:q-adaptive} and \(h_{N,j,j'}\le q_{j,j'}\) in \eqref{eq:shrinkage-comparison-factor} give \(v_{N,j'}(\theta_{j'})\le C\rho_{0,j'}2^{-(t'-\alpha'_{j'})j'}\).
Since \(v_{N,j'}(\theta_{j'})>\varepsilon_N\), we obtain
\begin{equation}\label{eq:weak-prior-variance-ratio}
 \frac{q_{0,j'}(s,s')}{q_{0,j'}(\theta_{j'})}
 =2^{-2(\alpha'_{j'}-s')j'}
 \lesssim\rho_{0,j'}^2\log^{-2K_0}(e+N).
\end{equation}
In particular, \(\alpha'_{j'}>s'\) for sufficiently large \(N\).
Applying \eqref{eq:q-adaptive} and \eqref{eq:selection-output-ranges} again gives \(Nq_{0,j'}(s,s')\lesssim \rho_{0,j'}^2\log^{-A_{\mathrm{weak}}}(e+N)\).
On \(\Omega_N^{\mathsf U}\), the estimates in Lemma~\ref{lem:posterior-covariance} give
\begin{equation}\label{eq:weak-band-covariance-scale}
 cNq_{0,j'}(\theta_{j'})
 \le\|\mathbf R_{\theta,j'}-\mathbf I_N\|_{\op}
 \le\tr(\mathbf R_{\theta,j'}-\mathbf I_N)
 \le CNq_{0,j'}(\theta_{j'}),
\end{equation}
uniformly over the hyperprior support \eqref{eq:supports}.
Applying \eqref{eq:blockwise-covariance-cost-lower} at \(\ell=0\) and using \(f(x)\gtrsim\min\{x^2,1\}\) gives \(H_{\theta_{j'}} \gtrsim m_{j'}\min\{[Nq_{0,j'}(\theta_{j'})]^2,1\}\).
For the matched pair, applying \eqref{eq:weak-band-covariance-scale} and \(f(x)\le x^2/2\) gives \(H_{(s,s')} \lesssim m_{j'}[Nq_{0,j'}(s,s')]^2\).
Combining these estimates with \eqref{eq:weak-prior-variance-ratio} and \(Nq_{0,j'}(s,s')=o(1)\), we obtain
\begin{equation}\label{eq:covariance-reduction-gain}
 H_{\theta_{j'}}
 \gtrsim m_{j'}\min\{[Nq_{0,j'}(\theta_{j'})]^2,1\},\qquad
 H_{(s,s')}
 \lesssim m_{j'}[Nq_{0,j'}(s,s')]^2=o(H_{\theta_{j'}}).
\end{equation}

To bound \(T_{(s,s')}-T_{\theta_{j'}}\), we use the estimate \eqref{eq:source-response-bound} for \(\U\B^0_{\cdot,j'}\), obtaining \(\|\U\B^0_{\cdot,j'}\|_{\mathrm{F}}^2 \lesssim R^2N2^{2(r_2+s')j'}\).
Together with the definition of \(\mathcal J_N^{\mathrm{weak}}\) in \eqref{eq:selection-output-ranges} and \eqref{eq:weak-prior-variance-ratio}, this yields
\begin{equation}\label{eq:weak-source-response}
 \|\U\B^0_{\cdot,j'}\|_{\mathrm{F}}^2
 \le C_Rm_{j'}\min\!\left\{
 \log^{-A_{\mathrm{weak}}}(e+N),\
 Nq_{0,j'}(\theta_{j'})\log^{-2K_0}(e+N)
 \right\}.
\end{equation}
Applying \eqref{eq:weak-band-covariance-scale} at \(\theta_{j'}\) and \((s,s')\), and using \eqref{eq:weak-prior-variance-ratio}, we obtain
\begin{equation}\label{eq:weak-inverse-covariance-difference}
\|\mathbf R_{(s,s'),j'}^{-1}-\mathbf R_{\theta,j'}^{-1}\|_{\op}\le C\min\{Nq_{0,j'}(\theta_{j'}),1\}.
\end{equation}
Combining these two estimates, we derive
\[
 |T_{(s,s')}-T_{\theta_{j'}}|
 \lesssim \|\U\B^0_{\cdot,j'}\|_{\mathrm{F}}^2
 \min\{Nq_{0,j'}(\theta_{j'}),1\}
 =o(H_{\theta_{j'}}).
\]
Since \(H_{(s,s')}=o(H_{\theta_{j'}})\), the conditional formula \eqref{eq:expected-score-main} gives \(\mu_{j'}(\theta_{j'},(s,s'))\ge H_{\theta_{j'}}/4\) for sufficiently large \(N\), verifying the mean condition in \eqref{eq:likelihood-comparison-conditions} whenever \(H_{\theta_{j'}}>8\log^2(e+N)\).

To estimate the conditional variance, we start with the Gaussian linear contribution in \eqref{eq:likelihood-comparison-variance}.
Applying \eqref{eq:weak-source-response} and \eqref{eq:weak-inverse-covariance-difference} again and using \(\|\mathbf R_{(s,s'),j'}^{-1}-\mathbf R_{\theta,j'}^{-1}\|_{\op}\le1\), we obtain
\[
 \|(\mathbf R_{(s,s'),j'}^{-1}
       -\mathbf R_{\theta,j'}^{-1})
       \U\B^0_{\cdot,j'}\|_{\mathrm{F}}^2
 =o(H_{\theta_{j'}}).
\]
For the centered quadratic term, by \eqref{eq:likelihood-variance-cost} and \(H_{(s,s')}=o(H_{\theta_{j'}})\), we have
\[
 m_{j'}\|\mathbf R_{(s,s'),j'}^{-1}
       -\mathbf R_{\theta,j'}^{-1}\|_{\mathrm{F}}^2
 \lesssim H_{\theta_{j'}}.
\]
Combining the two estimates and using \(\mu_{j'}(\theta_{j'},(s,s'))\ge H_{\theta_{j'}}/4\), we obtain
\[
 \operatorname{Var}_{\boldsymbol\Xi}(\Delta\ell\mid\U)
 \lesssim H_{\theta_{j'}}
 \lesssim\mu_{j'}(\theta_{j'},(s,s')).
\]\par

Thus, candidates with \(H_{\theta_{j'}}>8\log^2(e+N)\) satisfy both conditions in \eqref{eq:likelihood-comparison-conditions} on \(\Omega_N^{\mathsf U}\), with \(\PP_\U((\Omega_N^{\mathsf U})^c)=o(1)\) by Lemma~\ref{lem:posterior-covariance}.
Therefore, applying Lemma~\ref{lem:likelihood-comparison} yields vanishing expected hyperposterior mass.
The remaining candidates form the set
\begin{equation}\label{eq:weak-parameter-set}
 W_{N,j'}(\U)=\{\theta_{j'}:
 v_{N,j'}(\theta_{j'})>\varepsilon_N,\quad
 H_{\theta_{j'}}\le8\log^2(e+N)\},
\end{equation}
where the lower bound \(\mu_{j'}(\theta_{j'},(s,s'))\ge H_{\theta_{j'}}/4\) does not guarantee the mean condition in \eqref{eq:likelihood-comparison-conditions}.

\emph{Control of the mass of \(W_{N,j'}\).} To bound the expected hyperposterior mass of \(W_{N,j'}\), we bound the denominator in \eqref{eq:band-hyperposterior-ratio} from below by restricting its integral to \( \mathcal R_{j'} =[\alpha_-,\alpha_+]\times \left[\alpha'_-,\alpha'_-+\frac{\log2}{j'+1}\right]. \) For sufficiently large \(N\), this range lies in the hyperprior support \eqref{eq:supports}.
The output density \eqref{eq:output-density} gives \(\nu_{j'}(\mathcal R_{j'})\ge1/2\), where \(\nu_{j'}\) is the hyperprior for output band \(j'\).
Let \(\bar\nu_{j'}(d\eta) =\nu_{j'}(\mathcal R_{j'})^{-1} \mathbf 1_{\mathcal R_{j'}}(\eta)\nu_{j'}(d\eta)\) be the normalized restriction of \(\nu_{j'}\) to \(\mathcal R_{j'}\).
Jensen's inequality then gives
\begin{equation}\label{eq:weak-posterior-integral}
 Q_{N,j'}(W_{N,j'}\mid\calD_N)
 \le2\int_{W_{N,j'}}\int_{\mathcal R_{j'}}
 e^{\ell_{j'}(\theta_{j'})-\ell_{j'}(\eta)}
 \,\bar\nu_{j'}(d\eta)\nu_{j'}(d\theta_{j'}).
\end{equation}

To bound the expected likelihood ratio, we apply Gaussian integration to the definition \eqref{eq:band-evidence} under the observation model \eqref{eq:standardized}.
For symmetric matrices \(\mathbf A,\mathbf B\succeq\mathbf I_N\), we have
\[
 \det\mathbf A\det(\mathbf I_N+\mathbf A^{-1}-\mathbf B^{-1})
 \ge\det(2\mathbf I_N-\mathbf B^{-1}),
 \qquad
 (\mathbf I_N+\mathbf A^{-1}-\mathbf B^{-1})^{-1}\preceq\mathbf A.
\]
For \(\theta_{j'}\in W_{N,j'}\) and \(\eta\in\mathcal R_{j'}\), we apply these inequalities to \(\mathbf R_{\theta,j'},\mathbf R_{\eta,j'}\succeq\mathbf I_N\).
Using \(\log((1+x)^2/(1+2x))\le x^2\) for \(x\ge0\) on the eigenvalues of \(\mathbf R_{\eta,j'}-\mathbf I_N\), we obtain
\begin{equation}\label{eq:gaussian-likelihood-ratio-bound}
 \E_{\boldsymbol\Xi}\!\left[
 e^{\ell_{j'}(\theta_{j'})-\ell_{j'}(\eta)}\mid\U\right]
 \le e^{
 \frac{m_{j'}}2\|\mathbf R_{\eta,j'}-\mathbf I_N\|_{\mathrm{F}}^2
 +\frac12\|(\mathbf R_{\theta,j'}-\mathbf I_N)^{1/2}
                  \U\B^0_{\cdot,j'}\|_{\mathrm{F}}^2}.
\end{equation}

Since \(\alpha'_{j'}>s'\) on \(W_{N,j'}\) and \(\eta\in\mathcal R_{j'}\), the prior variances \eqref{eq:q-adaptive} give \(q_{0,j'}(\eta)/q_{0,j'}(\theta_{j'})\le Ce^{-cj'}\).
Since \(H_{\theta_{j'}}\le8\log^2(e+N)\) on \(W_{N,j'}\), while \(m_{j'}\asymp2^{dj'}\) and \(j'\gtrsim\log N\), the lower bound in \eqref{eq:covariance-reduction-gain} implies \(Nq_{0,j'}(\theta_{j'})<1\) for sufficiently large \(N\), and hence
\begin{equation}\label{eq:weak-residual-variance-scale}
m_{j'}[Nq_{0,j'}(\theta_{j'})]^2\lesssim H_{\theta_{j'}}\le8\log^2(e+N),\qquad \theta_{j'}\in W_{N,j'}.
\end{equation}
Combining \eqref{eq:weak-residual-variance-scale} with the trace bound \(\tr(\mathbf R_{\eta,j'}-\mathbf I_N)\lesssim Nq_{0,j'}(\eta)\) from \eqref{eq:weak-band-covariance-scale} and the prior variance ratio above, we obtain
\[
m_{j'}\|\mathbf R_{\eta,j'}-\mathbf I_N\|_{\mathrm{F}}^2
\lesssim
\left[\frac{q_{0,j'}(\eta)}{q_{0,j'}(\theta_{j'})}\right]^2
m_{j'}[Nq_{0,j'}(\theta_{j'})]^2
\le Ce^{-cj'}\log^2(e+N)=o(1).
\]
Applying \eqref{eq:weak-band-covariance-scale} again with \eqref{eq:weak-source-response}, we obtain
\[
\begin{aligned}
 \|(\mathbf R_{\theta,j'}-\mathbf I_N)^{1/2}
       \U\B^0_{\cdot,j'}\|_{\mathrm{F}}^2
 &\lesssim C_Rm_{j'}[Nq_{0,j'}(\theta_{j'})]^2
             \log^{-2K_0}(e+N)\\
 &\lesssim C_R\log^{2-2K_0}(e+N)=O(1),
\end{aligned}
\]
where the last inequality uses \eqref{eq:weak-residual-variance-scale}.
These two estimates bound the right-hand side of \eqref{eq:gaussian-likelihood-ratio-bound} uniformly.
Since \(\alpha'_{j'}>s'\) on \(W_{N,j'}\), taking conditional expectations in \eqref{eq:weak-posterior-integral} and applying the output hyperprior tail estimate \eqref{eq:output-hyperprior-tail} gives
\begin{equation}\label{eq:weak-posterior-ratio}
\E_{\boldsymbol\Xi}\!\left[
Q_{N,j'}(W_{N,j'}\mid\calD_N)\mid\U\right]
\le C_R\nu_{j'}(W_{N,j'})
\le C_Re^{-(j'+1)(s'-\alpha'_-)}.
\end{equation}
Summing over the weakly informed bands gives \(o(1)\), since \(j'\gtrsim\log N\) and \(s'\ge s'_->\alpha'_-\).
Combining the two parts controls the hyperposterior mass of all unsuitable candidates on \(\Omega_N^{\mathsf U}\).
Since Lemma~\ref{lem:posterior-covariance} gives \(\PP_{\U}((\Omega_N^{\mathsf U})^c)=o(1)\), averaging over the inputs proves \eqref{eq:weak-var-selection}, uniformly over the stated truth classes.
\end{proof}

\subsection{Proof of Proposition~\ref{prop:localization}}
\label{app:selection-conclusion}

\begin{proof}
Lemma~\ref{lem:bias-selection} yields vanishing expected hyperposterior mass for profiles with \(b_{N,j'}(\theta_{j'};\A_0)>\varepsilon_N\) for some \(0\le j'\le J_{\mathrm{out}}\).
Combining Lemmas~\ref{lem:informative-variation-selection} and~\ref{lem:weak-variation-selection} gives the same conclusion for \(v_{N,j'}(\theta_{j'})>\varepsilon_N\), for both \(j'\in\mathcal J_N^{\mathrm{inf}}\) and \(j'\in\mathcal J_N^{\mathrm{weak}}\).
Together, these estimates prove Proposition~\ref{prop:localization} for sufficiently large \(K_0\), uniformly over \((s,s')\in\mathsf S\) and \(\A_0\in\OO(s,s',R)\).
\end{proof}

\end{document}